\documentclass[10pt]{article}

\usepackage{mathptmx,amsmath,amssymb,amsthm}
\usepackage{hyperref}

\theoremstyle{plain}
\newtheorem{thm}{Theorem}[section]
\newtheorem{cor}[thm]{Corollary}
\newtheorem{prop}[thm]{Proposition}
\newtheorem{lemma}[thm]{Lemma}

\theoremstyle{definition}
\newtheorem{defn}[thm]{Definition}
\newtheorem{ex}[thm]{Example}

\theoremstyle{remark}
\newtheorem{rem}[thm]{Remark}

\DeclareMathOperator{\GL}{GL}\DeclareMathOperator{\SL}{SL}
\DeclareMathOperator{\PSL}{PSL}\DeclareMathOperator{\PGL}{PGL}
\DeclareMathOperator{\SO}{SO}\DeclareMathOperator{\SU}{SU}
\DeclareMathOperator{\PU}{PU}\DeclareMathOperator{\Sp}{Sp}
\DeclareMathOperator{\Aut}{Aut}\DeclareMathOperator{\Hom}{Hom}
\DeclareMathOperator{\Gal}{Gal}\DeclareMathOperator{\Ad}{Ad}
\DeclareMathOperator{\pr}{pr}

\newcommand{\eps}{\varepsilon}
\newcommand{\innp}[1]{\left< #1 \right>}
\newcommand{\abs}[1]{\left\vert#1\right\vert}
\newcommand{\set}[1]{\left\{#1\right\}}
\newcommand{\paren}[1]{\left( #1 \right) }
\newcommand{\norm}[1]{\left\Vert #1\right\Vert}
\newcommand{\B}[1]{\ensuremath{\mathbf{#1}}}
\newcommand{\Fr}[1]{\ensuremath{\mathfrak{#1}}}
\newcommand{\Q}{\mathbf{Q}}
\newcommand{\R}{\mathbf{R}}
\newcommand{\Z}{\mathbf{Z}}
\newcommand{\C}{\mathbf{C}}
\newcommand{\F}{\mathbf{F}}
\newcommand{\A}{\mathbf{A}}

\title{\textbf{Linear representations and profinite completions, II}}
\author{D.~B.~McReynolds, Ryan Spitler}

\begin{document}

\maketitle


\begin{abstract}
\noindent Inspired by work of Grothendieck, we explore the connection between the linear representation theories of finitely generated, residually finite groups with isomorphic profinite completions. Without a homomorphism between the groups, one cannot expect to recover Grothendieck's result in general. We show precisely which linear representations can be related, and we show that for rigid representations the fields of definition, the forms of the target group, and integrality are profinite invariants. In certain situations, we recover Grothendieck's result completely. This extends previous work of the authors with Bridson and Reid, which was done only in $\mathrm{SL}_2$. For many higher rank arithmetic lattices with the congruence subgroup property, we reduce the question of (weak) profinite rigidity to the existence of a proper Grothendieck pair. For instance, if $\Gamma$ is finitely generated, residually finite, and has the same profinite completion as $\mathrm{SL}(n,\mathbf{Z})$ with $n>2$, then $\Gamma$ is isomorphic to a subgroup of $\mathrm{SL}(n,\mathbf{Z})$. We also prove that the congruence closures of certain arithmetic lattices in $\mathrm{SL}(2,\mathbf{R})$ and $\mathrm{SL}(2,\mathbf{C})$ cannot be profinite completions of finitely generated groups. 
\end{abstract}

\section{Introduction}

Given a group $\Gamma$, the \textbf{profinite completion} $\widehat{\Gamma}$ of $\Gamma$ is the inverse limit of the inverse system of finite quotients $\Gamma/N$. The profinite completion $\widehat{\Gamma}$ is a compact topological group and serves as the universal object for the finite quotients of $\Gamma$. The induced map $\Gamma \to \widehat{\Gamma}$ has dense image and is injective precisely when $\Gamma$ is residually finite. Given finitely generated, residually finite groups $\Gamma,\Delta$ and a homomorphism $\psi\colon \Delta \to \Gamma$ that induces an isomorphism $\widehat{\psi}\colon \widehat{\Delta} \to \widehat{\Gamma}$, Grothendieck \cite{Gro} investigated how $\Gamma,\Delta$ are related. He proved that $\psi$ is injective and that the induced map $\psi^\star\colon \Hom(\Gamma,\GL(n,A)) \to \Hom(\Delta,\GL(n,A))$ is bijective for all $n$ and all commutative rings $A$. He further asked if $\psi$ must necessarily be an isomorphism when $\Gamma$ and $\Delta$ are finitely presented. Counterexamples were first constructed for finitely generated groups by Platonov--Tavgen \cite{PT} and for finitely presented groups by Bridson--Grunewald \cite{BG}. Grothendieck's theorem is the starting point for this paper, and the question we address is what survives of it when the homomorphism $\psi$ is removed. Suppose that we are only given an isomorphism $\Phi\colon \widehat{\Delta} \to \widehat{\Gamma}$. As $\Phi$ need not be induced by a homomorphism $\Delta \to \Gamma$, there is no map along which representations of $\Gamma$ can be pulled back, and one cannot expect to relate the representation theories of $\Gamma$ and $\Delta$ in general. 

Our first main result (Theorem \ref{T:CorrIntro}) identifies exactly which representations can be related, namely the representations over $p$--adic fields with bounded image, which are precisely the representations that factor through the profinite completion. Our second main result (Theorem \ref{T:MainIntro}) shows that, for rigid representations with Zariski dense image, this is enough to transport the entire package of fields of definition, forms of the target group, and integrality from $\Gamma$ to $\Delta$. Our third main result (Theorem \ref{T:AdelicIntro}) concerns groups whose profinite completion is a compact open subgroup of an adelic group and produces an embedding of a finite index subgroup of $\Delta$ in an arithmetic group. In the presence of the congruence subgroup property, this recovers Grothendieck's theorem in full, with the homomorphism $\psi$ now a conclusion rather than a hypothesis. The same circle of ideas shows that certain profinite groups, such as $\SL(2,\widehat{\Z})$, are not the profinite completion of any finitely generated group. As the statements of the main results require some language, we begin with their applications, which can be stated with no preparation.

\textbf{Grothendieck rigidity.} Our first application concerns arithmetic groups, for which the question of profinite rigidity is of considerable current interest. Given a finitely generated group $\Gamma$ and a subgroup $\Lambda \leq \Gamma$, we say that the pair $(\Gamma,\Lambda)$ is a \textbf{Grothendieck pair} if the inclusion map $\iota\colon \Lambda \to \Gamma$ induces an isomorphism $\widehat{\iota}\colon \widehat{\Lambda} \to \widehat{\Gamma}$, and we say that the pair is \textbf{proper} if $\Lambda \ne \Gamma$. We say that a finitely generated, residually finite group $\Gamma$ satisfies the \textbf{Grothendieck property} if given a finitely generated, residually finite group $\Delta$ with $\widehat{\Gamma} \cong \widehat{\Delta}$, there exists an injective homomorphism $\tau\colon \Delta \to \Gamma$ such that $(\Gamma,\tau(\Delta))$ is a Grothendieck pair. For a number field $K$, we denote the ring of integers of $K$ by $\mathcal{O}_K$ and we say that $K$ is \textbf{arithmetically rigid} if every number field $L$ for which there is a bijection between the finite places of $K$ and the finite places of $L$ such that the completions at corresponding places are isomorphic is itself isomorphic to $K$ (see \S \ref{SS:NumberFields}). For instance, $\Q$, every Galois extension of $\Q$, and every number field of degree at most $6$ is arithmetically rigid.

\begin{thm}\label{T:Groth}
The following groups have the Grothendieck property.
\begin{itemize}
\item[(a)]
$\SL(n,\Z)$ for $n>2$.
\item[(b)]
$\SL(n,\mathcal{O}_K)$ for $n>2$ provided $K$ is arithmetically rigid, $K$ has a real place, the class number of $K$ is relatively prime to $n$, and either $n$ is odd or $K$ has exactly one real place.
\item[(c)]
$\SL(2,\mathcal{O}_K)$ provided $K$ is arithmetically rigid, the class number of $K$ is odd, no prime ideal of $\mathcal{O}_K$ has norm $2$, and either $K$ has exactly one real place and at least one complex place or $K$ is a real quadratic field.
\end{itemize}
\end{thm}

In particular, for $n > 2$, either $\SL(n,\Z)$ is profinitely rigid among finitely generated, residually finite groups or $\SL(n,\Z)$ has a finitely generated subgroup $\Delta$ such that $(\SL(n,\Z),\Delta)$ is a proper Grothendieck pair. Moreover, if $\Gamma$ has the Grothendieck property and $\tau\colon \Delta \to \Gamma$ is as in the definition, then Grothendieck's theorem \cite{Gro} applies to $\tau$ and so $\tau$ induces a bijection from $\Hom(\Gamma,\GL(m,A))$ to $\Hom(\Delta,\GL(m,A))$ for all $m$ and all commutative rings $A$. In this sense, for the groups in Theorem \ref{T:Groth}, we fully recover Grothendieck's result without assuming a priori that there is a homomorphism between the groups. The fields in (c) are neither $\Q$ nor imaginary quadratic, and explicit examples are the cubic field of discriminant $-23$ and $\Q(\sqrt{5})$. In particular, the Hilbert modular group $\SL(2,\Z[(1+\sqrt{5})/2])$ has the Grothendieck property. The hypotheses in (b) and (c) are discussed in \S \ref{high-rank-sect}. The dichotomy for $\SL(n,\Z)$ appeared in \cite{Spit} and has since been used in \cite{KS,Bri,KKsurvey}. Theorem \ref{T:Groth} is deduced from the following result for general arithmetic groups. We refer the reader to \S \ref{high-rank-sect} for the definitions of $S$--arithmetic groups, the $S$--rank, and the congruence subgroup property.

\begin{thm}\label{T:HighRankIntro}
Let $K$ be a number field, $\B{H}$ be a connected, simply connected, absolutely almost simple algebraic group over $K$ with adjoint group $\overline{\B{H}}$, and $S$ be a finite set of places of $K$ which contains the archimedean places and no finite place $v$ for which $\B{H}(K_v)$ is compact. Let $\Gamma$ be an $S$--arithmetic subgroup of $\B{H}(K)$ and let $\Delta$ be a finitely generated, residually finite group with $\widehat{\Delta} \cong \widehat{\Gamma}$.
\begin{itemize}
\item[(1)]
If the $S$--rank of $\B{H}$ is at least $2$, then there exist a number field $L$, a finite set $T$ of places of $L$ containing the archimedean places, a connected, adjoint, absolutely simple algebraic group $\overline{\B{H}}'$ over $L$, and a homomorphism from $\Delta$ to a $T$--arithmetic subgroup of $\overline{\B{H}}'(L)$ with Zariski dense image. Moreover, there is a bijection between the places of $K$ not in $S$ and the places of $L$ not in $T$ such that the completions of $K$ and $L$ at corresponding places are isomorphic and $\overline{\B{H}}$ and $\overline{\B{H}}'$ are isomorphic over these completions.
\item[(2)]
If $\prod_{v \in S} \B{H}(K_v)$ is not compact and $\Gamma$ has the congruence subgroup property, then there exist $L$, $T$, and $\overline{\B{H}}'$ with the properties stated in (1), a finite index subgroup $\Delta'$ of $\Delta$, and an injective homomorphism $g$ from $\Delta'$ to a $T$--arithmetic subgroup $\Lambda$ of $\B{H}'(L)$, where $\B{H}'$ is the simply connected cover of $\overline{\B{H}}'$. If $\Gamma$ has no non-trivial homomorphisms to the center of $\B{H}(\overline{K})$, then $\Delta' = \Delta$. If, in addition, $\Lambda$ has the congruence subgroup property, then $\widehat{\Lambda} \cong \widehat{\Gamma}$ and $(\Lambda,g(\Delta))$ is a Grothendieck pair. That is, either $g(\Delta) = \Lambda$ or $(\Lambda,g(\Delta))$ is a proper Grothendieck pair.
\end{itemize}
\end{thm}

Theorem \ref{T:HighRankIntro} should be read as a reduction. It is well known that arithmetic lattices need not be profinitely rigid (see \cite{Aka,Sto}). Recent work of Kammeyer--Kionke \cite{KK,KK2}, Kammeyer \cite{Kam}, and Kammeyer--Spitler \cite{KS} further elucidates various ways in which profinite rigidity can fail among commensurability classes of arithmetic lattices and within a single commensurability class. What our work shows is that, in the situations covered by the last assertion of Theorem \ref{T:HighRankIntro} (2), any further failure outside of lattices themselves must arise from the infinite index subgroups of these lattices and they must form proper Grothendieck pairs. Whether or not such subgroups exist is unknown even for $\SL(3,\Z)$ at present.

\textbf{Non-realizability results.} The embedding of Theorem \ref{T:HighRankIntro} (2) requires the congruence subgroup property. When it fails, the congruence completion of an arithmetic group is a proper quotient of its profinite completion, and one can ask whether this quotient is the profinite completion of some other finitely generated group. Our second application answers this question in the negative for several families of arithmetic lattices in $\SL(2,\R)$ and $\SL(2,\C)$. 

Given a topologically finitely generated, profinite group $G$, a natural question is whether or not there exists a finitely generated group $\Gamma$ such that $G \cong \widehat{\Gamma}$. Note that if such a group $\Gamma$ exists, then there exists a residually finite, finitely generated group $\Lambda$ such that $G \cong \widehat{\Lambda}$. We will say that $G$ is \textbf{realizable} if $G \cong \widehat{\Gamma}$ for some finitely generated group $\Gamma$, and say that $G$ is \textbf{not realizable} otherwise. The question of when $G$ is realizable has been investigated by many authors, including Lubotzky \cite{Lub}, Nikolov--Segal \cite{NS}, Segal \cite{Seg}, Kassabov--Nikolov \cite{KN}, and Wilson \cite{Wil} (see also the surveys \cite{Nik,Seg}). For instance, it follows from Lubotzky's linearity criterion \cite{Lub} that $\SL(n,\Z_p)$ cannot be the profinite completion of a finitely generated group for $n>1$ and any prime $p$.

For a number field $K$ and a quaternion algebra $B$ over $K$, we let $\SL_1(B)$ denote the algebraic group over $K$ of elements of $B$ of reduced norm one and we let $\A_K^f$ denote the ring of finite adeles of $K$. When $B$ is the algebra of $2 \times 2$ matrices over $K$, we have $\SL_1(B) = \SL_2$ and $\SL(2,\widehat{\mathcal{O}_K})$ is a compact open subgroup of $\SL(2,\A_K^f)$, where $\widehat{\mathcal{O}_K}$ denotes the profinite completion of the ring of integers $\mathcal{O}_K$ of $K$, which is the product of the rings of integers of the completions of $K$ at its finite places. If $\B{H}$ is an algebraic group over $K$ and $\Lambda$ is an arithmetic subgroup of $\B{H}(K)$, the closure of $\Lambda$ in $\B{H}(\A_K^f)$ is called the \textbf{congruence closure} or the \textbf{congruence completion} of $\Lambda$.

\begin{thm}\label{T:SL2}
Let $K$ be a number field and let $B$ be a quaternion algebra over $K$ such that one of the following holds.
\begin{itemize}
\item[(a)]
$K = \Q$.
\item[(b)]
$K$ is an imaginary quadratic field.
\item[(c)]
$K$ is a real quadratic field and $B$ is ramified at exactly one of the real places of $K$.
\item[(d)]
$K$ is a cubic field with exactly one real place and $B$ is ramified at the real place of $K$.
\end{itemize}
Then no compact open subgroup of $\SL_1(B)(\A_K^f)$ is the profinite completion of a finitely generated group. In particular, if $\SL_1(B)(K \otimes_\Q \R)$ is not compact, then the congruence closure of an arithmetic subgroup of $\SL_1(B)(K)$ is never realizable.
\end{thm}

The group $\SL_1(B)(K \otimes_\Q \R)$ is not compact in all cases except when $K = \Q$ and $B$ is ramified at the infinite place. When it is not compact, it is the product of a compact group with $\SL(2,\R)$ in cases (a) and (c) and with $\SL(2,\C)$ in cases (b) and (d), and the arithmetic subgroups of $\SL_1(B)(K)$ project to arithmetic lattices in $\SL(2,\R)$ and $\SL(2,\C)$, respectively. In particular, $\SL(2,\widehat{\Z})$ and $\SL(2,\widehat{\mathcal{O}_K})$, for $K$ imaginary quadratic, are not realizable. The arithmetic lattices in Theorem \ref{T:SL2} include cocompact lattices. For the cocompact lattices in $\SL(2,\C)$, the proof makes use of Agol's work \cite{Ag} on the virtual Haken conjecture. For instance, case (d) includes the quaternion algebra associated to the fundamental group of the Weeks manifold, which is defined over the cubic field of discriminant $-23$ (see \cite{MR}). The hypotheses (a)--(d) cannot be removed, even for arithmetic lattices in $\SL(2,\R)$. For instance, let $K$ be a totally real cubic field and let $B$ be a quaternion algebra over $K$ which is ramified at exactly two of the real places of $K$ and at no finite places. The arithmetic subgroups of $\SL_1(B)(K)$ project to cocompact arithmetic lattices in $\SL(2,\R)$. However, $\SL_1(B)(\A_K^f)$ is isomorphic to $\SL(2,\A_K^f)$ and every compact open subgroup of $\SL(2,\A_K^f)$ is the profinite completion of an arithmetic subgroup of $\SL(2,K)$ by Serre's solution of the congruence subgroup problem for $\SL_2$ \cite{Ser-SL2}. The cases $\SL(2,\widehat{\Z})$ and $\SL(2,\widehat{\mathcal{O}_K})$ with $K$ imaginary quadratic, which are the cases $B = \mathrm{M}(2,K)$ of (a) and (b), were treated by more elementary means in \cite[Theorem 1.9]{McSpit1}.

\begin{rem}
\quad
\begin{itemize}
\item[(1)]
One important feature of the above is that these arithmetic lattices all fail to have the congruence subgroup property, as their congruence kernels are infinite. The congruence closure of an arithmetic lattice with the congruence subgroup property is a profinite completion.
\item[(2)]
Serre's conjecture on the congruence subgroup problem predicts that, for simply connected groups, the congruence kernel of an arithmetic lattice is finite in higher rank and infinite in real rank one. If it holds, then by (1) the congruence closures which are not realizable can only come from lattices in real rank one simple Lie groups or from higher rank lattices whose congruence kernel is finite but not trivial. The latter do occur, as we show in Proposition \ref{P:HighRankNonReal} that $\SL(n,\widehat{\mathcal{O}_K})$ is not realizable when $n \geq 3$ and $K$ is, for instance, an imaginary quadratic field whose class number is relatively prime to $n$. In real rank one, Theorem \ref{T:SL2} cannot be extended in general to the congruence closures of arithmetic lattices in $\SO(n,1)$ for $n>3$ and $\SU(n,1)$ for $n>2$. There exist lattices in higher rank Lie groups with the congruence subgroup property that look identical over the finite adeles to one of these arithmetic lattices. Consequently, such a rank one lattice and its higher rank companion have isomorphic congruence closures, and so the congruence closure of the rank one lattice is realizable.
\item[(3)]
The proof of Theorem \ref{T:SL2} uses that every finitely generated, Zariski dense subgroup of the arithmetic lattices in question has a finite index subgroup that surjects $\Z$. The arithmetic lattices of first type in $\SU(2,1)$ defined over an imaginary quadratic field have finite index subgroups that surject $\Z$ by work of Kazhdan \cite{Kaz} and Shimura \cite{Shi}, but we do not know if the same is true for their finitely generated, Zariski dense subgroups of infinite index. For this reason, we do not know if the congruence closures of these lattices are realizable. The congruence subgroup problem is open for arithmetic lattices of second type in $\SU(2,1)$. We also do not know if these lattices have positive virtual first Betti number $\beta_1$. Indeed, Rogawski \cite{Rog} proved that $\beta_1$ vanishes for every principal congruence cover of a maximal arithmetic lattice of second type. Additionally, these maximal second type lattices are $\GL_3$--rigid in the sense of \cite{McSpit1}.
\item[(4)]
Another class of lattices whose congruence closures could fail to be profinite completions is the class of arithmetic lattices in $\Sp(2,1)$. Our broad method has no chance of working here. In the proof of Theorem \ref{T:SL2}, we use positive virtual $\beta_1$, which is impossible here since these groups have Property (T). For our proof, we only need to know that $p$--adic superrigidity fails at a single $p$. However, these lattices are superrigid over the archimedean and $p$--adic fields by Corlette \cite{Cor} and Gromov--Schoen \cite{GS}. Additionally, the congruence subgroup problem is open for these lattices. Finally, for $n>2$, the arithmetic lattices in $\Sp(n,1)$ have higher rank companions which look identical over the finite adeles, as for $\SO(n,1)$ and $\SU(n,1)$ when $n$ is large enough. Whether their congruence closures are realizable then depends on the congruence kernel of the companion, which need not be trivial in this case.
\item[(5)]
The final class of arithmetic lattices in real rank one Lie groups consists of those in $\mathrm{F}_{4(-20)}$. These cannot work for the same reason that $\SO(n,1)$ and $\SU(n,1)$ cannot work when $n$ is large. Indeed, a form of $\mathrm{F}_4$ over a number field $K$ is split at every finite place of $K$ and is determined up to isomorphism by its real forms at the real places of $K$, which can be prescribed arbitrarily (see \cite[Ch.~6]{PR}). Replacing $\mathrm{F}_{4(-20)}$ by the split real form at the one real place where the group is not compact yields a form of $\mathrm{F}_4$ of real rank $4$ whose group of points over the finite adeles is isomorphic to that of the original form, and the arithmetic subgroups of this higher rank form have the congruence subgroup property (see \cite{PR2}).
\end{itemize}
\end{rem}

\textbf{Linear representations.} We now turn to the general results from which the applications above are derived. The guiding principle is that a representation of $\Gamma$ can be seen by $\widehat{\Gamma}$ exactly when it is continuous for a profinite topology on the target, and the targets with enough such topologies are the groups of points of algebraic groups over $p$--adic fields. Let $\Gamma$ be a finitely generated group and let $\B{G}$ be a connected algebraic group over $\Q$. For a prime $p$, we equip $\B{G}(\overline{\Q_p})$ with the topology induced by the $p$--adic absolute value on $\overline{\Q_p}$. A representation $\phi\colon \Gamma \to \B{G}(\overline{\Q_p})$ is \textbf{bounded} if $\phi(\Gamma)$ has compact closure. For an algebraically closed field $\Omega$ containing $\Q$, a representation $\phi\colon \Gamma \to \B{G}(\Omega)$ is \textbf{rigid} if the orbit of $\phi$ under conjugation by $\B{G}(\Omega)$ is Zariski open in $\Hom(\Gamma,\B{G}(\Omega))$. A continuous representation of a profinite group in $\B{G}(\overline{\Q_p})$ is \textbf{rigid} if every continuous representation which is sufficiently close to it in the topology of uniform convergence is conjugate to it. Our first result identifies the linear representations of $\Gamma$ that come from the profinite completion and shows that rigidity can be detected on $\widehat{\Gamma}$.

\begin{thm}\label{T:CorrIntro}
Let $\Gamma$ be a finitely generated group, $\B{G}$ be a connected algebraic group over $\Q$, and $p$ be a prime. Composition with the canonical homomorphism $\Gamma \to \widehat{\Gamma}$ is a homeomorphism from the space of continuous representations of $\widehat{\Gamma}$ in $\B{G}(\overline{\Q_p})$, with the topology of uniform convergence, to the space of bounded representations of $\Gamma$ in $\B{G}(\overline{\Q_p})$, which is an open subset of $\Hom(\Gamma,\B{G}(\overline{\Q_p}))$ in the topology of pointwise convergence. Moreover, a bounded representation of $\Gamma$ is rigid if and only if its extension to $\widehat{\Gamma}$ is rigid. In particular, the profinite group $\widehat{\Gamma}$ has only finitely many conjugacy classes of rigid representations in $\B{G}(\overline{\Q_p})$.
\end{thm}

Theorem \ref{T:CorrIntro} is a combination of Theorem \ref{T:BddOpen}, Theorem \ref{T:BddCont}, Theorem \ref{T:RigidCorr}, and Corollary \ref{C:RigidFiniteProf}. The first assertion of Theorem \ref{T:CorrIntro} is the analogue over $\overline{\Q_p}$ of \cite[Theorem 1.1 (2) and Lemma 3.7]{McSpit1}, which are formulated for the completion $\C_p$ of $\overline{\Q_p}$ (see Remark \ref{R:Paper1}). The rigid representations of $\Gamma$ with Zariski dense image are, up to conjugation, defined over number fields and they are bounded at all but finitely many places of these fields. In \S \ref{S:FieldDef} we show that each such representation has a minimal field of definition and an associated form of $\B{G}$ over this field, and in \S \ref{S:Rigid} we assemble this data into the \textbf{universal bounded rigid representation} $(E,S,\B{G}_E,f)$ of $\Gamma$ in $\B{G}$. Here $E$ is a finite product of number fields, $S$ is a finite set of places of $E$, $\B{G}_E$ is a form of $\B{G}$ over $E$, and $f\colon \Gamma \to \B{G}_E(E)$ is a homomorphism such that every rigid representation of $\Gamma$ in $\B{G}(\C)$ or $\B{G}(\overline{\Q_p})$ with Zariski dense image is obtained from $f$ via a unique homomorphism from $E$ to $\C$ or $\overline{\Q_p}$, up to the automorphisms of $\B{G}$. The places in $S$ are the infinite places and the finite places at which $f$ is not bounded. Our main result on linear representations is the following. Together with Proposition \ref{P:CountZD} below, it generalizes \cite[Theorem 4.8]{BMRS1} from $\SL_2$ to general $\B{G}$ (see also \cite{BMRS2}).

\begin{thm}\label{T:MainIntro}
If $\Gamma,\Delta$ are finitely generated groups with $\widehat{\Gamma} \cong \widehat{\Delta}$, $\B{G}$ is a connected algebraic group over $\Q$, and $(E,S,\B{G}_E,f)$ and $(E',S',\B{G}_{E'},f')$ are the universal bounded rigid representations of $\Gamma$ and $\Delta$ in $\B{G}$, then there is a bijection between the places of $E$ not in $S$ and the places of $E'$ not in $S'$ such that the completions of $E$ and $E'$ at corresponding places are isomorphic, the groups $\B{G}_E$ and $\B{G}_{E'}$ are isomorphic over these completions, and these isomorphisms carry the continuous extension of $f$ to $\widehat{\Gamma}$ to the continuous extension of $f'$ to $\widehat{\Delta}$. In particular, the following hold.
\begin{itemize}
\item[(1)]
The groups $\Gamma$ and $\Delta$ have the same number of rigid representations in $\B{G}(\C)$ with Zariski dense image, up to the automorphisms of $\B{G}$. In particular, $\Gamma$ has a rigid representation in $\B{G}(\C)$ with Zariski dense image if and only if $\Delta$ does.
\item[(2)]
If $E$ is a field and every rigid representation of $\Gamma$ in $\B{G}(\overline{\Q_p})$ with Zariski dense image is bounded for every prime $p$, then $E'$ is a field, the rings of finite adeles of $E$ and $E'$ are isomorphic, and $f'$ is a homomorphism from $\Delta$ to an arithmetic subgroup of $\B{G}_{E'}(E')$ with Zariski dense image.
\end{itemize}
\end{thm}

Theorem \ref{T:MainIntro} is a combination of Theorem \ref{main-thm-aut} and Corollary \ref{C:Invariants}. Its content is that the number field, the form of $\B{G}$, and the integrality of a rigid representation are all determined, away from finitely many places, by the profinite completion. For representations which are not assumed to be rigid, we show in Proposition \ref{P:CountZD} that if $\Gamma$ has only finitely many representations in $\B{G}(\C)$ with Zariski dense image, up to the automorphisms of $\B{G}$, then $\Delta$ has the same number of such representations. Theorem \ref{T:MainIntro} applies, for instance, to lattices in simple Lie groups which are locally rigid (see \S \ref{S:RankOne}). In (2), we do not know in general that $f'$ is injective or that its image has finite index in the arithmetic subgroup, which is the reason that Theorem \ref{T:MainIntro} does not immediately yield profinite rigidity results. Both defects disappear when the profinite completion is itself an adelic group, since then the profinite completion comes equipped with a faithful representation to which Theorem \ref{T:MainIntro} can be applied. The following result is the main tool in the proofs of Theorem \ref{T:Groth}, Theorem \ref{T:HighRankIntro} (2), and Theorem \ref{T:SL2}.

\begin{thm}\label{T:AdelicIntro}
Let $K$ be a number field, $\B{H}$ be a connected, simply connected, absolutely almost simple algebraic group over $K$, $S$ be a finite set of places of $K$ which contains the archimedean places, and $U$ be a compact open subgroup of the group of points of $\B{H}$ over the ring of $S$--adeles of $K$. If $\Delta$ is a finitely generated, residually finite group with $\widehat{\Delta} \cong U$, then there exist a number field $L$, a finite set $T$ of places of $L$ which contains the archimedean places, and a connected, simply connected, absolutely almost simple algebraic group $\B{H}'$ over $L$ such that a finite index subgroup of $\Delta$ is isomorphic to a subgroup of a $T$--arithmetic subgroup of $\B{H}'(L)$. Moreover, there is a bijection between the places of $K$ not in $S$ and the places of $L$ not in $T$ such that the completions of $K$ and $L$ at corresponding places are isomorphic and $\B{H}$ and $\B{H}'$ are isomorphic over these completions.
\end{thm}

Theorem \ref{T:AdelicIntro} is a special case of Theorem \ref{T:Adelic}, which also describes the closure of the image in the congruence completion and gives a criterion for the finite index subgroup to be all of $\Delta$. When $\Delta$ is residually finite, the finite index subgroup embeds in the $T$--arithmetic group, and when the latter has the congruence subgroup property, the embedding induces an isomorphism of profinite completions. This is how Theorem \ref{T:Groth} is proven. Theorem \ref{T:SL2} is proven by combining Theorem \ref{T:Adelic} with the observation that a group whose profinite completion is adelic has no finite index subgroup that surjects $\Z$, which is incompatible with the topology of hyperbolic $3$--manifolds.

\textbf{Organization of the paper.} In \S \ref{S:Prelim} we collect the preliminaries on profinite completions, number fields, algebraic groups, and the classical topology on the points of a variety over $\C$ or $\overline{\Q_p}$. In \S \ref{S:FieldDef} we construct the minimal field of definition and the minimal invariant field of definition of a Zariski dense subgroup of an algebraic group. In \S \ref{S:Rigid} we study bounded and rigid representations of finitely generated groups and construct the universal rigid representation. In \S \ref{S:Profinite} we study rigid representations of profinite completions and prove Theorem \ref{T:CorrIntro} and Theorem \ref{T:MainIntro}. In \S \ref{S:RankOne} we apply these results to locally rigid lattices. In \S \ref{S:Adelic} we study finitely generated groups whose profinite completions are adelic and prove Theorem \ref{T:AdelicIntro}. In \S \ref{S:NonRealizable} we prove Theorem \ref{T:SL2}. Finally, in \S \ref{high-rank-sect} we prove Theorem \ref{T:Groth} and Theorem \ref{T:HighRankIntro}, and we give examples of higher rank arithmetic groups whose congruence completions are not realizable.

\textbf{Acknowledgements and AI disclosure.} The authors would like to thank Alan Reid for his support and encouragement. Fable 5.1 was used in the post-production phase. This helped in restructuring the paper and cleaning up/simplifying some of the proofs. The authors take full responsibility for all of the content of this paper.

\textbf{About this paper.} This paper is a sequel to \cite{McSpit1} and is based on the Ph.D. thesis of the second author \cite{Spit}. There is some overlap with \cite{McSpit1}, which was written purposefully at a substantially lower level than the present paper. The results of this paper, in the form in which they appear in \cite{Spit}, have already been used in the literature, for instance in \cite{BRS,KK,KKK,KS,Bri,KKsurvey}.

\section{Preliminaries}\label{S:Prelim}

This section collects the facts about profinite completions, number fields, algebraic groups, and $p$--adic topologies that are used throughout the paper. All fields in this paper have characteristic zero, with the exception of the residue fields of local fields. For a field $K$, we write $\overline{K}$ for an algebraic closure of $K$.

\subsection{Profinite completions}\label{SS:Profinite}

Let $\Gamma$ be a finitely generated group and let $\iota\colon \Gamma \to \widehat{\Gamma}$ be the canonical homomorphism to its profinite completion. We will use the following standard facts (see \cite{RZ}).

\begin{itemize}
\item[(P1)]
Every homomorphism from $\Gamma$ to a profinite group $P$ is the composition of $\iota$ with a unique continuous homomorphism $\widehat{\Gamma} \to P$, which we call its continuous extension. Hence, for every finite group $Q$, composition with $\iota$ is a bijection between the continuous homomorphisms $\widehat{\Gamma} \to Q$ and the homomorphisms $\Gamma \to Q$.
\item[(P2)]
By Nikolov--Segal \cite{NS}, every subgroup of finite index in $\widehat{\Gamma}$ is open. Consequently, every isomorphism of abstract groups $\widehat{\Delta} \to \widehat{\Gamma}$, where $\Delta$ is finitely generated, is an isomorphism of topological groups.
\item[(P3)]
The map $H \mapsto \overline{\iota(H)}$ is a bijection from the set of finite index subgroups of $\Gamma$ to the set of open subgroups of $\widehat{\Gamma}$ with inverse $V \mapsto \iota^{-1}(V)$. This bijection preserves the index and normality. Moreover, for every finite index subgroup $H$ of $\Gamma$, the closure $\overline{\iota(H)}$ is isomorphic to $\widehat{H}$ (see \cite[Proposition 3.2.2]{RZ} when $\Gamma$ is residually finite; the general case follows since every finite index subgroup of $\Gamma$ contains the kernel of $\iota$).
\item[(P4)]
The group $\iota(\Gamma)$ is finitely generated, residually finite, and its profinite completion is $\widehat{\Gamma}$. In particular, a profinite group which is the profinite completion of a finitely generated group is the profinite completion of a finitely generated, residually finite group.
\item[(P5)]
If $H$ is a finite index subgroup of $\Gamma$ that surjects $\Z$, then the open subgroup $\overline{\iota(H)} \cong \widehat{H}$ of $\widehat{\Gamma}$ admits a continuous surjection onto $\widehat{\Z}$ and hence onto $\Z_p$ for every prime $p$.
\end{itemize}

\subsection{Number fields, adeles, and \'etale algebras}\label{SS:NumberFields}

For a number field $K$, let $V_K$ be the collection of places of $K$, $V^\infty_K$ be the subset of infinite (i.e.~archimedean) places, and $V^f_K$ be the finite (i.e.~non-archimedean) places. If $S \subset V_K$ is a finite subset, we define $V_{K,S} = V_K - S$. For $v \in V_K$, $K_v$ is the completion of $K$ with respect to the absolute value coming from $v$ and, when $v$ is finite, $\mathcal{O}_v$ is the ring of integers of $K_v$. We also abuse notation and write $v$ for the embedding $K \to K_v$. We denote the ring of integers of $K$ by $\mathcal{O}_K$ and, when $S$ contains $V_K^\infty$, the ring of $S$--integers by $\mathcal{O}_{K,S}$. We denote the \textbf{ring of adeles for $K$} by $\A_K$ which is the restricted product of the $K_v$ over all $v \in V_K$. We denote the \textbf{$S$--adele ring for $K$} by $\A_{K,S}$ which is the restricted product of the $K_v$ over all $v \in V_{K,S}$. Finally, we will denote $\A_{K,V_K^\infty}$ by $\A_K^f$.

We say that number fields $K$ and $L$ are \textbf{locally equivalent} if there is a bijection $b\colon V_K \to V_L$ such that $K_v \cong L_{b(v)}$ as topological fields for each $v \in V_K$. Equivalently, $\A_K \cong \A_L$ as topological rings by a result of Iwasawa \cite{Iwa}. Similarly, when $S \subset V_K$ and $T \subset V_L$ are finite subsets, we say that $(K,S)$ is \textbf{locally equivalent} to $(L,T)$ if there is a bijection $b\colon V_{K,S} \to V_{L,T}$ such that $K_v \cong L_{b(v)}$ as topological fields for each $v \in V_{K,S}$. As an isomorphism of non-archimedean local fields carries the ring of integers onto the ring of integers, such a family of isomorphisms induces an isomorphism of topological rings $\A_{K,S} \cong \A_{L,T}$.

Recall that number fields $K$ and $L$ are \textbf{arithmetically equivalent} if they have the same Dedekind zeta function. Equivalently, $K \otimes_\Q \Q_p \cong L \otimes_\Q \Q_p$ as $\Q_p$--algebras for all but finitely many primes $p$ (see \cite{Per}). In particular, if $(K,S)$ and $(L,T)$ are locally equivalent, then $K$ and $L$ are arithmetically equivalent. We say that a number field $K$ is \textbf{arithmetically rigid} if every number field $L$ such that $(K,V_K^\infty)$ and $(L,V_L^\infty)$ are locally equivalent is isomorphic to $K$. By \cite{Per}, arithmetically equivalent number fields are isomorphic when one of them is Galois over $\Q$ or has degree at most $6$ over $\Q$. In particular, such fields are arithmetically rigid.

For convenience and conciseness, we will often package the information of a finite collection of number fields $K_1,\dots,K_n$ into an \'etale algebra $E = K_1 \oplus K_2 \oplus \dots \oplus K_n$ over $\Q$. We then define the places of $E$ as the disjoint union of the places of the $K_i$, $V_E = \bigsqcup_i V_{K_i}$, and similarly define $V^\infty_E$, $V^f_E$, and $V_{E,S}$ for $S$ a finite subset of $V_E$. For a place $v \in V_E$ coming from $V_{K_i}$, we define $E_v = (K_i)_v$ and again abuse notation and write $v$ for the ring homomorphism $E \to E_v$. We define adele rings $\A_E$, $\A_E^f$, and $\A_{E,S}$ analogously. We say that \'etale algebras $E$ and $F$ are \textbf{locally equivalent} if there is a bijection $b\colon V_E \to V_F$ such that $E_v \cong F_{b(v)}$ as topological fields for each $v \in V_E$. For finite subsets $S \subset V_E$ and $T \subset V_F$, we define local equivalence of $(E,S)$ and $(F,T)$ similarly. We recall that the functor $E \mapsto \Hom_{\Q}(E,\overline{\Q})$ is an anti-equivalence between the category of finite \'etale $\Q$--algebras and the category of finite sets with a continuous action of $\Gal(\overline{\Q}/\Q)$. Under this anti-equivalence, the fields correspond to the transitive sets, and for a subfield $K \subset \overline{\Q}$ which is finite over $\Q$, the set $\Hom_\Q(K,\overline{\Q})$ is identified with $\Gal(\overline{\Q}/\Q)/\Gal(\overline{\Q}/K)$. The same holds with $\Q$ replaced by $\Q_p$. Finally, for a prime $p$, the orbits of $\Gal(\overline{\Q_p}/\Q_p)$ on $\Hom_\Q(E,\overline{\Q_p})$ are in bijection with the places of $E$ over $p$ and
\begin{equation}\label{Eq:LocalDecomp}
E \otimes_\Q \Q_p \cong \prod_{v \mid p} E_v.
\end{equation}

\begin{ex}
One can verify that $E = \Q(\sqrt{5},\sqrt{29}) \oplus \Q \oplus \Q$ and $F = \Q(\sqrt{5}) \oplus \Q(\sqrt{29}) \oplus \Q(\sqrt{145})$ are locally equivalent. Notice that none of the factor fields of $E$ are locally equivalent to a factor field of $F$, showing that local equivalence of \'etale algebras is a strictly broader phenomenon than the local equivalence of fields.
\end{ex}

The previous example shows that the factor fields of locally equivalent \'etale algebras need not correspond. The number of factors, however, is an invariant. We will use this in the following form.

\begin{lemma}\label{L:EtaleField}
If $K$ is a number field and $E$ is a finite \'etale $\Q$--algebra such that $E \otimes_\Q \Q_p \cong K \otimes_\Q \Q_p$ as $\Q_p$--algebras for all but finitely many primes $p$, then $E$ is a field and is arithmetically equivalent to $K$. Moreover, if $K$ is a Galois extension of $\Q$, then $E \cong K$.
\end{lemma}

\begin{proof}
Let $M \subset \overline{\Q}$ be a finite Galois extension of $\Q$ which contains the images of all of the homomorphisms from $K$ and $E$ to $\overline{\Q}$ and set $\mathcal{G} = \Gal(M/\Q)$. The group $\mathcal{G}$ acts on the finite sets $X_K = \Hom_\Q(K,M)$ and $X_E = \Hom_\Q(E,M)$, and the action on $X_K$ is transitive. Let $p$ be a prime which is unramified in $M$ and for which $E \otimes_\Q \Q_p \cong K \otimes_\Q \Q_p$. For a Frobenius element $\sigma_p \in \mathcal{G}$ over $p$, the lengths of the cycles of $\sigma_p$ on $X_K$ are the degrees over $\Q_p$ of the factors of $K \otimes_\Q \Q_p$ and likewise for $E$. Hence $\sigma_p$ has the same number of fixed points on $X_K$ and on $X_E$. By the Chebotarev density theorem (see \cite[Ch.~V, Theorem 10.4]{Jan}), every element of $\mathcal{G}$ is a Frobenius element over infinitely many primes. Therefore, the permutation characters of $\mathcal{G}$ on $X_K$ and $X_E$ are equal. As the number of orbits of $\mathcal{G}$ is the multiplicity of the trivial character in the permutation character, $\mathcal{G}$ acts transitively on $X_E$ and so $E$ is a field. The fields $E$ and $K$ are arithmetically equivalent by the characterization recalled above. Assume now that $K$ is Galois over $\Q$ and let $H_K$ and $H_E$ be the stabilizers in $\mathcal{G}$ of a point of $X_K$ and of a point of $X_E$, respectively. As $H_K$ is normal in $\mathcal{G}$, an element of $\mathcal{G}$ has a fixed point on $X_K$ if and only if it is in $H_K$. Each element of $H_E$ has a fixed point on $X_E$, hence on $X_K$, and so $H_E \leq H_K$. As $\abs{X_E} = \abs{X_K}$, we have $H_E = H_K$ and so $E \cong K$.
\end{proof}

\subsection{Algebraic groups}\label{SS:AlgGroups}

By an \textbf{algebraic group over a field $K$}, we mean an affine group scheme of finite type over $K$. As $K$ has characteristic zero, algebraic groups are smooth and, in particular, reduced. Given a $K$--algebraic group $\B{G}$ and an extension $F/K$, we will write $\B{G}_F$ for the base change of $\B{G}$ to $F$ and $\B{G}(F)$ for the group of $F$--points of $\B{G}$. We say that a subset of $\B{G}(F)$ is Zariski dense in $\B{G}$ if it is not contained in a proper closed subscheme of $\B{G}_F$. We denote the center of $\B{G}$ by $\mathrm{Z}(\B{G})$ and the group of automorphisms of the $F$--algebraic group $\B{G}_F$ by $\Aut(\B{G}_F)$. A connected algebraic group $\B{G}$ is \textbf{absolutely almost simple} if $\B{G}_{\overline{K}}$ is non-commutative and has no proper connected normal subgroups of positive dimension, and a semisimple algebraic group is \textbf{adjoint} if its center is trivial. An absolutely almost simple group $\B{G}$ has finite center and the quotient $\B{G}/\mathrm{Z}(\B{G})$ is adjoint. Two subgroups of a group are \textbf{commensurable} if their intersection has finite index in both. For a morphism of fields $\sigma\colon K \to L$, we will write $^\sigma \B{G}$ for the base change of $\B{G}$ to $L$ along $\sigma$, and abuse notation to also write $\sigma\colon \B{G}(K) \to {^\sigma \B{G}(L)}$ for the induced homomorphism of abstract groups. For a $K$--homomorphism $f\colon \B{G} \to \B{H}$ of $K$--algebraic groups, we will write ${^\sigma f}\colon {^\sigma\B{G}} \to {^\sigma\B{H}}$ for the base change of $f$ along $\sigma$, which satisfies the property that if $g \in \B{G}(K)$ and $h \in \B{H}(K)$ with $f(g)=h$, then ${^\sigma f}(\sigma(g)) = \sigma(h)$. When $\B{G}$ is defined over a subfield $K_0$ of $K$ and $\sigma$ is the identity on $K_0$, the group $^\sigma(\B{G}_K)$ is canonically identified with $\B{G}_L$ and $\sigma\colon \B{G}(K) \to \B{G}(L)$ is given by applying $\sigma$ to the coordinates of a point. In particular, the group $\Gal(\overline{K_0}/K_0)$ acts on $\B{G}(\overline{K_0})$ and on $\Aut(\B{G}_{\overline{K_0}})$, where the latter action is given by $\alpha \mapsto {^\sigma\alpha} = \sigma \circ \alpha \circ \sigma^{-1}$. Let $\B{G}$ be an algebraic group over $K$ and let $L$ be a field with $K \subset L \subset \overline{K}$. An \textbf{$L$--form of $\B{G}$} is a pair $(\B{H},\theta)$ where $\B{H}$ is an algebraic group over $L$ and $\theta\colon \B{H}_{\overline{K}} \to \B{G}_{\overline{K}}$ is an isomorphism of algebraic groups over $\overline{K}$. We will often suppress $\theta$ from the notation and view $\B{H}(L)$ as a subgroup of $\B{G}(\overline{K})$ via $\theta$. We will construct forms using the following version of Galois descent (see \cite[Ch.~III, \S 1]{Ser-GC}). Let $L'/L$ be a finite Galois extension with $K \subset L \subset L' \subset \overline{K}$ and suppose that for each $\sigma \in \Gal(L'/L)$ we are given $a_\sigma \in \Aut(\B{G}_{L'})$ such that the cocycle condition
\begin{equation}\label{Eq:Cocycle}
a_{\sigma\tau} = a_\sigma \circ {^\sigma a_\tau}
\end{equation}
holds for all $\sigma,\tau \in \Gal(L'/L)$. Then there is an $L$--form $(\B{H},\theta)$ of $\B{G}$ with $\theta$ defined over $L'$ such that
\[ \theta(\B{H}(L)) = \set{g \in \B{G}(L')~:~a_\sigma(\sigma(g)) = g \text{ for all } \sigma \in \Gal(L'/L)}. \]

The following lemma will be used repeatedly to descend morphisms. It can also be deduced from \cite[1.4]{BT}.

\begin{lemma}\label{L:Descent}
Let $K \subset F$ be fields, let $X,Y$ be reduced affine schemes of finite type over $K$, and let $D \subset X(K)$ be a subset which is Zariski dense in $X_F$. If $f\colon X_F \to Y_F$ is a morphism over $F$ such that $f(D) \subset Y(K)$, then there is a unique morphism $f_0\colon X \to Y$ over $K$ with $f = (f_0)_F$. If $f$ is an isomorphism, then $f_0$ is an isomorphism.
\end{lemma}

\begin{proof}
Let $K[X]$ and $K[Y]$ denote the coordinate rings of $X$ and $Y$ so that $F \otimes_K K[X]$ is the coordinate ring of $X_F$. We fix a basis $\set{e_i}_{i \in I}$ of $F$ as a $K$--vector space with $e_{i_0} = 1$ for some $i_0 \in I$. Given $\phi \in K[Y]$, we can write $f^\ast\phi = \sum_i e_i \otimes h_i$ with $h_i \in K[X]$ and all but finitely many $h_i$ equal to zero. For $d \in D$, we have $h_i(d) \in K$ and $\sum_i h_i(d)e_i = \phi(f(d)) \in K$. Hence $h_i(d) = 0$ for all $i \ne i_0$ and all $d \in D$. As $D$ is Zariski dense, $h_i = 0$ for all $i \ne i_0$ and so $f^\ast\phi \in K[X]$. Thus $f^\ast$ restricts to a homomorphism of $K$--algebras $K[Y] \to K[X]$, which defines $f_0$. The uniqueness is clear. For the last assertion, we apply what we have proven to $f^{-1}$ and the subset $f(D)$ of $Y(K)$, which is Zariski dense in $Y_F$ since $f$ is an isomorphism.
\end{proof}

In particular, if $(\B{H},\theta)$ and $(\B{H}',\theta')$ are $L$--forms of $\B{G}$ and there is a subgroup of $\theta(\B{H}(L)) \cap \theta'(\B{H}'(L))$ which is Zariski dense in $\B{G}$, then $(\theta')^{-1} \circ \theta$ is defined over $L$ and so is an isomorphism of $L$--algebraic groups $\B{H} \to \B{H}'$. We will define an algebraic group $\B{H}$ over an \'etale algebra $E = F_1 \oplus \dots \oplus F_n$ as a collection of algebraic groups $\B{H}_i$ defined over the number fields $F_i$. The $E$--points are $\B{H}(E) = \prod_i \B{H}_i(F_i)$ and, if $v \in V_E$ is a place coming from $F_i$, the $E_v$--points are $\B{H}(E_v) = \B{H}_i((F_i)_v)$. For a finite subset $S$ of $V_E$ which contains $V_E^\infty$, the group $\B{H}(\A_{E,S})$ is the restricted product of the groups $\B{H}(E_v)$ over $v \in V_{E,S}$ with respect to the compact open subgroups $\B{H}(\mathcal{O}_v) = \B{H}(E_v) \cap \GL(N,\mathcal{O}_v)$, where we have fixed a closed embedding of each $\B{H}_i$ in $\GL_N$ over $F_i$. Changing the embeddings changes $\B{H}(\mathcal{O}_v)$ for only finitely many $v$ and so $\B{H}(\A_{E,S})$ does not depend on this choice. We use the same conventions for an algebraic group over a number field. If $\B{G}$ is an algebraic group over $\Q$, we say that $\B{H}$ is an \textbf{$E$--form of $\B{G}$} when each $\B{H}_i$ is a $F_i$--form of $\B{G}$, by which we mean that $\B{H}_i$ and $\B{G}$ become isomorphic over an algebraic closure of $F_i$. In this case, for every embedding $\tau$ of $F_i$ in an algebraically closed field $\Omega$, the groups ${^\tau\B{H}_i}$ and $\B{G}_\Omega$ are isomorphic over $\Omega$. We will usually denote an $E$--form of $\B{G}$ by $\B{G}_E$ and its component over a factor $F$ of $E$ by $\B{G}_F$. This should not be confused with a base change.

\subsection{The classical topology}\label{SS:Classical}

Let $\Omega$ be either $\C$ with its usual absolute value or $\overline{\Q_p}$ with the unique absolute value extending the $p$--adic absolute value on $\Q_p$. The space $\Omega^n$ inherits a metric from that of $\Omega$ given by the sup-norm on the coordinates. For $X$ an affine variety over $\Omega$, any closed embedding of $X$ in affine $n$--space induces a metric on the points $X(\Omega)$. Distinct embeddings will generally give distinct metrics, but the coordinate functions of one embedding are polynomials in the coordinate functions of any other. Hence the induced topology on $X(\Omega)$, which we will call the \textbf{classical topology}, and the collection of \textbf{bounded} subsets of $X(\Omega)$ do not depend on the embedding. When $\Omega = \overline{\Q_p}$, the field $\Omega$ is the increasing union of the finite extensions $K$ of $\Q_p$ in $\Omega$, each of which is a closed, locally compact subfield of $\Omega$. If $X$ is defined over such an extension $K_0$, then $X(\Omega)$ is the increasing union of the closed, locally compact subspaces $X(K)$ over the finite extensions $K$ of $K_0$ in $\Omega$, and a subset of $X(K)$ is bounded if and only if it has compact closure. The field $\overline{\Q_p}$ itself is neither complete nor locally compact. We denote the ring of integers of $\overline{\Q_p}$ by $\overline{\Z_p}$. Every element of $\Gal(\overline{\Q_p}/\Q_p)$ preserves the absolute value and so, when $X$ is defined over $\Q_p$, the group $\Gal(\overline{\Q_p}/\Q_p)$ acts on $X(\overline{\Q_p})$ by homeomorphisms which preserve bounded sets.

\begin{lemma}\label{L:Compact}
Let $\B{G}$ be an algebraic group over $\overline{\Q_p}$ and let $C$ be a subgroup of $\B{G}(\overline{\Q_p})$.
\begin{itemize}
\item[(1)]
If $C$ is compact in the classical topology, then $C \leq \B{G}(K)$ for some finite extension $K$ of $\Q_p$ in $\overline{\Q_p}$ over which $\B{G}$ is defined. In particular, $C$ is a profinite group.
\item[(2)]
If $C$ is finitely generated, then $C$ is bounded if and only if the closure of $C$ is compact.
\item[(3)]
If $\B{G}$ is a closed subgroup of $\GL_N$ and $C$ is bounded and either compact or finitely generated, then there exists $h \in \GL(N,\overline{\Q_p})$ such that $hCh^{-1} \leq \GL(N,\overline{\Z_p})$.
\end{itemize}
\end{lemma}

\begin{proof}
For (1), there are only countably many finite extensions of $\Q_p$ in $\overline{\Q_p}$ and so we can choose an increasing sequence $K_1 \subset K_2 \subset \dots$ of finite extensions of $\Q_p$ with union $\overline{\Q_p}$ such that $\B{G}$ is defined over $K_1$. The subgroups $C \cap \B{G}(K_n)$ are closed in $C$ and their union is $C$. By the Baire category theorem, there exists $n$ such that $C \cap \B{G}(K_n)$ has non-empty interior in $C$ and so is an open subgroup of the compact group $C$. Hence $C \cap \B{G}(K_n)$ has finite index in $C$ and we can take $K$ to be the extension of $K_n$ generated by the coordinates of a finite set of coset representatives. As $\B{G}(K)$ is a totally disconnected, locally compact group, the compact group $C$ is profinite. For (2), if $C$ is finitely generated, then $C \leq \B{G}(K)$ for some finite extension $K$ of $\Q_p$ and the claim follows from the fact that a subset of $\B{G}(K)$ is bounded if and only if it has compact closure. For (3), by (1) and (2) the closure of $C$ is a compact subgroup of $\GL(N,K)$ for some finite extension $K$ of $\Q_p$ with ring of integers $\mathcal{O}_K$. The $\mathcal{O}_K$--submodule of $K^N$ generated by the images of $\mathcal{O}_M^N$ under the elements of $C$ is then a lattice which is stable under $C$, and we can take $h \in \GL(N,K)$ to be any element that maps this lattice to $\mathcal{O}_K^N$.
\end{proof}

\section{Fields of definition for subgroups of algebraic groups}\label{S:FieldDef}

The goal of this section is to establish the existence of minimal fields of definition within Galois extensions, for which Galois descent is sufficient. We will also establish some properties of these minimal fields of definition. When the algebraic group is connected and has finite center, and the subgroup is finitely generated, we will also construct a minimal invariant field of definition. For Zariski dense subgroups of semisimple groups, the existence of a smallest field of definition for the image under the adjoint representation was established by Vinberg \cite{Vin71} (see also \cite{Vin} for subgroups of $\PSL_2$). Throughout this section $K$ will be a field, $\B{G}$ will be an algebraic group over $K$, and $\Gamma \leq \B{G}(\overline{K})$ will be a subgroup with the following two properties.
\begin{itemize}
\item[(FD1)]
$\Gamma$ is Zariski dense in $\B{G}$.
\item[(FD2)]
There is a finite extension $K'$ of $K$ in $\overline{K}$ such that $\Gamma \leq \B{G}(K')$.
\end{itemize}
Enlarging $K'$, we can and will assume that $K'$ is a Galois extension of $K$. Condition (FD2) holds whenever $\Gamma$ is finitely generated and, by Lemma \ref{L:Compact}, whenever $K = \Q_p$ and $\Gamma$ is compact in the classical topology. In this setting, we will call a field $L$ with $K \subset L \subset \overline{K}$ a \textbf{field of definition of $\Gamma$} if there is an $L$--form $(\B{H},\theta)$ of $\B{G}$ such that $\Gamma \leq \theta(\B{H}(L))$. When $L$ is a field of definition, the $L$--form $(\B{H},\theta)$ is uniquely determined up to a unique isomorphism over $L$ by Lemma \ref{L:Descent}. Consequently, we will denote $\B{H}$ by $\B{G}_{\Gamma,L}$.

\subsection{Minimal field of definition}

We let $H_\Gamma \subset \Gal(\overline{K}/K)$ be the subset consisting of those $\sigma$ for which there is an automorphism $a_\sigma \in \Aut(\B{G}_{\overline{K}})$ such that $a_\sigma \circ \sigma\colon \B{G}(\overline{K}) \to \B{G}(\overline{K})$ is the identity on $\Gamma$.

\begin{lemma}\label{L:HGamma}
\quad
\begin{itemize}
\item[(1)]
For each $\sigma \in H_\Gamma$, the automorphism $a_\sigma$ is unique.
\item[(2)]
The set $H_\Gamma$ is an open subgroup of $\Gal(\overline{K}/K)$ which contains $\Gal(\overline{K}/K')$, and the cocycle condition \eqref{Eq:Cocycle} holds for all $\sigma,\tau \in H_\Gamma$.
\item[(3)]
For each $\sigma \in H_\Gamma$, the automorphism $a_\sigma$ is defined over $K'$ and depends only on the restriction of $\sigma$ to $K'$.
\end{itemize}
\end{lemma}

\begin{proof}
For (1), each $\sigma \in \Gal(\overline{K}/K)$ maps the $\overline{K}$--points of a closed subscheme $Z$ of $\B{G}_{\overline{K}}$ onto the $\overline{K}$--points of the closed subscheme ${^\sigma Z}$. Hence $\sigma(\Gamma)$ is Zariski dense in $\B{G}$, and two automorphisms of $\B{G}_{\overline{K}}$ that agree on $\sigma(\Gamma)$ are equal. For (2), let $\sigma, \tau \in H_\Gamma$ and $\gamma \in \Gamma$. We have $a_\sigma(\sigma(\gamma)) = \gamma$ and $a_\tau(\tau(\gamma)) = \gamma$. Consequently,
\[ ({^\sigma a_\tau})(\sigma(\tau(\gamma))) = \sigma(a_\tau(\tau(\gamma))) = \sigma(\gamma) \]
and hence $a_\sigma(({^\sigma a_\tau})(\sigma\tau(\gamma))) = \gamma$. So $\sigma \tau \in H_\Gamma$ with $a_{\sigma \tau} = a_\sigma \circ {^\sigma a_\tau}$ as the cocycle condition requires. Similarly, as $a_\sigma^{-1}(\gamma) = \sigma(\gamma)$, we have
\[ \paren{{^{\sigma^{-1}}(a_\sigma^{-1})}}(\sigma^{-1}(\gamma)) = \sigma^{-1}(a_\sigma^{-1}(\gamma)) = \gamma \]
and so $\sigma^{-1} \in H_\Gamma$ with $a_{\sigma^{-1}} = {^{\sigma^{-1}}(a_\sigma^{-1})}$. Thus $H_\Gamma$ is a subgroup. If $\sigma \in \Gal(\overline{K}/K')$, then $\sigma$ is the identity on $\Gamma$ by (FD2) and so $\sigma \in H_\Gamma$ with $a_\sigma$ the identity. Therefore, $H_\Gamma$ is a union of cosets of the open subgroup $\Gal(\overline{K}/K')$ and so is open. For (3), as $K'$ is Galois over $K$, the set $\sigma(\Gamma)$ is a Zariski dense subset of $\B{G}(K')$ which $a_\sigma$ maps onto the Zariski dense subset $\Gamma$ of $\B{G}(K')$. By Lemma \ref{L:Descent} applied to the extension $\overline{K}/K'$, the automorphism $a_\sigma$ is defined over $K'$. If $\tau \in \Gal(\overline{K}/K')$, then $a_{\sigma\tau} = a_\sigma \circ {^\sigma a_\tau} = a_\sigma$.
\end{proof}

\begin{prop} \label{field-of-def}
Let $L_\Gamma$ be the fixed field of $H_\Gamma$. Then $L_\Gamma$ is a finite extension of $K$ which is contained in $K'$, and a field $L$ with $K \subset L \subset \overline{K}$ is a field of definition of $\Gamma$ if and only if $L_\Gamma \subset L$. In particular, $L_\Gamma$ is the unique minimal field of definition of $\Gamma$.
\end{prop}

\begin{proof}
By Lemma \ref{L:HGamma} (2), the subgroup $H_\Gamma$ is open, hence closed and of finite index, and it contains $\Gal(\overline{K}/K')$. By Galois theory, $L_\Gamma$ is a finite extension of $K$ contained in $K'$ and $\Gal(\overline{K}/L_\Gamma) = H_\Gamma$. Suppose that $L_\Gamma \subset L$ and let $L' = LK'$, which is a finite Galois extension of $L$. Each $\sigma \in \Gal(\overline{K}/L)$ is in $H_\Gamma$ and, by Lemma \ref{L:HGamma} (3), the automorphism $a_\sigma$ is defined over $L'$ and depends only on the restriction of $\sigma$ to $L'$. By Lemma \ref{L:HGamma} (2), we obtain a family of automorphisms of $\B{G}_{L'}$ indexed by $\Gal(L'/L)$ which satisfies the cocycle condition \eqref{Eq:Cocycle}. Galois descent provides an $L$--form $(\B{H},\theta)$ of $\B{G}$ such that $\theta(\B{H}(L))$ consists of the elements $g \in \B{G}(L')$ with $a_\sigma(\sigma(g)) = g$ for all $\sigma \in \Gal(L'/L)$. As every $a_\sigma \circ \sigma$ is the identity on $\Gamma$, we see $\Gamma \leq \theta(\B{H}(L))$ and so $L$ is a field of definition of $\Gamma$. Conversely, suppose that $L$ is a field of definition of $\Gamma$ with associated $L$--form $(\B{H},\theta)$. For $\sigma \in \Gal(\overline{K}/L)$, we set $a_\sigma = \theta \circ ({^\sigma\theta})^{-1} \in \Aut(\B{G}_{\overline{K}})$. If $\gamma \in \Gamma$ and $\gamma = \theta(h)$ with $h \in \B{H}(L)$, then ${^\sigma\theta}(h) = {^\sigma\theta}(\sigma(h)) = \sigma(\theta(h)) = \sigma(\gamma)$ and so $a_\sigma(\sigma(\gamma)) = \theta(h) = \gamma$. Hence $\Gal(\overline{K}/L) \leq H_\Gamma$ and so $L_\Gamma \subset L$.
\end{proof}

We call $L_\Gamma$ \textbf{the minimal field of definition of $\Gamma$} and we denote the $L_\Gamma$--form $\B{G}_{\Gamma,L_\Gamma}$ by $\B{G}_\Gamma$. By uniqueness, for every field of definition $L$, the $L$--form $\B{G}_{\Gamma,L}$ is the base change of $\B{G}_\Gamma$ to $L$. We will mostly be concerned with the cases $K = \Q$ and $K = \Q_p$. The minimal field of definition and the associated form are insensitive to automorphisms of $\B{G}$.

\begin{lemma}\label{L:FDAut}
If $\alpha \in \Aut(\B{G}_{\overline{K}})$, then $\alpha(\Gamma)$ satisfies (FD1) and (FD2), $H_{\alpha(\Gamma)} = H_\Gamma$, and $L_{\alpha(\Gamma)} = L_\Gamma$. Moreover, if $(\B{H},\theta)$ is the $L_\Gamma$--form associated to $\Gamma$, then $(\B{H},\alpha \circ \theta)$ is the $L_\Gamma$--form associated to $\alpha(\Gamma)$.
\end{lemma}

\begin{proof}
The subgroup $\alpha(\Gamma)$ is Zariski dense in $\B{G}$ and is contained in $\B{G}(K'')$ for any finite extension $K''$ of $K'$ over which $\alpha$ is defined. For $\sigma \in H_\Gamma$ and $\gamma \in \Gamma$, we have $({^\sigma\alpha})(\sigma(\gamma)) = \sigma(\alpha(\gamma))$ and so
\[ \paren{\alpha \circ a_\sigma \circ ({^\sigma\alpha})^{-1}}(\sigma(\alpha(\gamma))) = \alpha(a_\sigma(\sigma(\gamma))) = \alpha(\gamma). \]
Hence $H_\Gamma \leq H_{\alpha(\Gamma)}$, and applying this to $\alpha^{-1}$ and $\alpha(\Gamma)$ gives equality. The last assertion is clear since $\alpha(\Gamma) \leq (\alpha \circ \theta)(\B{H}(L_\Gamma))$.
\end{proof}

We next record how the minimal field of definition behaves under closures and under passage from $\overline{\Q}$ to $\overline{\Q_p}$.

\begin{prop}\label{P:FDClosure}
If $K = \Q_p$ and $\overline{\Gamma}$ is the closure of $\Gamma$ in the classical topology of $\B{G}(\overline{\Q_p})$, then $\overline{\Gamma}$ satisfies (FD1) and (FD2), the minimal fields of definition of $\Gamma$ and $\overline{\Gamma}$ are the same, and $\B{G}_\Gamma = \B{G}_{\overline{\Gamma}}$.
\end{prop}

\begin{proof}
As $\B{G}(K')$ is closed in $\B{G}(\overline{\Q_p})$, we have $\overline{\Gamma} \leq \B{G}(K')$. Any $\sigma \in \Gal(\overline{\Q_p}/\Q_p)$ acts continuously in the classical topology on $\B{G}(\overline{\Q_p})$ and every $\alpha \in \Aut(\B{G}_{\overline{\Q_p}})$ is continuous in the classical topology. So $\alpha \circ \sigma$ is the identity on $\Gamma$ if and only if it is the identity on $\overline{\Gamma}$. Hence $H_\Gamma = H_{\overline{\Gamma}}$ with the same automorphisms $a_\sigma$, and the claim follows from the construction in the proof of Proposition \ref{field-of-def}.
\end{proof}

\begin{prop}\label{P:FDLocal}
If $K = \Q$, $L = L_\Gamma$ is the minimal field of definition of $\Gamma \leq \B{G}(\overline{\Q})$, and $v\colon \overline{\Q} \to \overline{\Q_p}$ is an embedding of fields, then $v(\Gamma) \leq \B{G}(\overline{\Q_p})$ satisfies (FD1) and (FD2) with respect to $\Q_p$ and the minimal field of definition of $v(\Gamma)$ is $L_v$, the closure of $v(L)$ in $\overline{\Q_p}$. Moreover, the associated $L_v$--form $\B{G}_{v(\Gamma)}$ is isomorphic over $L_v$ to the base change of $\B{G}_\Gamma$ along $v\colon L \to L_v$.
\end{prop}

\begin{proof}
The argument in the proof of Lemma \ref{L:Descent} shows that a regular function on $\B{G}_{\overline{\Q_p}}$ which vanishes on $v(\Gamma)$ is zero and so $v(\Gamma)$ is Zariski dense. Also, $v(\Gamma) \leq \B{G}(v(K')\Q_p)$ and $v(K')\Q_p$ is a finite extension of $\Q_p$. As $v(\overline{\Q})$ is the algebraic closure of $\Q$ in $\overline{\Q_p}$, each $\sigma \in \Gal(\overline{\Q_p}/\Q_p)$ preserves $v(\overline{\Q})$ and we obtain an injective homomorphism
\[ r\colon \Gal(\overline{\Q_p}/\Q_p) \longrightarrow \Gal(\overline{\Q}/\Q), \quad \sigma \circ v = v \circ r(\sigma). \]
We claim that $H_{v(\Gamma)} = r^{-1}(H_\Gamma)$. If $r(\sigma) \in H_\Gamma$ and $a = a_{r(\sigma)}$, then for all $\gamma \in \Gamma$ we have
\[ {^v a}(\sigma(v(\gamma))) = {^v a}(v(r(\sigma)(\gamma))) = v(a(r(\sigma)(\gamma))) = v(\gamma) \]
and so $\sigma \in H_{v(\Gamma)}$. Conversely, let $\sigma \in H_{v(\Gamma)}$ and let $b \in \Aut(\B{G}_{\overline{\Q_p}})$ be such that $b(\sigma(v(\gamma))) = v(\gamma)$ for all $\gamma \in \Gamma$. Then $b$ maps the Zariski dense subset $\sigma(v(\Gamma)) = v(r(\sigma)(\Gamma))$ of $\B{G}(v(\overline{\Q}))$ onto the Zariski dense subset $v(\Gamma)$ of $\B{G}(v(\overline{\Q}))$. By Lemma \ref{L:Descent} applied to the extension $\overline{\Q_p}/v(\overline{\Q})$, there exists $a \in \Aut(\B{G}_{\overline{\Q}})$ with $b = {^v a}$. Then $v(a(r(\sigma)(\gamma))) = v(\gamma)$ for all $\gamma \in \Gamma$ and so $r(\sigma) \in H_\Gamma$. By the claim, $\sigma \in H_{v(\Gamma)}$ if and only if $r(\sigma)$ fixes $L$ pointwise, which holds if and only if $\sigma$ fixes $v(L)\Q_p$ pointwise. Hence the minimal field of definition of $v(\Gamma)$ is $v(L)\Q_p$, which is a finite extension of $\Q_p$ and so is the closure $L_v$ of $v(L)$ in $\overline{\Q_p}$. Finally, if $(\B{H},\theta)$ is the $L$--form associated to $\Gamma$, then the base change of $\B{H}$ along $v\colon L \to L_v$ together with ${^v\theta}$ is an $L_v$--form of $\B{G}$ whose $L_v$--points contain $v(\Gamma)$, and so it is isomorphic to $\B{G}_{v(\Gamma)}$ over $L_v$ by uniqueness.
\end{proof}

\subsection{Minimal invariant field of definition}

We will now maintain our setup involving $K$, $\B{G}$ over $K$, and $\Gamma \leq \B{G}(\overline{K})$, but will add the assumptions that $\B{G}$ is connected with finite center and that $\Gamma$ is finitely generated. As $\B{G}$ is connected, every finite index subgroup of $\Gamma$ is Zariski dense in $\B{G}$. We will say that a field $L$ with $K \subset L \subset \overline{K}$ is an \textbf{invariant field of definition of $\Gamma$} if $L$ is a field of definition of a finite index subgroup of $\Gamma$. We begin with the following helpful fact (see also \cite[Ch.~VII, \S 5]{Mar}).

\begin{lemma} \label{homs-finite-difference}
Let $K$ be a field, $\B{G}$ be a connected algebraic group over $K$, $\Gamma \leq \B{G}(K)$ be a Zariski dense subgroup, and $f\colon \Gamma \to \B{G}(K)$ be a homomorphism. If $f$ restricts to the identity on a finite index subgroup of $\Gamma$, then there is a homomorphism $\chi\colon \Gamma \to \mathrm{Z}(\B{G})(K)$ so that $f(\gamma) = \chi(\gamma)\gamma$ for all $\gamma \in \Gamma$. In particular, if $\B{G}$ has trivial center, then $f$ is the identity.
\end{lemma}

\begin{proof}
Replacing the finite index subgroup with the intersection of its conjugates, we can assume that $f$ is the identity on a normal subgroup $\Gamma_1$ of finite index in $\Gamma$. For $\gamma \in \Gamma$ and $\delta \in \Gamma_1$, we have
\[ f(\gamma)\delta f(\gamma)^{-1} = f(\gamma\delta\gamma^{-1}) = \gamma\delta\gamma^{-1} \]
and so $\chi(\gamma) = \gamma^{-1}f(\gamma)$ centralizes $\Gamma_1$. As $\Gamma_1$ is Zariski dense in $\B{G}$, we have $\chi(\gamma) \in \mathrm{Z}(\B{G})(K)$. Finally, for $\gamma,\gamma' \in \Gamma$, we have
\[ \chi(\gamma\gamma') = (\gamma')^{-1}\gamma^{-1}f(\gamma)f(\gamma') = (\gamma')^{-1}\chi(\gamma)f(\gamma') = \chi(\gamma)\chi(\gamma') \]
and so $\chi$ is a homomorphism.
\end{proof}

\begin{thm}\label{T:InvField}
If $\Gamma_0$ is the intersection of the kernels of all of the homomorphisms $\Gamma \to \mathrm{Z}(\B{G})(\overline{K})$, which is a subgroup of finite index in $\Gamma$, then the minimal field of definition $L_{\Gamma_0}$ of $\Gamma_0$ is contained in the minimal field of definition $L_{\Gamma_1}$ of every finite index subgroup $\Gamma_1$ of $\Gamma$. Consequently, a field $L$ with $K \subset L \subset \overline{K}$ is an invariant field of definition of $\Gamma$ if and only if $L_{\Gamma_0} \subset L$. Moreover, the minimal field of definition $L_\Gamma$ of $\Gamma$ is a finite extension of $L_{\Gamma_0}$.
\end{thm}

\begin{proof}
As $\B{G}$ has finite center and $\Gamma$ is finitely generated, the group $\Hom(\Gamma,\mathrm{Z}(\B{G})(\overline{K}))$ is finite and so $\Gamma_0$ has finite index in $\Gamma$. Let $\Gamma_1$ be a finite index subgroup of $\Gamma$ and let $\sigma \in H_{\Gamma_1}$. The map $f\colon \Gamma \to \B{G}(\overline{K})$ given by $f(\gamma) = a_\sigma(\sigma(\gamma))$ is a homomorphism which restricts to the identity on $\Gamma_1$. By Lemma \ref{homs-finite-difference}, there is a homomorphism $\chi\colon \Gamma \to \mathrm{Z}(\B{G})(\overline{K})$ with $f(\gamma) = \chi(\gamma)\gamma$ for all $\gamma \in \Gamma$. As $\chi$ is trivial on $\Gamma_0$, the map $a_\sigma \circ \sigma$ is the identity on $\Gamma_0$ and so $\sigma \in H_{\Gamma_0}$. Hence $H_{\Gamma_1} \leq H_{\Gamma_0}$ and so $L_{\Gamma_0} \subset L_{\Gamma_1}$. The characterization of the invariant fields of definition now follows from Proposition \ref{field-of-def}. Finally, $L_\Gamma$ is a finite extension of $K$ which contains $L_{\Gamma_0}$.
\end{proof}

We call $L_{\Gamma_0}$ \textbf{the minimal invariant field of definition of $\Gamma$}. The proof of Theorem \ref{T:InvField} shows that, for every $\sigma \in \Gal(\overline{K}/L_{\Gamma_0})$ and every $\gamma \in \Gamma$, the elements $a_\sigma(\sigma(\gamma))$ and $\gamma$ differ by a central element. Consequently, the image of $\Gamma$ in the quotient of $\B{G}$ by its center is fixed by the descent datum that defines the quotient of $\B{G}_{\Gamma_0}$ by its center, and so it is contained in the $L_{\Gamma_0}$--points of this quotient. We note that these points can properly contain the image of the $L_{\Gamma_0}$--points of $\B{G}_{\Gamma_0}$. For $\B{G} = \SL_2$ and $K = \Q$, this recovers the fact that the image of $\Gamma$ in $\PSL(2,\C)$ is contained in the image of the group of invertible elements of the invariant quaternion algebra (see \cite[Ch.~3]{MR}).

\section{Bounded and rigid representations of finitely generated groups}\label{S:Rigid}

This section introduces the two classes of representations that the paper is built around. Bounded representations are the representations over $p$--adic fields that extend to the profinite completion, and rigid representations are the representations that are isolated in the representation variety. The main results of the section are that boundedness is an open condition (Theorem \ref{T:BddOpen}), that rigidity can be detected in the classical topology (Theorem \ref{T:LocalRigid}), and that the rigid, Zariski dense representations of a group are parametrized by a single representation over an \'etale algebra (Theorem \ref{T:Universal}). Let $\Gamma$ be a finitely generated group with a fixed finite generating set $\Sigma$ such that $\Sigma = \Sigma^{-1}$, and let $\B{G}$ be a connected algebraic group over $\Q$. The space of representations $X_\B{G} = \Hom(\Gamma,\B{G})$ is an affine scheme of finite type over $\Q$ (not necessarily irreducible) with $X_\B{G}(L) = \Hom(\Gamma, \B{G}(L))$ for any field $L$ containing $\Q$. Explicitly, evaluation on $\Sigma$ identifies $X_\B{G}$ with the closed subscheme of $\B{G}^{\Sigma}$ cut out by the relations of $\Gamma$. As we are only concerned with the points of $X_\B{G}$ over fields, we will always view $X_\B{G}$ with its reduced structure. The conjugation action of $\B{G}$ on itself induces an action of $\B{G}$ on $X_\B{G}$. For a field $F$ containing $\Q$, the group $\Aut(\B{G}_F)$ acts on $X_\B{G}(F)$ by composition, and the action of $\B{G}(F)$ by conjugation is the restriction of this action to the inner automorphisms. We say that $\phi,\psi \in X_\B{G}(F)$ are \textbf{conjugate} if $\psi = g\phi g^{-1}$ for some $g \in \B{G}(F)$ and that $\phi,\psi$ are \textbf{equivalent} if $\psi = \alpha \circ \phi$ for some $\alpha \in \Aut(\B{G}_F)$. We say that $\phi$ is \textbf{Zariski dense} if $\phi(\Gamma)$ is Zariski dense in $\B{G}$.

\subsection{Bounded representations}

We say that a representation $\phi \in X_\B{G}(\overline{\Q_p})$ is \textbf{bounded} if $\phi(\Gamma)$ is a bounded subset of $\B{G}(\overline{\Q_p})$. By Lemma \ref{L:Compact}, this is equivalent to the compactness of the closure of $\phi(\Gamma)$ in the classical topology on $\B{G}(\overline{\Q_p})$. We denote the subset of $X_\B{G}(\overline{\Q_p})$ of bounded representations by $\Hom_{\mathrm{bdd}}(\Gamma, \B{G}(\overline{\Q_p}))$. Throughout, we fix a closed embedding of $\B{G}$ in $\GL_N$ over $\Q$ and equip $\B{G}(\overline{\Q_p})$ with the metric
\[ d(g,h) = \max\set{\norm{g - h}, \abs{\det(g)^{-1} - \det(h)^{-1}}} \]
where $\norm{\cdot}$ is the sup-norm on the entries of a matrix. This metric induces the classical topology on $\B{G}(\overline{\Q_p})$, and the metric $d(\phi,\psi) = \max_{s \in \Sigma} d(\phi(s),\psi(s))$ induces the classical topology on $X_\B{G}(\overline{\Q_p})$.

The following is the analogue over $\overline{\Q_p}$ of \cite[Lemma 3.5 (1)]{McSpit1}.

\begin{thm}\label{T:BddOpen}
The set $\Hom_{\mathrm{bdd}}(\Gamma, \B{G}(\overline{\Q_p}))$ is an open subset of $X_\B{G}(\overline{\Q_p})$ in the classical topology which is stable under the actions of $\Aut(\B{G}_{\overline{\Q_p}})$ and of $\Gal(\overline{\Q_p}/\Q_p)$. More precisely, if $\phi \in X_\B{G}(\overline{\Q_p})$ satisfies $\phi(\Gamma) \leq \GL(N,\overline{\Z_p})$ and $0 < \eps \leq 1$, then every $\psi \in X_\B{G}(\overline{\Q_p})$ with $d(\phi,\psi) < \eps$ satisfies $\psi(\Gamma) \leq \GL(N,\overline{\Z_p})$ and $d(\phi(\gamma),\psi(\gamma)) < \eps$ for all $\gamma \in \Gamma$.
\end{thm}

\begin{proof}
Let $\phi$ and $\psi$ be as in the second assertion and let $I_\eps = \set{x \in \overline{\Z_p}~:~\abs{x} < \eps}$, which is an ideal of $\overline{\Z_p}$. For each $s \in \Sigma$, the entries of $\psi(s)$ differ from the entries of $\phi(s)$ by elements of $I_\eps$ and so $\psi(s)$ has entries in $\overline{\Z_p}$. As $\Sigma = \Sigma^{-1}$, the same holds for $\psi(s)^{-1} = \psi(s^{-1})$ and so $\psi(s) \in \GL(N,\overline{\Z_p})$. Hence $\psi(\Gamma) \leq \GL(N,\overline{\Z_p})$. The compositions of $\phi$ and $\psi$ with the reduction homomorphism $\GL(N,\overline{\Z_p}) \to \GL(N,\overline{\Z_p}/I_\eps)$ agree on $\Sigma$ and so agree on $\Gamma$. Thus $\norm{\phi(\gamma) - \psi(\gamma)} < \eps$ for all $\gamma \in \Gamma$. As $\det(\phi(\gamma))$ and $\det(\psi(\gamma))$ are units of $\overline{\Z_p}$ which are congruent modulo $I_\eps$, their inverses are congruent modulo $I_\eps$ as well, which gives the second assertion.

A polynomial map sends bounded sets to bounded sets and the elements of $\Gal(\overline{\Q_p}/\Q_p)$ preserve bounded sets, which gives the stability under $\Aut(\B{G}_{\overline{\Q_p}})$ and $\Gal(\overline{\Q_p}/\Q_p)$. Finally, let $\phi$ be bounded. By Lemma \ref{L:Compact} (3), there exists $h \in \GL(N,\overline{\Q_p})$ such that $h\phi(\Gamma)h^{-1} \leq \GL(N,\overline{\Z_p})$. If $\psi \in X_\B{G}(\overline{\Q_p})$ and $d(\phi,\psi) < \norm{h}^{-1}\norm{h^{-1}}^{-1}$, then $d(h\phi h^{-1},h\psi h^{-1}) < 1$. Applying the second assertion to the representations $h\phi h^{-1}$ and $h\psi h^{-1}$ of $\Gamma$ in $\GL_N$, we see that $h\psi(\Gamma)h^{-1} \leq \GL(N,\overline{\Z_p})$ and so $\psi$ is bounded.
\end{proof}

\subsection{Rigid representations}

For an algebraically closed field $\Omega$ containing $\Q$, we call a representation $\phi \in X_\B{G}(\Omega)$ \textbf{rigid} if the orbit of $\phi$ under the action of $\B{G}(\Omega)$ is Zariski open in $X_\B{G}(\Omega)$.

\begin{thm}\label{T:RigidFinite}
Let $\Omega$ be an algebraically closed field containing $\Q$ and let $j\colon \overline{\Q} \to \Omega$ be an embedding of fields.
\begin{itemize}
\item[(1)]
There are at most finitely many rigid representations in $X_\B{G}(\Omega)$ up to the conjugation action of $\B{G}(\Omega)$.
\item[(2)]
The set of rigid representations in $X_\B{G}(\Omega)$ is stable under the action of $\Aut(\B{G}_\Omega)$ and under composition with field automorphisms of $\Omega$.
\item[(3)]
The map $\phi_0 \mapsto j \circ \phi_0$ induces a bijection between the conjugacy classes of rigid representations in $X_\B{G}(\overline{\Q})$ and the conjugacy classes of rigid representations in $X_\B{G}(\Omega)$. This bijection preserves the classes of Zariski dense representations. In particular, every rigid representation in $X_\B{G}(\Omega)$ is conjugate to a representation whose image is contained in $\B{G}(F)$ for some number field $F \subset j(\overline{\Q})$.
\end{itemize}
\end{thm}

\begin{proof}
For (1), the orbit $U = \B{G}(\Omega) \cdot \phi$ is irreducible because $\B{G}$ is irreducible, so when $\phi$ is a rigid representation $U$ is a dense, Zariski open subset of a unique irreducible component $V$ of $X_\B{G}(\Omega)$. Since $U$ is Zariski open and any pair of non-empty Zariski open subsets of $V$ intersect, $V$ can contain at most a single conjugacy class of rigid representations. As $X_\B{G}(\Omega)$ has finitely many irreducible components, which can each contain at most one conjugacy class of rigid representations, $\Gamma$ has only finitely many conjugacy classes of rigid representations.

For (2), each $\alpha \in \Aut(\B{G}_\Omega)$ induces an automorphism of the variety $X_\B{G}(\Omega)$ which maps $\B{G}(\Omega)$--orbits to $\B{G}(\Omega)$--orbits, since $\alpha \circ (g\phi g^{-1}) = \alpha(g)(\alpha \circ \phi)\alpha(g)^{-1}$. As $X_\B{G}$ and $\B{G}$ are defined over $\Q$, composition with a field automorphism of $\Omega$ is a homeomorphism of $X_\B{G}(\Omega)$ in the Zariski topology which maps orbits to orbits.

For (3), we identify $\overline{\Q}$ with its image under $j$. We will use two standard facts, namely that the subset $X_\B{G}(\overline{\Q})$ is Zariski dense in $X_\B{G}(\Omega)$ and the Zariski topology on $X_\B{G}(\overline{\Q})$ is induced by the Zariski topology on $X_\B{G}(\Omega)$. We first note that if $\phi_0,\phi_1 \in X_\B{G}(\overline{\Q})$ are conjugate by an element of $\B{G}(\Omega)$, then they are conjugate by an element of $\B{G}(\overline{\Q})$. Indeed, the set of $g \in \B{G}$ with $g\phi_0(s)g^{-1} = \phi_1(s)$ for all $s \in \Sigma$ is a closed subvariety of $\B{G}$ defined over $\overline{\Q}$, and a variety over $\overline{\Q}$ with a $\Omega$--point has a $\overline{\Q}$--point by the Nullstellensatz. Hence, for $\phi_0 \in X_\B{G}(\overline{\Q})$, the orbit of $\phi_0$ under $\B{G}(\overline{\Q})$ is the intersection of $X_\B{G}(\overline{\Q})$ with the orbit of $\phi_0$ under $\B{G}(\Omega)$. If the latter orbit is Zariski open, then so is the former. Conversely, if the orbit of $\phi_0$ under $\B{G}(\overline{\Q})$ is Zariski open in $X_\B{G}(\overline{\Q})$, then it is the set of $\overline{\Q}$--points of an open subscheme $U_0$ of $X_\B{G}$ over $\overline{\Q}$ and the orbit map $\B{G} \to U_0$ is a surjective morphism of varieties over $\overline{\Q}$. Surjectivity is preserved by base change to $\Omega$ and so the orbit of $\phi_0$ under $\B{G}(\Omega)$ is $U_0(\Omega)$, which is Zariski open in $X_\B{G}(\Omega)$. This shows that the map in (3) is well defined and injective. For the surjectivity, if $\phi \in X_\B{G}(\Omega)$ is rigid, then its orbit is a non-empty Zariski open subset of $X_\B{G}(\Omega)$ and so contains a point $\phi_0$ of $X_\B{G}(\overline{\Q})$, which is rigid by the above. The image of $\phi_0$ is Zariski dense in $\B{G}_{\overline{\Q}}$ if and only if it is Zariski dense in $\B{G}_\Omega$. Finally, as $\Gamma$ is finitely generated, the image of $\phi_0$ is contained in $\B{G}(F)$ for some number field $F$.
\end{proof}

Now we wish to show that when $\Omega = \C$ or $\Omega = \overline{\Q_p}$ for some $p$, this algebro-geometric notion of a rigid representation in $X_\B{G}(\Omega)$ can be detected locally using the classical topology on $X_\B{G}(\Omega)$. We begin with a key fact. For $\Omega = \C$, it is \cite[Ch.~I, \S 10, Theorem 1]{Mum}. As $\overline{\Q_p}$ is not locally compact, we include a proof which treats both cases simultaneously. A different proof, which works over any algebraically closed field that is complete with respect to a non-trivial absolute value, is given in \cite[Lemma 5.1]{McSpit1}.

\begin{thm}\label{T:Density}
If $\Omega$ is $\C$ or $\overline{\Q_p}$, $V$ is an irreducible affine variety over $\Omega$, and $Z$ is a proper Zariski closed subset of $V(\Omega)$, then $V(\Omega) - Z$ is dense in $V(\Omega)$ in the classical topology. Equivalently, every non-empty $U \subset V(\Omega)$ which is open in the classical topology is Zariski dense in $V$.
\end{thm}

The proof uses a Noether normalization $\pi\colon V(\Omega) \to \Omega^d$ to reduce to the case of affine space, where the statement is that a non-zero polynomial does not vanish on a ball. We first record the algebraic facts that we need. Let $\Omega[V]$ be the coordinate ring of $V$, which is an integral domain, and let $d$ be the dimension of $V$. By Noether normalization, there are algebraically independent elements $y_1,\dots,y_d \in \Omega[V]$ such that $\Omega[V]$ is integral over $A = \Omega[y_1,\dots,y_d]$. We let $\pi\colon V(\Omega) \to \Omega^d$ be the map with coordinates $y_1,\dots,y_d$, we fix generators $t_1,\dots,t_m$ of the $\Omega$--algebra $\Omega[V]$, and we use $t_1,\dots,t_m$ to view $V(\Omega)$ as a closed subset of $\Omega^m$. Let $n$ be the degree of the fraction field of $\Omega[V]$ over the fraction field of $A$. For $f \in \Omega[V]$, let $Q_f(T) = T^n + c_1T^{n-1} + \dots + c_n$ be the characteristic polynomial of multiplication by $f$ on the fraction field of $\Omega[V]$, viewed as a vector space over the fraction field of $A$. As $A$ is integrally closed, the coefficients $c_i$ are in $A$, and $Q_f$ is a power of the minimal polynomial $m_f$ of $f$, which also has coefficients in $A$. For $y \in \Omega^d$, we write $Q_f(y,T) \in \Omega[T]$ for the polynomial obtained by evaluating the coefficients of $Q_f$ at $y$.

\begin{lemma}\label{L:NoetherFacts}
Let $f \in \Omega[V]$.
\begin{itemize}
\item[(1)]
If $x \in V(\Omega)$, then $f(x)$ is a root of $Q_f(\pi(x),T)$.
\item[(2)]
If $y \in \Omega^d$ and $\tau \in \Omega$ is a root of $Q_f(y,T)$, then there exists $x \in V(\Omega)$ with $\pi(x) = y$ and $f(x) = \tau$.
\item[(3)]
The map $\pi$ is surjective with finite fibers. If $z_j \in \Omega^d$ is a sequence which converges to $\pi(x)$ for some $x \in V(\Omega)$ and $w_j \in V(\Omega)$ satisfies $\pi(w_j) = z_j$ for all $j$, then a subsequence of the $w_j$ converges to a point of $\pi^{-1}(\pi(x))$.
\end{itemize}
\end{lemma}

\begin{proof}
Part (1) follows by evaluating the identity $Q_f(f) = 0$ in $\Omega[V]$ at $x$. For (2), the kernel of the homomorphism $A[T] \to \Omega[V]$ that sends $T$ to $f$ is generated by $m_f$ since $A$ is integrally closed. As $\tau$ is a root of $m_f(y,T)$, there is a homomorphism of $\Omega$--algebras $A[f] \to \Omega$ that sends $y_i$ to the $i$th coordinate of $y$ and $f$ to $\tau$. Since $\Omega[V]$ is integral over $A[f]$, this homomorphism extends to a homomorphism of $\Omega$--algebras $\Omega[V] \to \Omega$, which is the desired point $x$. For (3), applying (2) with $f = 0$ shows that $\pi$ is surjective, and (1) applied to the $t_i$ shows that the fibers of $\pi$ are finite. Now let $z_j$ and $w_j$ be as in the statement. For each $i$, the coordinate $t_i(w_j)$ is a root of the monic polynomial $Q_{t_i}(z_j,T)$ by (1). The coefficients of these polynomials converge to the coefficients of $Q_{t_i}(\pi(x),T) = \prod_{l=1}^n (T - \rho_{i,l})$ as $j \to \infty$. In particular, the coefficients are bounded and so the roots $t_i(w_j)$ are bounded. Hence
\[ \prod_{l=1}^n \abs{t_i(w_j) - \rho_{i,l}} = \abs{Q_{t_i}(\pi(x),t_i(w_j)) - Q_{t_i}(z_j,t_i(w_j))} \longrightarrow 0 \]
and so the distance from $t_i(w_j)$ to the finite set $\set{\rho_{i,1},\dots,\rho_{i,n}}$ tends to zero. Consequently, the distance from $w_j$ to the finite set of points of $\Omega^m$ whose $i$th coordinate is in $\set{\rho_{i,1},\dots,\rho_{i,n}}$ for each $i$ tends to zero, and so a subsequence of the $w_j$ converges to a point $w$ of this finite set. As $V(\Omega)$ is closed in $\Omega^m$, we have $w \in V(\Omega)$, and $\pi(w) = \pi(x)$ by continuity.
\end{proof}

\begin{proof}[Proof of Theorem \ref{T:Density}]
Let $g \in \Omega[V]$ be a non-zero function which vanishes on $Z$ and let $h \in A$ be the constant term of $Q_g$. As $h$ is, up to sign, the determinant of multiplication by $g$, we have $h \ne 0$, and as $Q_g(g) = 0$, the function $h$ is a multiple of $g$ in $\Omega[V]$. Hence $h(\pi(x)) = 0$ for all $x \in Z$. Now fix $x \in V(\Omega)$. We must show that $x$ is a limit of points of $V(\Omega) - Z$. Let $x = x_1,x_2,\dots,x_r$ be the points of the fiber $\pi^{-1}(\pi(x))$, which is finite by Lemma \ref{L:NoetherFacts} (3), and choose $f \in \Omega[V]$ with $f(x) = 0$ and $f(x_i) \ne 0$ for $i \geq 2$, which is possible since $\Omega$ is infinite. As a non-zero polynomial does not vanish identically on any ball in $\Omega^d$, there is a sequence $z_j \in \Omega^d$ which converges to $\pi(x)$ with $h(z_j) \ne 0$ for all $j$. Let $c_n \in A$ be the constant term of $Q_f$. By Lemma \ref{L:NoetherFacts} (1), we have $c_n(\pi(x)) = 0$ and so $c_n(z_j) \to 0$. As $c_n(z_j)$ is, up to sign, the product of the $n$ roots of $Q_f(z_j,T)$, there is a root $\tau_j$ of $Q_f(z_j,T)$ with $\abs{\tau_j} \leq \abs{c_n(z_j)}^{1/n}$. By Lemma \ref{L:NoetherFacts} (2), there exists $w_j \in V(\Omega)$ with $\pi(w_j) = z_j$ and $f(w_j) = \tau_j$. We have $w_j \notin Z$ since $h(\pi(w_j)) \ne 0$. By Lemma \ref{L:NoetherFacts} (3), a subsequence of the $w_j$ converges to a point $w$ of $\pi^{-1}(\pi(x))$, and $f(w) = \lim \tau_j = 0$ by continuity. By the choice of $f$, we conclude that $w = x$.
\end{proof}

\begin{thm}\label{T:LocalRigid}
If $\Omega$ is $\C$ or $\overline{\Q_p}$ for some $p$ and $\phi \in X_\B{G}(\Omega)$, then $\phi$ is a rigid representation if and only if there is an open neighborhood $U$ of $\phi$ in the classical topology of $X_\B{G}(\Omega)$ such that every representation in $U$ is conjugate to $\phi$.
\end{thm}

\begin{proof}
The only if direction of the implication follows from the definition of a rigid representation. The classical topology is finer than the Zariski topology, so if the orbit of $\phi$ is Zariski open, it is a neighborhood of $\phi$ in the classical topology. To show the if direction, notice that because the algebraic group $\B{G}$ is connected, it is also irreducible, so the orbit of $\phi$, $Y = \B{G}(\Omega) \cdot \phi$, is an irreducible subset of $X_\B{G}(\Omega)$ which contains $U$. Moreover, $Y$ is locally closed in the Zariski topology (see \cite[Proposition 1.8]{Bor}). That is, $Y$ is Zariski open in its Zariski closure $\overline{Y}$, which is irreducible. Let $C$ be an irreducible component of $X_\B{G}(\Omega)$ which contains $\phi$. Then $U \cap C$ is a non-empty subset of $C$ which is open in the classical topology and is contained in the Zariski closed subset $\overline{Y} \cap C$ of $C$. By Theorem \ref{T:Density}, we must have $\overline{Y} \cap C = C$ and so $C \subset \overline{Y}$. As $\overline{Y}$ is irreducible, $C = \overline{Y}$. Therefore, $\overline{Y}$ is an irreducible component of $X_\B{G}(\Omega)$ and it is the only irreducible component that contains $\phi$. As $\B{G}$ is connected, the group $\B{G}(\Omega)$ preserves each irreducible component of $X_\B{G}(\Omega)$ and so $Y$ does not intersect any irreducible component of $X_\B{G}(\Omega)$ other than $\overline{Y}$. Let $W$ be the complement in $X_\B{G}(\Omega)$ of the union of the irreducible components other than $\overline{Y}$, which is a Zariski open subset of $X_\B{G}(\Omega)$ with $Y \subset W \subset \overline{Y}$. Because $Y$ is Zariski open in $\overline{Y}$, it is Zariski open in $W$ and hence in $X_\B{G}(\Omega)$ itself. Thus $\phi$ is a rigid representation.
\end{proof}

We end this subsection with some facts on Zariski dense representations which will be used in \S \ref{S:Profinite}, \S \ref{S:Adelic}, and \S \ref{high-rank-sect}. Let $\Fr{g}$ be the Lie algebra of $\B{G}$, which is a Lie algebra over $\Q$. We say that $\Fr{g}$ is \textbf{absolutely simple} if $\Fr{g} \otimes_\Q \overline{\Q}$ is a simple Lie algebra (in particular, it is not abelian). In this case, $\Fr{g} \otimes_\Q \Omega$ is a simple Lie algebra for every algebraically closed field $\Omega$ containing $\Q$, the group $\B{G}$ is semisimple, the center of $\B{G}$ is finite, and the group of inner automorphisms of $\B{G}_\Omega$ has finite index in $\Aut(\B{G}_\Omega)$ (see \cite[Theorem 2.8]{PR}).

\begin{lemma}\label{L:ZDOpen}
Suppose that the Lie algebra $\Fr{g}$ of $\B{G}$ is absolutely simple and let $\Omega$ be an algebraically closed field containing $\Q$.
\begin{itemize}
\item[(1)]
The set of Zariski dense representations in $X_\B{G}(\Omega)$ is Zariski open.
\item[(2)]
The orbit of every Zariski dense representation in $X_\B{G}(\Omega)$ under $\B{G}(\Omega)$ has dimension $\dim \B{G}$.
\item[(3)]
If there are only finitely many equivalence classes of Zariski dense representations in $X_\B{G}(\Omega)$, then every Zariski dense representation in $X_\B{G}(\Omega)$ is rigid.
\end{itemize}
\end{lemma}

\begin{proof}
Let $n = \dim \B{G}$ and let $\Ad\colon \B{G} \to \GL(\Fr{g})$ be the adjoint representation. By a theorem of Jordan (see \cite[Theorem 8.29]{Rag}), there is an integer $m \geq 1$ depending only on $n$ such that $a^m$ and $b^m$ commute for all elements $a,b$ of a finite subgroup of $\GL(n,\C)$. The same holds for finite subgroups of $\GL(n,\Omega)$ since every finite subgroup of $\GL(n,\Omega)$ is conjugate to a subgroup of $\GL(n,\overline{\Q})$. Let $W$ be the set of $\phi \in X_\B{G}(\Omega)$ such that $\Ad(\phi(\Gamma))$ spans the $\Omega$--vector space of endomorphisms of $\Fr{g} \otimes_\Q \Omega$ and such that $\Ad(\phi(\gamma))^m$ and $\Ad(\phi(\delta))^m$ do not commute for some $\gamma,\delta \in \Gamma$. Each of these two conditions defines a union of principal open subsets of $X_\B{G}(\Omega)$ and so $W$ is Zariski open. If $\phi \in W$, then $\Ad(\phi(\Gamma))$ acts irreducibly on $\Fr{g} \otimes_\Q \Omega$. The Lie algebra of the Zariski closure $M$ of $\phi(\Gamma)$ is a subspace of $\Fr{g} \otimes_\Q \Omega$ which is stable under $\Ad(\phi(\Gamma))$ and so it is either zero or $\Fr{g} \otimes_\Q \Omega$. In the first case, $M$ is finite, which is impossible by the choice of $m$. Hence $M$ contains the identity component of $\B{G}_\Omega$ and so, as $\B{G}$ is connected, $\phi$ is Zariski dense. Conversely, if $\phi$ is Zariski dense, then every subspace of $\Fr{g} \otimes_\Q \Omega$ which is stable under $\Ad(\phi(\Gamma))$ is stable under $\Ad(\B{G}(\Omega))$ and so is an ideal. Hence $\Ad(\phi(\Gamma))$ acts irreducibly on the simple Lie algebra $\Fr{g} \otimes_\Q \Omega$ and so spans its endomorphism algebra by Burnside's theorem. Also, the set of pairs $(g,h)$ of elements of $\B{G}(\Omega)$ such that $\Ad(g)^m$ and $\Ad(h)^m$ do not commute is Zariski open, and it is non-empty, as one sees by taking $g$ and $h$ to be non-trivial elements of opposite root subgroups. As $\phi(\Gamma) \times \phi(\Gamma)$ is Zariski dense in $\B{G} \times \B{G}$, this set contains a pair of elements of $\phi(\Gamma)$. Hence $\phi \in W$. This proves (1). For (2), the stabilizer in $\B{G}(\Omega)$ of a Zariski dense representation is the center of $\B{G}(\Omega)$, which is finite. For (3), as the group of inner automorphisms has finite index in $\Aut(\B{G}_\Omega)$, there are only finitely many conjugacy classes of Zariski dense representations in $X_\B{G}(\Omega)$. By (1) and (2), the set $W$ of Zariski dense representations is a Zariski open subset of $X_\B{G}(\Omega)$ which is a finite union of orbits of dimension $\dim \B{G}$. As the complement of an orbit in its Zariski closure is a union of orbits of strictly smaller dimension (see \cite[Proposition 1.8]{Bor}), each of these orbits is closed in $W$. As there are only finitely many of them, each of these orbits is also open in $W$ and hence is Zariski open in $X_\B{G}(\Omega)$.
\end{proof}

\subsection{Universal representations}\label{SS:Universal}

We now want to build an object which can parametrize all the rigid, Zariski dense representations of a given finitely generated group into a given algebraic group. For an algebraically closed field $\Omega$ containing $\Q$, we let $\mathcal{R}_\Omega(\Gamma,\B{G})$ denote the set of equivalence classes of rigid, Zariski dense representations in $X_\B{G}(\Omega)$. By Theorem \ref{T:RigidFinite}, the set $\mathcal{R}_\Omega(\Gamma,\B{G})$ is finite. We denote the class of $\phi$ by $[\phi]$.

Let $E = F_1 \oplus \dots \oplus F_n$ be a finite \'etale $\Q$--algebra, let $\B{G}_E$ be an $E$--form of $\B{G}$ given by $F_i$--forms $\B{G}_i$ of $\B{G}$, and let $f\colon \Gamma \to \B{G}_E(E)$ be a homomorphism with components $f_i\colon \Gamma \to \B{G}_i(F_i)$. For our purposes, $E$, $\B{G}_E$, and $f$ are just convenient and concise notation for a collection of number fields, a collection of forms of $\B{G}$ over these fields, and a collection of representations of $\Gamma$. The reader is encouraged to keep this interpretation in mind when considering the definitions below. Let $\Omega$ be an algebraically closed field containing $\Q$ and let $\tau\colon E \to \Omega$ be a homomorphism of $\Q$--algebras, which is nothing more than an embedding $\tau\colon F_i \to \Omega$ for some $i$. As $\B{G}_i$ is a form of $\B{G}$ and $\Omega$ is algebraically closed, there is an isomorphism $\beta\colon {^\tau\B{G}_i} \to \B{G}_\Omega$ of algebraic groups over $\Omega$, and any two such isomorphisms differ by an element of $\Aut(\B{G}_\Omega)$. Hence the equivalence class of the representation
\[ \beta \circ \tau \circ f_i\colon \Gamma \longrightarrow \B{G}_i(F_i) \longrightarrow {^\tau\B{G}_i}(\Omega) \longrightarrow \B{G}(\Omega) \]
depends only on $\tau$. We denote this equivalence class by $\tau_\ast f$.

\begin{defn}\label{D:Universal}
We say that the tuple $(E,\B{G}_E,f)$ is a \textbf{universal rigid representation of $\Gamma$ in $\B{G}$} if each $f_i$ has Zariski dense image and $\tau \mapsto \tau_\ast f$ is a bijection from $\Hom_\Q(E,\overline{\Q})$ to $\mathcal{R}_{\overline{\Q}}(\Gamma,\B{G})$.
\end{defn}

In other words, each of the representations $\beta \circ \tau \circ f_i$ above with $\Omega = \overline{\Q}$ is rigid and Zariski dense, and for every rigid, Zariski dense representation $\phi\colon \Gamma \to \B{G}(\overline{\Q})$ there is a unique homomorphism $\tau\colon E \to \overline{\Q}$ such that $\phi$ is obtained from $f$ by applying $\tau$ and identifying the resulting group with $\B{G}$. As $\tau(f_i(\Gamma))$ is Zariski dense in ${^\tau\B{G}_i}$, the identification $\beta$ with $\phi = \beta \circ \tau \circ f_i$ is also unique.

\begin{thm}\label{T:Universal}
Let $\Gamma$ be a finitely generated group and let $\B{G}$ be a connected algebraic group over $\Q$.
\begin{itemize}
\item[(1)]
There exists a universal rigid representation $(E,\B{G}_E,f)$ of $\Gamma$ in $\B{G}$. The factors of $E$ are the minimal fields of definition of the images of representatives of the orbits of $\Gal(\overline{\Q}/\Q)$ on $\mathcal{R}_{\overline{\Q}}(\Gamma,\B{G})$ and the factors of $\B{G}_E$ are the associated forms.
\item[(2)]
If $\Omega$ is an algebraically closed field containing $\Q$, then $\tau \mapsto \tau_\ast f$ is a bijection from $\Hom_\Q(E,\Omega)$ to $\mathcal{R}_\Omega(\Gamma,\B{G})$.
\item[(3)]
If $(E',\B{G}_{E'},f')$ is another universal rigid representation of $\Gamma$ in $\B{G}$, then there is a unique isomorphism of $\Q$--algebras $\lambda\colon E \to E'$ such that $(\tau' \circ \lambda)_\ast f = \tau'_\ast f'$ for all $\tau' \in \Hom_\Q(E',\overline{\Q})$, and a unique isomorphism $\Lambda$ from the base change of $\B{G}_E$ along $\lambda$ to $\B{G}_{E'}$ such that $\Lambda \circ \lambda \circ f = f'$.
\end{itemize}
\end{thm}

\begin{proof}
We let $\Gal(\overline{\Q}/\Q)$ act on $X_\B{G}(\overline{\Q})$ by $\sigma \cdot \phi = \sigma \circ \phi$. By Theorem \ref{T:RigidFinite} (2), this action preserves the set of rigid, Zariski dense representations. As $\sigma \circ \alpha \circ \phi = {^\sigma\alpha} \circ \sigma \circ \phi$ for $\alpha \in \Aut(\B{G}_{\overline{\Q}})$, the action descends to an action on the finite set $\mathcal{R}_{\overline{\Q}}(\Gamma,\B{G})$. Let $\phi$ be a rigid, Zariski dense representation in $X_\B{G}(\overline{\Q})$. As $\Gamma$ is finitely generated, the subgroup $\phi(\Gamma)$ satisfies (FD1) and (FD2) of \S \ref{S:FieldDef} with $K = \Q$. An element $\sigma \in \Gal(\overline{\Q}/\Q)$ fixes $[\phi]$ if and only if there exists $a \in \Aut(\B{G}_{\overline{\Q}})$ with $a \circ \sigma \circ \phi = \phi$, which is to say that the stabilizer of $[\phi]$ is the group $H_{\phi(\Gamma)}$ of \S \ref{S:FieldDef}. By Proposition \ref{field-of-def}, the stabilizer of $[\phi]$ is $\Gal(\overline{\Q}/F_\phi)$ where $F_\phi$ is the minimal field of definition of $\phi(\Gamma)$, which is a number field. By Lemma \ref{L:FDAut}, the field $F_\phi$ and the associated $F_\phi$--form of $\B{G}$ depend only on the class $[\phi]$.

For (1), let $\phi_1,\dots,\phi_n$ be rigid, Zariski dense representations whose classes are representatives of the orbits of $\Gal(\overline{\Q}/\Q)$ on $\mathcal{R}_{\overline{\Q}}(\Gamma,\B{G})$. For each $i$, let $F_i \subset \overline{\Q}$ be the minimal field of definition of $\phi_i(\Gamma)$ and let $(\B{G}_i,\theta_i)$ be the associated $F_i$--form of $\B{G}$, so that $f_i = \theta_i^{-1} \circ \phi_i$ is a homomorphism from $\Gamma$ to $\B{G}_i(F_i)$ with Zariski dense image. We set $E = F_1 \oplus \dots \oplus F_n$, let $\B{G}_E$ be the $E$--form given by the $\B{G}_i$, and let $f = (f_1,\dots,f_n)$. Every embedding $\tau\colon F_i \to \overline{\Q}$ is the restriction of some $\sigma \in \Gal(\overline{\Q}/\Q)$ and ${^\sigma\theta_i}\colon {^\tau\B{G}_i} \to \B{G}_{\overline{\Q}}$ is an isomorphism over $\overline{\Q}$. Hence
\[ \tau_\ast f = [{^\sigma\theta_i} \circ \sigma \circ f_i] = [\sigma \circ \theta_i \circ f_i] = \sigma \cdot [\phi_i]. \]
As the stabilizer of $[\phi_i]$ is $\Gal(\overline{\Q}/F_i)$, the map $\tau \mapsto \tau_\ast f$ is a bijection from $\Hom_\Q(F_i,\overline{\Q})$ to the orbit of $[\phi_i]$. Taking the union over $i$, we see that $(E,\B{G}_E,f)$ is a universal rigid representation. For (2), we fix an embedding $j\colon \overline{\Q} \to \Omega$. Every homomorphism $E \to \Omega$ is of the form $j \circ \tau$ for a unique $\tau \in \Hom_\Q(E,\overline{\Q})$, and $(j \circ \tau)_\ast f = [j \circ \phi]$ for any $\phi$ in the class $\tau_\ast f$. So it suffices to show that $[\phi] \mapsto [j \circ \phi]$ is a bijection from $\mathcal{R}_{\overline{\Q}}(\Gamma,\B{G})$ to $\mathcal{R}_\Omega(\Gamma,\B{G})$. This map is well defined and surjective by Theorem \ref{T:RigidFinite} (3). If $j \circ \phi$ and $j \circ \phi'$ are equivalent, then there exists $\beta \in \Aut(\B{G}_\Omega)$ which maps the Zariski dense subset $j(\phi(\Gamma))$ of $\B{G}(j(\overline{\Q}))$ onto the Zariski dense subset $j(\phi'(\Gamma))$. By Lemma \ref{L:Descent}, $\beta$ is the base change of an element of $\Aut(\B{G}_{\overline{\Q}})$ and so $\phi$ and $\phi'$ are equivalent.

For (3), we first note that $\tau \mapsto \tau_\ast f$ is equivariant for the actions of $\Gal(\overline{\Q}/\Q)$. Indeed, if $\beta\colon {^\tau\B{G}_i} \to \B{G}_{\overline{\Q}}$ is an isomorphism, then ${^\sigma\beta}\colon {^{\sigma\tau}\B{G}_i} \to \B{G}_{\overline{\Q}}$ is an isomorphism and $\sigma \circ \beta \circ \tau \circ f_i = {^\sigma\beta} \circ \sigma \circ \tau \circ f_i$. Hence $\Hom_\Q(E,\overline{\Q})$ and $\Hom_\Q(E',\overline{\Q})$ are both isomorphic to $\mathcal{R}_{\overline{\Q}}(\Gamma,\B{G})$ as sets with an action of $\Gal(\overline{\Q}/\Q)$, and the anti-equivalence between finite \'etale $\Q$--algebras and finite sets with a continuous action of $\Gal(\overline{\Q}/\Q)$ provides the unique isomorphism $\lambda$. Let $F$ be a factor of $E$, let $F' = \lambda(F)$ be the corresponding factor of $E'$, and let $\B{G}_F$, $\B{G}_{F'}$, $f_F$, and $f'_{F'}$ be the associated forms and representations. Fix an embedding $\tau'\colon F' \to \overline{\Q}$ and use it to view $F'$ as a subfield of $\overline{\Q}$. As $(\tau' \circ \lambda)_\ast f = \tau'_\ast f'$, there is an isomorphism over $\overline{\Q}$ from the base change of $\B{G}_F$ along $\lambda$ to $\B{G}_{F'}$ which carries $\lambda \circ f_F$ to $f'_{F'}$. It maps a Zariski dense set of $F'$--points onto a Zariski dense set of $F'$--points and so it is defined over $F'$ by Lemma \ref{L:Descent}. It is unique since $\lambda(f_F(\Gamma))$ is Zariski dense.
\end{proof}

By Theorem \ref{T:Universal} (3), we may speak of \textbf{the universal rigid representation of $\Gamma$ in $\B{G}$}. We note that $E$ is the zero ring precisely when $\Gamma$ has no rigid, Zariski dense representations in $\B{G}(\C)$. We say that $\Gamma$ is \textbf{$\B{G}$--Galois rigid} if $E$ is a field. Equivalently, $\Gamma$ has a rigid, Zariski dense representation in $\B{G}(\overline{\Q})$ and any two such representations are equivalent after composing one of them with an element of $\Gal(\overline{\Q}/\Q)$. When $\B{G} = \SL_2$, every automorphism of $\B{G}$ is inner, the factors of $E$ are the trace fields of representatives of the orbits of $\Gal(\overline{\Q}/\Q)$ on the conjugacy classes of rigid, Zariski dense representations, and the factors of $\B{G}_E$ are the groups of elements of reduced norm one of the quaternion algebras generated by the images of these representatives. This is the framework of \cite[\S 4]{BMRS1}. In \cite{BMRS1}, a group is called Galois rigid when all of its Zariski dense representations, and not only the rigid ones, form a single orbit of the Galois group up to conjugacy. We compare the two notions after Proposition \ref{P:CountZD}.

\subsection{Bounded places}\label{SS:BddPlaces}

The universal rigid representation records the rigid representations of $\Gamma$ over $\C$. To connect it with the profinite completion, we must record the places of $E$ at which it is bounded. Let $(E,\B{G}_E,f)$ be the universal rigid representation of $\Gamma$ in $\B{G}$ and let $p$ be a prime. Each $\tau \in \Hom_\Q(E,\overline{\Q_p})$ determines a place $v_\tau$ of $E$ over $p$ for which $E_{v_\tau}$ is identified with the closure of $\tau(E)$ in $\overline{\Q_p}$, and $v_\tau = v_{\tau'}$ if and only if $\tau' = \sigma \circ \tau$ for some $\sigma \in \Gal(\overline{\Q_p}/\Q_p)$. We let $\mathcal{R}^{\mathrm{bdd}}_{\overline{\Q_p}}(\Gamma,\B{G})$ be the subset of $\mathcal{R}_{\overline{\Q_p}}(\Gamma,\B{G})$ of classes of bounded representations, which is well defined by Theorem \ref{T:BddOpen}. For a place $v$ of $E$ coming from a factor $F_i$ of $E$, we also write $f(\Gamma)$ for the image of $\Gamma$ in $\B{G}_E(E_v) = \B{G}_i((F_i)_v)$ under the composition of $f_i$ with the homomorphism induced by the embedding $v\colon F_i \to (F_i)_v$.

\begin{prop}\label{P:BddPlaces}
Let $(E,\B{G}_E,f)$ be the universal rigid representation of $\Gamma$ in $\B{G}$ and let $S \subset V_E$ be the union of $V_E^\infty$ with the set of finite places $v$ of $E$ such that $f(\Gamma)$ is not a bounded subset of $\B{G}_E(E_v)$.
\begin{itemize}
\item[(1)]
The set $S$ is finite.
\item[(2)]
For every prime $p$, the map $\tau \mapsto \tau_\ast f$ is a bijection from the set of $\tau \in \Hom_\Q(E,\overline{\Q_p})$ with $v_\tau \notin S$ to $\mathcal{R}^{\mathrm{bdd}}_{\overline{\Q_p}}(\Gamma,\B{G})$.
\item[(3)]
The closure of $f(\Gamma)$ in $\B{G}_E(\A_{E,S})$ is compact. Consequently, $f$ extends to a continuous homomorphism $\widehat{f}\colon \widehat{\Gamma} \to \B{G}_E(\A_{E,S})$ and, for each $v \in V_{E,S}$, the component $\widehat{f}_v\colon \widehat{\Gamma} \to \B{G}_E(E_v)$ of $\widehat{f}$ is the continuous extension of $f\colon \Gamma \to \B{G}_E(E_v)$.
\end{itemize}
\end{prop}

\begin{proof}
We write $E = F_1 \oplus \dots \oplus F_n$ and use the notation $\B{G}_i$, $f_i$ from above. We fix closed embeddings of the $\B{G}_i$ in $\GL_N$ over $F_i$. As $\Sigma$ is finite, there is a positive integer $m$ such that the entries of the matrices $f_i(s)$ for $s \in \Sigma$ are in $\mathcal{O}_{F_i}[1/m]$ for all $i$. As $\Sigma = \Sigma^{-1}$, we see that $f_i(\Gamma) \leq \GL(N,\mathcal{O}_{F_i}[1/m])$. Hence $f(\Gamma) \leq \B{G}_E(\mathcal{O}_v)$ for every finite place $v$ of $E$ which does not divide $m$, which proves (1). For (2), let $\tau\colon F_i \to \overline{\Q_p}$ be an embedding and let $\beta\colon {^\tau\B{G}_i} \to \B{G}_{\overline{\Q_p}}$ be an isomorphism. As $\beta$ and $\beta^{-1}$ are given by polynomials, the representation $\beta \circ \tau \circ f_i$ is bounded if and only if $\tau(f_i(\Gamma))$ is a bounded subset of ${^\tau\B{G}_i}(\overline{\Q_p})$. As $\tau(f_i(\Gamma))$ is contained in the closed subset $\B{G}_i(E_{v_\tau})$ of ${^\tau\B{G}_i}(\overline{\Q_p})$, this holds if and only if $v_\tau \notin S$. Now (2) follows from Theorem \ref{T:Universal} (2). For (3), let $C_v$ be the closure of $f(\Gamma)$ in $\B{G}_E(E_v)$ for $v \in V_{E,S}$. Then $C_v$ is compact for all $v \in V_{E,S}$ and $C_v \leq \B{G}_E(\mathcal{O}_v)$ for all $v$ not dividing $m$. Hence $\prod_v C_v$ is a compact subgroup of $\B{G}_E(\A_{E,S})$ which contains $f(\Gamma)$. The remaining assertions follow from (P1) of \S \ref{SS:Profinite} since compact subgroups of $\B{G}_E(\A_{E,S})$ are profinite.
\end{proof}

We call the tuple $(E,S,\B{G}_E,f)$ \textbf{the universal bounded rigid representation of $\Gamma$ in $\B{G}$}. We say that $\Gamma$ is \textbf{$\B{G}$--integral} if $S = V_E^\infty$. That is, every rigid, Zariski dense representation of $\Gamma$ in $\B{G}(\overline{\Q_p})$ is bounded for every prime $p$.

\begin{rem}
There are several variants of the universal rigid representation, which are obtained by changing the equivalence relation on representations.
\begin{itemize}
\item[(1)]
One can work with conjugacy classes in place of equivalence classes. The stabilizer of the conjugacy class of a rigid, Zariski dense representation $\phi \in X_\B{G}(\overline{\Q})$ is the subgroup of $H_{\phi(\Gamma)}$ of those $\sigma$ for which $a_\sigma$ is an inner automorphism. Its fixed field is a finite extension of the minimal field of definition, and the associated form over this field comes with an identification with $\B{G}$ over $\overline{\Q}$ which is well defined up to inner automorphisms. Keeping track of these identifications, the proof of Theorem \ref{T:Universal} produces a universal object which parametrizes the conjugacy classes of rigid, Zariski dense representations. This is the variant used in \cite{BMRS1} for $\SL_2$, where there is no difference between conjugacy and equivalence.
\item[(2)]
When $\B{G}$ has finite center, the finite group $\Hom(\Gamma,\mathrm{Z}(\B{G})(\Omega))$ acts on $X_\B{G}(\Omega)$ by $(\chi \cdot \phi)(\gamma) = \chi(\gamma)\phi(\gamma)$. This action commutes with conjugation and preserves the set of rigid, Zariski dense representations. If one also identifies representations that differ by this action, then the minimal fields of definition are replaced by the minimal invariant fields of definition of Theorem \ref{T:InvField}. We will not need this variant since, in our applications, we will be able to work with groups with trivial center, for which central twists do not exist.
\end{itemize}
\end{rem}

\section{Rigid representations of profinite completions}\label{S:Profinite}

In \S \ref{S:Rigid} we studied the representations of a finitely generated group $\Gamma$. We now study the continuous representations of its profinite completion and show that they are precisely the bounded representations of $\Gamma$, that rigidity passes back and forth, and that the universal rigid representation of $\widehat{\Gamma}$ is obtained from that of $\Gamma$ by completing at the bounded places. This is what allows an isomorphism of profinite completions to transport rigid representations from one group to another. Throughout this section, $\B{G}$ is a connected algebraic group over $\Q$ with a fixed closed embedding in $\GL_N$ over $\Q$, and $p$ is a prime. We equip $\B{G}(\overline{\Q_p})$ with the metric $d$ of \S \ref{S:Rigid}.

\subsection{Continuous representations of profinite groups}

Let $P$ be a profinite group and let $\Hom_{\mathrm{cont}}(P,\B{G}(\overline{\Q_p}))$ be the set of homomorphisms $P \to \B{G}(\overline{\Q_p})$ which are continuous for the classical topology on $\B{G}(\overline{\Q_p})$. If $\psi$ is such a homomorphism, then $\psi(P)$ is a compact subgroup of $\B{G}(\overline{\Q_p})$ and so, by Lemma \ref{L:Compact}, it is a bounded subgroup of $\B{G}(M)$ for some finite extension $M$ of $\Q_p$. Hence $d(\psi,\psi') = \sup_{x \in P} d(\psi(x),\psi'(x))$ is a metric on $\Hom_{\mathrm{cont}}(P,\B{G}(\overline{\Q_p}))$, which induces the topology of uniform convergence. The groups $\Aut(\B{G}_{\overline{\Q_p}})$ and $\Gal(\overline{\Q_p}/\Q_p)$ act on $\Hom_{\mathrm{cont}}(P,\B{G}(\overline{\Q_p}))$ by composition and, as in \S \ref{S:Rigid}, we say that two continuous homomorphisms are \textbf{conjugate} if they differ by an inner automorphism given by an element of $\B{G}(\overline{\Q_p})$ and \textbf{equivalent} if they differ by an element of $\Aut(\B{G}_{\overline{\Q_p}})$. We say that $\psi \in \Hom_{\mathrm{cont}}(P,\B{G}(\overline{\Q_p}))$ is \textbf{rigid} if there is an open neighborhood of $\psi$ in $\Hom_{\mathrm{cont}}(P,\B{G}(\overline{\Q_p}))$ which is contained in the $\B{G}(\overline{\Q_p})$--orbit of $\psi$. As $P$ is compact, the topology of uniform convergence is the compact-open topology and so does not depend on the embedding of $\B{G}$ in $\GL_N$. Consequently, these notions are defined in terms of the topological group $P$ alone.

The following is the analogue over $\overline{\Q_p}$ of \cite[Theorem 1.1 (2) and Lemma 3.7]{McSpit1}.

\begin{thm}\label{T:BddCont}
Let $\Gamma$ be a finitely generated group with profinite completion $\iota\colon \Gamma \to \widehat{\Gamma}$. For every bounded representation $\phi$ of $\Gamma$ in $\B{G}(\overline{\Q_p})$, there is a unique continuous extension $\widehat{\phi}$ to $\widehat{\Gamma}$. The map $\phi \mapsto \widehat{\phi}$ is a homeomorphism of $\Hom_{\mathrm{bdd}}(\Gamma,\B{G}(\overline{\Q_p}))$ onto $\Hom_{\mathrm{cont}}(\widehat{\Gamma},\B{G}(\overline{\Q_p}))$ which is equivariant under the actions of $\Aut(\B{G}_{\overline{\Q_p}})$ and $\Gal(\overline{\Q_p}/\Q_p)$. In particular, it is equivariant under conjugation by $\B{G}(\overline{\Q_p})$.
\end{thm}

\begin{proof}
If $\psi \in \Hom_{\mathrm{cont}}(\widehat{\Gamma},\B{G}(\overline{\Q_p}))$, then $\psi(\widehat{\Gamma})$ is compact and so $\psi \circ \iota$ is bounded. Conversely, if $\phi$ is bounded, then the closure of $\phi(\Gamma)$ in $\B{G}(\overline{\Q_p})$ is compact, so it is profinite by Lemma \ref{L:Compact}. Hence the extension $\widehat{\phi}$ exists and is unique by (P1) of \S \ref{SS:Profinite}. Thus $\phi \mapsto \widehat{\phi}$ is a bijection with inverse $\psi \mapsto \psi \circ \iota$. The equivariance is clear since the elements of $\Aut(\B{G}_{\overline{\Q_p}})$ and $\Gal(\overline{\Q_p}/\Q_p)$ act continuously on $\B{G}(\overline{\Q_p})$.

We now need to check that this bijection is continuous and open. As $d(\psi \circ \iota,\psi' \circ \iota) \leq d(\psi,\psi')$, the inverse is continuous. Let $\phi$ be a bounded representation. By Lemma \ref{L:Compact} (3), there exists $h \in \GL(N,\overline{\Q_p})$ such that $h\phi(\Gamma)h^{-1} \leq \GL(N,\overline{\Z_p})$, and we set $c = \norm{h}\norm{h^{-1}} \geq 1$. For matrices $a,b$, we have $\norm{hah^{-1} - hbh^{-1}} \leq c\norm{a - b}$ and likewise for conjugation by $h^{-1}$. Let $0 < \eps \leq 1$ and let $\phi'$ be a bounded representation with $d(\phi,\phi') < \eps/c^2$. Then $d(h\phi h^{-1},h\phi'h^{-1}) < \eps/c \leq 1$ and Theorem \ref{T:BddOpen}, applied to the representations $h\phi h^{-1}$ and $h\phi'h^{-1}$ of $\Gamma$ in $\GL_N$, shows that $d(h\phi(\gamma)h^{-1},h\phi'(\gamma)h^{-1}) < \eps/c$ for all $\gamma \in \Gamma$. Hence $d(\phi(\gamma),\phi'(\gamma)) < \eps$ for all $\gamma \in \Gamma$. As $\iota(\Gamma)$ is dense in $\widehat{\Gamma}$ and the extensions are continuous, we conclude that $d(\widehat{\phi},\widehat{\phi'}) \leq \eps$.
\end{proof}

\begin{rem}\label{R:Paper1}
In \cite{McSpit1}, we work with a fixed algebraically closed field $\Omega$ of characteristic $0$ and cardinality $\abs{\C}$, and with the topologies on $\Omega$ obtained by pulling back the absolute value of $\C_p$, the completion of $\overline{\Q_p}$, under the field isomorphisms $\Omega \to \C_p$. The reason for this choice is explained in \cite{McSpit1}. In the present paper, we instead fix a prime $p$ and work with $\overline{\Q_p}$ itself, which is not complete but has the advantage that its compact subgroups lie in the points of a finite extension of $\Q_p$ by Lemma \ref{L:Compact}. This is what makes the $p$--adic Lie theory of \S \ref{S:Adelic} available. The two settings are related by Lemma \ref{L:Compact}, which shows that a bounded representation in $\B{G}(\overline{\Q_p})$ has compact closure in $\B{G}(K)$ for a finite extension $K$ of $\Q_p$, and so remains bounded when $\overline{\Q_p}$ is enlarged to $\C_p$.
\end{rem}

\begin{thm}\label{T:RigidCorr}
For a finitely generated group $\Gamma$, a bounded representation $\phi$ of $\Gamma$ in $\B{G}(\overline{\Q_p})$ is rigid if and only if the induced representation $\widehat{\phi}$ of $\widehat{\Gamma}$ is rigid. Moreover, $\phi$ is Zariski dense if and only if $\widehat{\phi}$ is Zariski dense.
\end{thm}

\begin{proof}
In the forward direction, we know from Theorem \ref{T:LocalRigid} and Theorem \ref{T:BddOpen} that since $\phi$ is bounded and rigid, there is a neighborhood $U$ of $\phi$ in $X_\B{G}(\overline{\Q_p})$ consisting of bounded representations which are all conjugate to $\phi$. From Theorem \ref{T:BddCont}, $U$ corresponds to an open neighborhood of $\widehat{\phi}$, and each of the representations in this neighborhood is conjugate to $\widehat{\phi}$. Thus $\widehat{\phi}$ is a rigid representation of $\widehat{\Gamma}$ by definition.

In the reverse direction, let $W$ be an open neighborhood of $\widehat{\phi}$ which is contained in the orbit of $\widehat{\phi}$. By Theorem \ref{T:BddCont}, the set of restrictions to $\Gamma$ of the elements of $W$ is an open subset of $\Hom_{\mathrm{bdd}}(\Gamma,\B{G}(\overline{\Q_p}))$ consisting of conjugates of $\phi$. By Theorem \ref{T:BddOpen}, it is an open subset of $X_\B{G}(\overline{\Q_p})$ and so $\phi$ is rigid by Theorem \ref{T:LocalRigid}. For the last assertion, $\phi(\Gamma)$ is dense in $\widehat{\phi}(\widehat{\Gamma})$ in the classical topology and so these two subgroups have the same Zariski closure.
\end{proof}

We let $\mathcal{R}_p(\widehat{\Gamma},\B{G})$ denote the set of equivalence classes of rigid, Zariski dense elements of $\Hom_{\mathrm{cont}}(\widehat{\Gamma},\B{G}(\overline{\Q_p}))$. This set, together with the action of $\Gal(\overline{\Q_p}/\Q_p)$ on it, depends only on the topological group $\widehat{\Gamma}$.

\begin{cor}\label{C:RigidFiniteProf}
For $\Gamma$ finitely generated, $\widehat{\Gamma}$ has only finitely many conjugacy classes of rigid representations in $\B{G}(\overline{\Q_p})$. Moreover, the map $\phi \mapsto \widehat{\phi}$ induces a bijection from $\mathcal{R}^{\mathrm{bdd}}_{\overline{\Q_p}}(\Gamma,\B{G})$ to $\mathcal{R}_p(\widehat{\Gamma},\B{G})$ which is equivariant for the actions of $\Gal(\overline{\Q_p}/\Q_p)$.
\end{cor}

\begin{proof}
The two theorems above combine to show that the conjugacy classes of rigid representations of $\widehat{\Gamma}$ correspond to the conjugacy classes of bounded, rigid representations of $\Gamma$. Since there are only finitely many of the latter by Theorem \ref{T:RigidFinite}, the first statement follows. The second statement follows from the equivariance in Theorem \ref{T:BddCont} and from Theorem \ref{T:RigidCorr}.
\end{proof}

\begin{prop}\label{P:FDProf}
Let $\Gamma$ be a finitely generated group. For a bounded, Zariski dense representation $\phi$ of $\Gamma$ in $\B{G}(\overline{\Q_p})$ and its extension $\widehat{\phi}$ to $\widehat{\Gamma}$, the minimal fields of definition of $\phi(\Gamma)$ and of $\widehat{\phi}(\widehat{\Gamma})$ over $\Q_p$ are the same. The associated forms of $\B{G}$ are also the same.
\end{prop}

\begin{proof}
The subgroup $\widehat{\phi}(\widehat{\Gamma})$ is compact and contains $\phi(\Gamma)$ as a dense subgroup. Hence it is the closure of $\phi(\Gamma)$ in the classical topology and the claim is Proposition \ref{P:FDClosure}.
\end{proof}

\subsection{The universal rigid representations of a profinite completion}

Let $\Gamma$ be a finitely generated group. In analogy with Definition \ref{D:Universal}, we say that a tuple $(E_p,\B{G}_{E_p},f_p)$ is a \textbf{universal rigid representation of $\widehat{\Gamma}$ in $\B{G}$ at $p$} if $E_p$ is a finite \'etale $\Q_p$--algebra, $\B{G}_{E_p}$ is an $E_p$--form of $\B{G}$, and $f_p\colon \widehat{\Gamma} \to \B{G}_{E_p}(E_p)$ is a continuous homomorphism whose components have Zariski dense image such that $\tau \mapsto \tau_\ast f_p$ is a bijection from $\Hom_{\Q_p}(E_p,\overline{\Q_p})$ to $\mathcal{R}_p(\widehat{\Gamma},\B{G})$. Here $E_p$ is a finite product of finite extensions of $\Q_p$, the form $\B{G}_{E_p}$ is a collection of forms of $\B{G}$ over the factors of $E_p$, and $\tau_\ast f_p$ is defined exactly as in \S \ref{SS:Universal}.

\begin{thm}\label{T:UnivProf}
Let $\Gamma$ be a finitely generated group and let $(E,S,\B{G}_E,f)$ be the universal bounded rigid representation of $\Gamma$ in $\B{G}$.
\begin{itemize}
\item[(1)]
The tuple consisting of the $\Q_p$--algebra $\prod_{v \mid p,~v \notin S} E_v$, the base changes of $\B{G}_E$ to the fields $E_v$, and the homomorphism $(\widehat{f}_v)_{v \mid p,~v \notin S}$ is a universal rigid representation of $\widehat{\Gamma}$ in $\B{G}$ at $p$.
\item[(2)]
If $(E_p,\B{G}_{E_p},f_p)$ and $(E_p',\B{G}_{E_p'},f_p')$ are universal rigid representations of $\widehat{\Gamma}$ in $\B{G}$ at $p$, then there is a unique isomorphism of $\Q_p$--algebras $\lambda\colon E_p \to E_p'$ such that $(\tau' \circ \lambda)_\ast f_p = \tau'_\ast f_p'$ for all $\tau' \in \Hom_{\Q_p}(E_p',\overline{\Q_p})$, and a unique isomorphism $\Lambda$ from the base change of $\B{G}_{E_p}$ along $\lambda$ to $\B{G}_{E_p'}$ such that $\Lambda \circ \lambda \circ f_p = f_p'$.
\end{itemize}
\end{thm}

\begin{proof}
For (1), the homomorphisms of $\Q_p$--algebras from $\prod_{v \mid p,~v \notin S} E_v$ to $\overline{\Q_p}$ are in bijection, via restriction to $E$, with the set of $\tau \in \Hom_\Q(E,\overline{\Q_p})$ such that $v_\tau \notin S$. If $\tau$ is such a homomorphism, $F_i$ is the factor of $E$ through which $\tau$ factors, and $\beta\colon {^\tau\B{G}_i} \to \B{G}_{\overline{\Q_p}}$ is an isomorphism, then $\beta \circ \tau \circ \widehat{f}_{v_\tau}$ is the continuous extension of the bounded representation $\beta \circ \tau \circ f_i$ by Proposition \ref{P:BddPlaces} (3). Hence the map in question is the composition of the bijection of Proposition \ref{P:BddPlaces} (2) with the bijection of Corollary \ref{C:RigidFiniteProf}. The components of $(\widehat{f}_v)$ have Zariski dense image since the components of $f$ do.

The proof of (2) is identical to the proof of Theorem \ref{T:Universal} (3), with $\Q$ replaced by $\Q_p$ and $\Gamma$ replaced by $\widehat{\Gamma}$.
\end{proof}

By Theorem \ref{T:UnivProf}, we may speak of \textbf{the universal rigid representation of $\widehat{\Gamma}$ in $\B{G}$ at $p$}, and it depends only on the topological group $\widehat{\Gamma}$. Combining this with Proposition \ref{P:FDLocal} and Proposition \ref{P:FDProf}, we see that the factors of $E_p$ are the minimal fields of definition over $\Q_p$ of the images of the rigid, Zariski dense, continuous representations of $\widehat{\Gamma}$ in $\B{G}(\overline{\Q_p})$, and that these are the completions of the minimal fields of definition over $\Q$ of the images of the rigid, Zariski dense representations of $\Gamma$ at the places where those representations are bounded. We now come to the main result of this section, which relates the universal rigid representations of two finitely generated groups with isomorphic profinite completions. It is the main ingredient in our generalization of \cite[Theorem 4.8]{BMRS1} to general $\B{G}$.

\begin{lemma}\label{L:Transport}
Let $\Gamma$ and $\Delta$ be finitely generated groups with an isomorphism $\Phi\colon \widehat{\Delta} \to \widehat{\Gamma}$ and let $(E_p,\B{G}_{E_p},f_p)$ be a universal rigid representation of $\widehat{\Gamma}$ in $\B{G}$ at $p$. Then $(E_p,\B{G}_{E_p},f_p \circ \Phi)$ is a universal rigid representation of $\widehat{\Delta}$ in $\B{G}$ at $p$.
\end{lemma}

\begin{proof}
By (P2) of \S \ref{SS:Profinite}, the isomorphism $\Phi$ is a homeomorphism. Composition with $\Phi$ is therefore a bijection from $\Hom_{\mathrm{cont}}(\widehat{\Gamma},\B{G}(\overline{\Q_p}))$ to $\Hom_{\mathrm{cont}}(\widehat{\Delta},\B{G}(\overline{\Q_p}))$ which is an isometry, commutes with the actions of $\Aut(\B{G}_{\overline{\Q_p}})$ and $\Gal(\overline{\Q_p}/\Q_p)$, and preserves the image of each homomorphism. Hence it preserves the rigid homomorphisms and the Zariski dense homomorphisms and induces a bijection from $\mathcal{R}_p(\widehat{\Gamma},\B{G})$ to $\mathcal{R}_p(\widehat{\Delta},\B{G})$ which carries $\tau_\ast f_p$ to $\tau_\ast (f_p \circ \Phi)$ for every $\tau$. The claim follows from the definition.
\end{proof}

\begin{thm} \label{main-thm-aut}
Let $\Gamma$ and $\Delta$ be finitely generated groups with an isomorphism $\Phi\colon \widehat{\Delta} \to \widehat{\Gamma}$. Let $(E,S,\B{G}_E,f)$ and $(E',S',\B{G}_{E'},f')$ be the universal bounded rigid representations of $\Gamma$ and $\Delta$ in $\B{G}$, respectively. Then there are
\begin{itemize}
\item[(a)]
a bijection $b\colon V_{E,S} \to V_{E',S'}$,
\item[(b)]
for each $v \in V_{E,S}$, an isomorphism of topological fields $\lambda_v\colon E_v \to E'_{b(v)}$, and
\item[(c)]
for each $v \in V_{E,S}$, an isomorphism of algebraic groups $\Lambda_v$ over $E'_{b(v)}$ from the base change of $\B{G}_E$ along $\lambda_v \circ v\colon E \to E'_{b(v)}$ to the base change of $\B{G}_{E'}$ to $E'_{b(v)}$
\end{itemize}
such that
\begin{equation}\label{Eq:Intertwine}
\Lambda_v \circ \lambda_v \circ \widehat{f}_v \circ \Phi = \widehat{f'}_{b(v)}
\end{equation}
for all $v \in V_{E,S}$. Moreover, $b$, $\lambda_v$, and $\Lambda_v$ are uniquely determined by equation \eqref{Eq:Intertwine}. In particular, $(E,S)$ and $(E',S')$ are locally equivalent, the isomorphisms $\lambda_v$ induce an isomorphism of topological rings $\A_{E,S} \cong \A_{E',S'}$, and the isomorphisms $\Lambda_v \circ \lambda_v$ induce an isomorphism from the closure of $f(\Gamma)$ in $\B{G}_E(\A_{E,S})$ to the closure of $f'(\Delta)$ in $\B{G}_{E'}(\A_{E',S'})$ which carries $\widehat{f} \circ \Phi$ to $\widehat{f'}$.
\end{thm}

\begin{proof}
Fix a prime $p$ and let $(E_p,\B{G}_{E_p},f_p)$ and $(E_p',\B{G}_{E_p'},f_p')$ be the universal rigid representations of $\widehat{\Gamma}$ and $\widehat{\Delta}$ at $p$ given by Theorem \ref{T:UnivProf} (1). By Lemma \ref{L:Transport}, $(E_p,\B{G}_{E_p},f_p \circ \Phi)$ is a universal rigid representation of $\widehat{\Delta}$ in $\B{G}$ at $p$. By Theorem \ref{T:UnivProf} (2), there is a unique isomorphism of $\Q_p$--algebras
\[ \lambda_p\colon \prod_{v \mid p,~v \notin S} E_v \longrightarrow \prod_{v' \mid p,~v' \notin S'} E'_{v'} \]
and a unique isomorphism $\Lambda_p$ of the associated forms over $\lambda_p$ with $\Lambda_p \circ \lambda_p \circ f_p \circ \Phi = f_p'$. An isomorphism between finite products of fields is given by a bijection between the factors together with isomorphisms between the corresponding factors, and an isomorphism of $\Q_p$--algebras between finite extensions of $\Q_p$ is a homeomorphism. This gives the bijection $b$ on the places over $p$ and the isomorphisms $\lambda_v$ and $\Lambda_v$ for $v \mid p$ such that equation \eqref{Eq:Intertwine} holds. Conversely, an isomorphism of topological fields $E_v \to E'_{b(v)}$ can only exist when $v$ and $b(v)$ lie over the same prime, and so any data as in (a), (b), and (c) for which equation \eqref{Eq:Intertwine} holds assemble, for each $p$, to a pair $(\lambda_p,\Lambda_p)$ with $\Lambda_p \circ \lambda_p \circ f_p \circ \Phi = f_p'$. This identity implies that $(\tau' \circ \lambda_p)_\ast (f_p \circ \Phi) = \tau'_\ast f_p'$ for all $\tau'$, and so $\lambda_p$ and $\Lambda_p$ are the isomorphisms of Theorem \ref{T:UnivProf} (2). This gives the uniqueness. Letting $p$ vary gives (a), (b), and (c). The isomorphisms $\lambda_v$ map the ring of integers of $E_v$ onto the ring of integers of $E'_{b(v)}$ and so induce an isomorphism of the restricted products $\A_{E,S} \cong \A_{E',S'}$. Finally, the closure of $f(\Gamma)$ in $\B{G}_E(\A_{E,S})$ is the compact group $\widehat{f}(\widehat{\Gamma})$, on which the topology is the product topology, and likewise for $\Delta$. By equation \eqref{Eq:Intertwine}, the product of the isomorphisms $\Lambda_v \circ \lambda_v$ maps $\widehat{f}(\widehat{\Gamma})$ bijectively and continuously onto $\widehat{f'}(\widehat{\Delta})$.
\end{proof}

\subsection{Profinite invariants}

We record the consequences of Theorem \ref{main-thm-aut} that are used in the applications. They say that Galois rigidity, integrality, the arithmetic equivalence class of the field $E$, and the arithmetic subgroup containing the image are all profinite invariants. For a number field $L$ and an algebraic group $\B{H}$ over $L$ with a closed embedding in $\GL_N$ over $L$, we recall that a subgroup of $\B{H}(L)$ is \textbf{arithmetic} if it is commensurable with $\B{H}(\mathcal{O}_L) = \B{H}(L) \cap \GL(N,\mathcal{O}_L)$. Arithmetic subgroups of $\B{H}(L)$ are discrete subgroups of $\prod_{w \in V_L^\infty} \B{H}(L_w)$.

\begin{cor}\label{C:Invariants}
Let $\Gamma$ and $\Delta$ be finitely generated groups with $\widehat{\Gamma} \cong \widehat{\Delta}$ and let $(E,S,\B{G}_E,f)$ and $(E',S',\B{G}_{E'},f')$ be the universal bounded rigid representations of $\Gamma$ and $\Delta$ in $\B{G}$.
\begin{itemize}
\item[(1)]
We have $E \otimes_\Q \Q_p \cong E' \otimes_\Q \Q_p$ for all but finitely many primes $p$. In particular, $\Gamma$ and $\Delta$ have the same number of equivalence classes of rigid, Zariski dense representations in $\B{G}(\C)$, and $\Gamma$ has a rigid, Zariski dense representation in $\B{G}(\C)$ if and only if $\Delta$ does.
\item[(2)]
The group $\Gamma$ is $\B{G}$--Galois rigid if and only if $\Delta$ is $\B{G}$--Galois rigid. In this case, the number fields $E$ and $E'$ are arithmetically equivalent.
\item[(3)]
If $\Gamma$ is $\B{G}$--Galois rigid and $\B{G}$--integral, then $\Delta$ is $\B{G}$--Galois rigid and $\B{G}$--integral, the pairs $(E,V_E^\infty)$ and $(E',V_{E'}^\infty)$ are locally equivalent, and $f'(\Delta)$ is contained in an arithmetic subgroup of $\B{G}_{E'}(E')$. In particular, $f'(\Delta)$ is a discrete subgroup of the Lie group $\prod_{w \in V_{E'}^\infty} \B{G}_{E'}(E'_w)$ which is Zariski dense in $\B{G}_{E'}$.
\end{itemize}
\end{cor}

\begin{proof}
For (1), let $p$ be a prime such that no place of $E$ over $p$ is in $S$ and no place of $E'$ over $p$ is in $S'$. By Theorem \ref{main-thm-aut} and the decomposition \eqref{Eq:LocalDecomp}, we have $E \otimes_\Q \Q_p \cong E' \otimes_\Q \Q_p$. In particular, $E$ and $E'$ have the same dimension over $\Q$. By Theorem \ref{T:Universal} (2), this dimension is the number of equivalence classes of rigid, Zariski dense representations in $\B{G}(\C)$. For (2), if $E$ is a field, then $E'$ is a field which is arithmetically equivalent to $E$ by (1) and Lemma \ref{L:EtaleField}. For (3), the algebra $E'$ is a field with $[E':\Q] = [E:\Q]$ by (2). Let $p$ be a prime. As $S = V_E^\infty$, Theorem \ref{main-thm-aut} gives an isomorphism between $E \otimes_\Q \Q_p$ and the product of the fields $E'_{v'}$ over the places $v'$ of $E'$ over $p$ which are not in $S'$. Comparing dimensions over $\Q_p$ with the decomposition \eqref{Eq:LocalDecomp} for $E'$, we see that no place of $E'$ over $p$ is in $S'$. Hence $S' = V_{E'}^\infty$ and so $\Delta$ is $\B{G}$--integral and $(E,V_E^\infty)$ and $(E',V_{E'}^\infty)$ are locally equivalent. Fix a closed embedding of $\B{G}_{E'}$ in $\GL_N$ over $E'$. For each finite place $w$ of $E'$, the subgroup $f'(\Delta)$ is bounded in $\GL(N,E'_w)$ and so the $\mathcal{O}_w$--submodule $M_w$ of $(E'_w)^N$ generated by the images of $\mathcal{O}_w^N$ under the elements of $f'(\Delta)$ is a lattice which is stable under $f'(\Delta)$. By the proof of Proposition \ref{P:BddPlaces} (1), we have $M_w = \mathcal{O}_w^N$ for all but finitely many $w$. Hence the set $M$ of vectors in $(E')^N$ which lie in $M_w$ for all $w$ is an $\mathcal{O}_{E'}$--lattice in $(E')^N$ which is stable under $f'(\Delta)$. The stabilizer of $M$ in $\B{G}_{E'}(E')$ is an arithmetic subgroup which contains $f'(\Delta)$.
\end{proof}

Theorem \ref{main-thm-aut} and Corollary \ref{C:Invariants} are the analogue for general $\B{G}$ of the assertions of \cite[Theorem 4.8]{BMRS1} on the fields and the quaternion algebras (see also \cite[Corollary 4.11]{BMRS1}). We emphasize that $\Delta$ need not inject under $f'$ and that $f'(\Delta)$ need not have finite index in the arithmetic subgroup. Controlling these two defects is the main difficulty in applications of Theorem \ref{main-thm-aut} to profinite rigidity. The results above concern rigid representations. The number of equivalence classes of all Zariski dense representations is also a profinite invariant when it is finite. For $\SL_2$, the argument below is that of \cite[Prop 4.1]{BMRS1}. For reductive $\B{G}$, the finiteness of the character variety is shown to be a profinite invariant in \cite[Theorem 1.6 and Corollary 1.7]{McSpit1} by a different argument.

\begin{lemma}\label{L:Cassels}
Let $\Delta$ be a finitely generated group and let $\rho_1,\dots,\rho_r$ be pairwise inequivalent, Zariski dense representations of $\Delta$ in $\B{G}(\C)$. Then there exist a prime $p$ and pairwise inequivalent, bounded, Zariski dense representations $\rho_1',\dots,\rho_r'$ of $\Delta$ in $\B{G}(\overline{\Q_p})$.
\end{lemma}

\begin{proof}
Fix a finite generating set $\Sigma'$ of $\Delta$ with $\Sigma' = (\Sigma')^{-1}$ and let $F$ be the subfield of $\C$ generated by the entries of the matrices $\rho_j(s)$ for $s \in \Sigma'$ and $1 \leq j \leq r$. Then $F$ is a finitely generated extension of $\Q$ and $\rho_j(\Delta) \leq \B{G}(F)$ for all $j$. By Cassels' embedding theorem \cite{Cas}, there exist a prime $p$ and an embedding of fields $\alpha\colon F \to \Q_p$ which maps every non-zero entry of each of the matrices $\rho_j(s)$ to a unit of $\Z_p$. As $\Sigma' = (\Sigma')^{-1}$, the matrices $\alpha(\rho_j(s))$ and their inverses have entries in $\Z_p$. Hence $\rho_j' = \alpha \circ \rho_j$ is a representation of $\Delta$ in $\B{G}(\overline{\Q_p})$ with $\rho_j'(\Delta) \leq \GL(N,\Z_p)$ and so $\rho_j'$ is bounded. As in the proof of Proposition \ref{P:FDLocal}, the argument in the proof of Lemma \ref{L:Descent} shows that $\rho_j'(\Delta)$ is Zariski dense in $\B{G}$. Suppose that $\beta \circ \rho_i' = \rho_j'$ for some $\beta \in \Aut(\B{G}_{\overline{\Q_p}})$. Then $\beta$ maps the Zariski dense subset $\rho_i'(\Delta)$ of $\B{G}(\alpha(F))$ into $\B{G}(\alpha(F))$ and so, by Lemma \ref{L:Descent}, $\beta$ is the base change of an automorphism of $\B{G}_{\alpha(F)}$. Transporting this automorphism along the isomorphism $\alpha^{-1}\colon \alpha(F) \to F$ and extending scalars to $\C$, we obtain an element of $\Aut(\B{G}_\C)$ which carries $\rho_i$ to $\rho_j$, and so $i = j$.
\end{proof}

\begin{prop}\label{P:CountZD}
Let $\Gamma$ and $\Delta$ be finitely generated groups with $\widehat{\Gamma} \cong \widehat{\Delta}$. If $\Gamma$ has only finitely many equivalence classes of Zariski dense representations in $\B{G}(\C)$, then $\Delta$ has the same number of equivalence classes of Zariski dense representations in $\B{G}(\C)$.
\end{prop}

\begin{proof}
It suffices to show that if $\Delta$ has $r$ pairwise inequivalent, Zariski dense representations $\rho_1,\dots,\rho_r$ in $\B{G}(\C)$, then so does $\Gamma$. Indeed, this shows that $\Delta$ has at most as many equivalence classes of Zariski dense representations as $\Gamma$, and the reverse inequality follows by exchanging the roles of $\Gamma$ and $\Delta$. Let $p$ and $\rho_1',\dots,\rho_r'$ be as in Lemma \ref{L:Cassels}. Let $\Phi\colon \widehat{\Delta} \to \widehat{\Gamma}$ be an isomorphism, which is an isomorphism of topological groups by (P2) of \S \ref{SS:Profinite}, and let $\iota\colon \Gamma \to \widehat{\Gamma}$ be the canonical homomorphism. By Theorem \ref{T:BddCont}, $\psi_j = \widehat{\rho_j'} \circ \Phi^{-1} \circ \iota$ is a bounded representation of $\Gamma$ in $\B{G}(\overline{\Q_p})$ whose continuous extension is $\widehat{\rho_j'} \circ \Phi^{-1}$. The images of $\widehat{\rho_j'} \circ \Phi^{-1}$ and $\widehat{\rho_j'}$ are equal and so $\psi_j$ is Zariski dense by Theorem \ref{T:RigidCorr}. If $\beta \circ \psi_i = \psi_j$ for some $\beta \in \Aut(\B{G}_{\overline{\Q_p}})$, then $\beta \circ \widehat{\rho_i'} \circ \Phi^{-1} = \widehat{\rho_j'} \circ \Phi^{-1}$ by the equivariance in Theorem \ref{T:BddCont}. Hence $\beta \circ \rho_i' = \rho_j'$ and so $i = j$. Finally, $\C$ and $\overline{\Q_p}$ are algebraically closed fields of characteristic zero of the same uncountable cardinality and so there is an isomorphism of fields $\omega\colon \overline{\Q_p} \to \C$. As $\B{G}$ is defined over $\Q$, composition with $\omega$ is a bijection from $\Hom(\Gamma,\B{G}(\overline{\Q_p}))$ to $\Hom(\Gamma,\B{G}(\C))$ which preserves Zariski density and equivalence. Therefore, $\omega \circ \psi_1,\dots,\omega \circ \psi_r$ are pairwise inequivalent, Zariski dense representations of $\Gamma$ in $\B{G}(\C)$.
\end{proof}

Let $\Gamma$ and $\Delta$ be finitely generated groups with $\widehat{\Gamma} \cong \widehat{\Delta}$, let $(E,S,\B{G}_E,f)$ and $(E',S',\B{G}_{E'},f')$ be as in Corollary \ref{C:Invariants}, and suppose that $\Gamma$ has only finitely many equivalence classes of Zariski dense representations in $\B{G}(\C)$, all of which are rigid. By Theorem \ref{T:Universal} (2), the number of these classes is $\dim_\Q E$. By Proposition \ref{P:CountZD} and Corollary \ref{C:Invariants} (1), the group $\Delta$ has exactly $\dim_\Q E$ equivalence classes of Zariski dense representations in $\B{G}(\C)$ and exactly $\dim_\Q E' = \dim_\Q E$ equivalence classes of rigid, Zariski dense representations in $\B{G}(\C)$. Hence every Zariski dense representation of $\Delta$ in $\B{G}(\C)$ is rigid as well. In particular, when $E$ is a field, every Zariski dense representation of $\Gamma$ in $\B{G}(\C)$ is obtained from $f$ via an embedding of $E$ in $\C$, and the same then holds for $\Delta$, $E'$, and $f'$. For $\B{G} = \SL_2$, this is the statement that $\Gamma$ and $\Delta$ are Galois rigid in the sense of \cite{BMRS1}. In this way, Theorem \ref{main-thm-aut}, Corollary \ref{C:Invariants}, and Proposition \ref{P:CountZD} generalize \cite[Theorem 4.8]{BMRS1} from $\SL_2$ to general $\B{G}$. We note that the rigidity hypothesis above is automatic when the Lie algebra of $\B{G}$ is absolutely simple, since by Lemma \ref{L:ZDOpen} (3), if $\Gamma$ has only finitely many equivalence classes of Zariski dense representations in $\B{G}(\C)$, then all of these representations are rigid.

\section{Locally rigid lattices}\label{S:RankOne}

In this section we apply Theorem \ref{main-thm-aut} to lattices which are locally rigid, where the rigid representation required by the theorem is provided by the inclusion of the lattice. Recall that a \textbf{lattice} in a locally compact group is a discrete subgroup of finite covolume, and that a lattice is \textbf{cocompact} if the quotient is compact. Let $F$ be one of $\R$ or $\C$ and let $\B{H}$ be a connected, adjoint, absolutely simple algebraic group over $F$ such that the Lie group $\B{H}(F)$ is not compact. Let $\Gamma$ be a lattice in $\B{H}(F)$ and recall that $\Gamma$ is finitely generated (see \cite{GR,Rag}). We let $\B{G}$ be the split, adjoint algebraic group over $\Q$ of the same type as $\B{H}$ and we fix an isomorphism between the base changes of $\B{H}$ and $\B{G}$ to $\C$. This allows us to view $\Gamma$ as a subgroup of $\B{G}(\C)$, and we denote the inclusion by $i\colon \Gamma \to \B{G}(\C)$. We let $\Fr{h}$ denote the Lie algebra of the Lie group $\B{H}(F)$, viewed as a real vector space on which $\Gamma$ acts by the adjoint representation.

\begin{prop}\label{P:LocallyRigid}
If $H^1(\Gamma,\Fr{h}) = 0$, then $i\colon \Gamma \to \B{G}(\C)$ is a rigid, Zariski dense representation. The vanishing $H^1(\Gamma,\Fr{h}) = 0$ holds in each of the following cases.
\begin{itemize}
\item[(1)]
$\Gamma$ is cocompact and $\B{H}(F)$ is not locally isomorphic to $\SL(2,\R)$.
\item[(2)]
$\Gamma$ is not cocompact, $\B{H}(F)$ has real rank one, and $\B{H}(F)$ is not locally isomorphic to $\SL(2,\R)$ or $\SL(2,\C)$.
\end{itemize}
\end{prop}

\begin{proof}
The vanishing in case (1) is due to Weil \cite{Weil1,Weil2} and in case (2) to Garland--Raghunathan \cite{GR}. These results are stated for lattices in connected groups. They apply to the intersection of $\Gamma$ with the identity component of $\B{H}(F)$, which has finite index in $\Gamma$, and the restriction map in cohomology with real coefficients to a subgroup of finite index is injective. By the Borel density theorem (see \cite[Ch.~V]{Rag}), the lattice $\Gamma$ is Zariski dense in $\B{H}$ and so $i$ is Zariski dense. Let $\Fr{g}_\C$ be the Lie algebra of the complex Lie group $\B{G}(\C)$. When $F = \C$, we have $\Fr{g}_\C = \Fr{h}$ and when $F = \R$, we have $\Fr{g}_\C = \Fr{h} \otimes_\R \C$. In both cases, $H^1(\Gamma,\Fr{g}_\C) = 0$. By a theorem of Weil \cite{Weil2} (see also \cite[Theorem 6.7]{Rag}), the orbit of $i$ under conjugation by $\B{G}(\C)$ is open in $X_\B{G}(\C)$ in the classical topology. By Theorem \ref{T:LocalRigid}, the representation $i$ is rigid.
\end{proof}

In particular, when $H^1(\Gamma,\Fr{h}) = 0$, the class of $i$ corresponds to a homomorphism $\tau_0\colon E \to \C$ where $(E,S,\B{G}_E,f)$ is the universal bounded rigid representation of $\Gamma$ in $\B{G}$. If $L$ is the factor of $E$ through which $\tau_0$ factors, then $\tau_0(L)$ is the minimal field of definition of a conjugate of $i(\Gamma)$ which is contained in $\B{G}(\overline{\Q})$, where $\overline{\Q}$ denotes the algebraic closure of $\Q$ in $\C$.

\begin{thm}\label{T:RankOne}
Suppose that $\Gamma$ and $\B{G}$ are as above with $H^1(\Gamma,\Fr{h}) = 0$ and that $\Delta$ is a finitely generated group with $\widehat{\Delta} \cong \widehat{\Gamma}$. Then the conclusions of Theorem \ref{main-thm-aut} hold for the universal bounded rigid representations $(E,S,\B{G}_E,f)$ and $(E',S',\B{G}_{E'},f')$ of $\Gamma$ and $\Delta$ in $\B{G}$, and the algebras $E$ and $E'$ are not zero. In particular, $\Delta$ has a rigid, Zariski dense representation in $\B{G}(\C)$ whose image is contained in the points of a form of $\B{G}$ over a number field. If, in addition, $\Gamma$ is $\B{G}$--Galois rigid and $\B{G}$--integral, so that $E$ is a number field $L$, then there exist a number field $L'$ with $(L,V_L^\infty)$ and $(L',V_{L'}^\infty)$ locally equivalent, an $L'$--form $\B{G}'$ of $\B{G}$, and a homomorphism from $\Delta$ to an arithmetic subgroup of $\B{G}'(L')$ with Zariski dense image. In particular, the image of this homomorphism is a discrete subgroup of the semisimple Lie group $\prod_{w \in V_{L'}^\infty} \B{G}'(L'_w)$ whose projection to each factor is Zariski dense.
\end{thm}

\begin{proof}
By Proposition \ref{P:LocallyRigid}, the algebra $E$ is not zero. The first two assertions follow from Theorem \ref{main-thm-aut} and Corollary \ref{C:Invariants} (1). The remaining assertions are Corollary \ref{C:Invariants} (3).
\end{proof}

For example, let $\Gamma$ be a cocompact lattice in $\PSL(2,\C) = \PGL(2,\C)$, so that $\B{G} = \PGL_2$. The forms of $\PGL_2$ over a number field $L'$ are the groups $\PGL_1(B')$ where $B'$ is a quaternion algebra over $L'$ and $\PGL_1(B')$ denotes the quotient of the algebraic group of invertible elements of $B'$ by its center, and $\PGL_1(B')(L'_w)$ is isomorphic to $\PGL(2,\C)$, $\PGL(2,\R)$, or $\SO(3)$ for $w \in V_{L'}^\infty$. Also, $\Gamma$ is $\PGL_2$--integral when it is $\PGL_2$--Galois rigid and has integral traces, by which we mean that the traces of the elements of the preimage of $\Gamma$ in $\SL(2,\C)$ are algebraic integers. Indeed, a finitely generated, irreducible subgroup of $\SL(2,\overline{\Q_p})$ whose traces are in $\overline{\Z_p}$ is bounded. Theorem \ref{T:RankOne} gives the following.

\begin{cor}\label{C:Kleinian}
Let $\Gamma$ be a cocompact lattice in $\PSL(2,\C)$ and let $\Delta$ be a finitely generated group with $\widehat{\Delta} \cong \widehat{\Gamma}$. Then $\Delta$ has a rigid, Zariski dense representation in $\PSL(2,\C)$. If $\Gamma$ is $\PGL_2$--Galois rigid and has integral traces, then $\Delta$ has a representation with discrete image in a product of copies of $\PGL(2,\R)$, $\PGL(2,\C)$, and $\SO(3)$ such that the projection to each factor has Zariski dense image.
\end{cor}

\section{Groups with adelic profinite completions}\label{S:Adelic}

In this section we study finitely generated groups whose profinite completions are subgroups of products of $p$--adic groups. We begin with a general observation and then specialize to compact open subgroups of the groups of finite adele points of simple algebraic groups over number fields, where the results of the previous sections can be brought to bear.

\subsection{The universal representation}

Fix an integer $n \geq 1$. Let $\Gamma$ be a finitely generated group and $\innp{g_1,\dots,g_m~|~r_1,r_2,\dots}$ be a presentation (possibly with infinitely many relations). Let $X^l$ for $l$ from $1$ to $m$ be the $n$ by $n$ matrix whose $(i,j)$th entry is the variable $x^l_{ij}$. We associate $X^l$ to $g_l$ so that each $r_j$ gives a product of the $X^l$ and their inverses, and setting this product equal to the identity matrix $I_n$ gives a collection of $n^2$ equations. Let $I$ be the ideal in $\Z[x^l_{ij},\det(X^l)^{-1}]$ generated by all of these equations as $r_j$ ranges over all of the relations. Let $R_0 = \Z[x^l_{ij},\det(X^l)^{-1}] / I$, and $\rho_0\colon \Gamma \to \GL(n,R_0)$ be the representation sending $g_l$ to $X^l$. Now $\mathrm{Spec}(R_0)$ is the representation scheme of $\Gamma$ in $\GL_n$ over $\Z$ and $\rho_0$ is the universal representation. What this means is that for any commutative ring $A$, there is a bijection between $\Hom(\Gamma, \GL(n,A))$ and the set of ring homomorphisms from $R_0$ to $A$, which is given by sending $\phi\colon R_0 \to A$ to $\phi_\ast \circ \rho_0$ where $\phi_\ast\colon \GL(n,R_0) \to \GL(n,A)$ is the map applying $\phi$ entrywise.

Now a representation into $\GL(n,R_0)$ would not usually be called a linear representation, as $R_0$ will not generally embed into a field of characteristic zero. To fix this, note that $R_0$ is Noetherian, so it has a finite collection of minimal primes. Let $P_1,\dots,P_s$ be the minimal primes of $R_0$ for which $R_i = R_0/P_i$ has characteristic zero. These correspond to the irreducible components of $\mathrm{Spec}(R_0)$ whose function fields have characteristic zero. The maps $R_0 \to R_i$ induce representations $\rho_i\colon \Gamma \to \GL(n,R_i)$. If $A$ is an integral domain of characteristic zero, the kernel of any ring homomorphism $R_0 \to A$ is a prime ideal that contains one of the $P_i$, and so the homomorphism factors through $R_0 \to R_i$ for some, not necessarily unique, $i$. So any representation $\Gamma \to \GL(n,A)$ factors through $\rho_i$ for some, not necessarily unique, $i$. Let
\[ \rho\colon \Gamma \longrightarrow \prod_{i=1}^s \GL(n,R_i) \]
be the product of the $\rho_i$. As each $R_i$ is a finitely generated integral domain of characteristic zero, the $R_i$ embed in $\C$ and so $\rho$ is a representation of $\Gamma$ in $\GL(ns,\C)$.

For a commutative ring $R$, we let $\widehat{R}$ denote the profinite completion of the ring $R$. That is, $\widehat{R}$ is the inverse limit of the finite quotient rings of $R$. The group $\GL(n,\widehat{R})$ is profinite and so each $\rho_i$ induces a continuous homomorphism $\widehat{\rho_i}\colon \widehat{\Gamma} \to \GL(n,\widehat{R_i})$. We let $\widehat{\rho}$ be the product of the $\widehat{\rho_i}$. We will say that $\Gamma$ has the \textbf{congruence subgroup property with respect to $\rho$} if $\widehat{\rho}$ is injective. By a \textbf{profinite ring} we mean a compact, Hausdorff, totally disconnected topological ring. Such a ring is the inverse limit of its quotients by its open ideals, which are finite rings. For instance, the ring of integers of a finite extension of $\Q_p$ is a profinite ring.

\begin{thm}\label{T:UnivRep}
Let $\Gamma$ be a finitely generated group.
\begin{itemize}
\item[(1)]
If $A$ is a profinite ring which is an integral domain of characteristic zero, then every continuous representation $\widehat{\Gamma} \to \GL(n,A)$ factors through $\widehat{\rho_i}$ for some $i$ with $1 \leq i \leq s$.
\item[(2)]
Suppose that $\Gamma$ is residually finite and has an adelic profinite completion in the sense that there is an injective, continuous homomorphism from $\widehat{\Gamma}$ to $\prod_p \GL(n,\Z_p)$. Then $\rho$ is injective and $\Gamma$ has the congruence subgroup property with respect to $\rho$. In particular, $\Gamma$ is linear over $\C$.
\end{itemize}
\end{thm}

\begin{proof}
For (1), let $\psi\colon \widehat{\Gamma} \to \GL(n,A)$ be a continuous representation. The composition of $\psi$ with the canonical homomorphism $\Gamma \to \widehat{\Gamma}$ corresponds to a ring homomorphism $R_0 \to A$, which factors through a homomorphism $\phi\colon R_i \to A$ for some $i$ as $A$ is an integral domain of characteristic zero. As $A$ is the inverse limit of its quotients by its open ideals, $\phi$ extends to a continuous homomorphism $\widehat{\phi}\colon \widehat{R_i} \to A$. The continuous homomorphisms $\psi$ and $\widehat{\phi}_\ast \circ \widehat{\rho_i}$ agree on the image of $\Gamma$ in $\widehat{\Gamma}$, which is dense, and so are equal. For (2), for each $p$ we get a continuous representation of $\widehat{\Gamma}$ in $\GL(n,\Z_p)$, and the intersection of the kernels of these representations is trivial. The profinite rings $\Z_p$ are integral domains of characteristic zero, so each of these representations factors through $\widehat{\rho}$ by (1). Thus $\widehat{\rho}$ is injective. As $\Gamma$ is residually finite, $\Gamma$ injects into $\widehat{\Gamma}$ and so $\rho$ must be injective as well.
\end{proof}

Note that the proof of the above theorem works just as well if we assume that $\widehat{\Gamma}$ is a subgroup of $\prod_j \GL(n,\mathcal{O}_j)$ where the index set is arbitrary and the $\mathcal{O}_j$ are rings of integers of finite extensions of the fields $\Q_p$.

Now the ring $\prod_i R_i$ is very large, so the injective representation $\rho$ is not as useful as it could be. However, if we make additional assumptions about the adelic profinite group $\widehat{\Gamma}$, we can use the results from previous sections to produce representations with coefficients in a number field.

\subsection{Continuous representations of adelic groups}\label{SS:AdelicReps}

We fix the following notation for the remainder of this section. Let $K$ be a number field and let $\B{H}$ be a connected, simply connected, absolutely almost simple algebraic group over $K$ with center $\mathrm{Z}(\B{H})$. We let $\overline{\B{H}} = \B{H}/\mathrm{Z}(\B{H})$ be the associated adjoint group and let $\B{G}$ be the split, adjoint algebraic group over $\Q$ of the same type as $\B{H}$, so that $\B{G}$ is connected with trivial center and $\Aut(\B{G}_\Omega)$ contains $\B{G}(\Omega)$ as a subgroup of finite index for every algebraically closed field $\Omega$ containing $\Q$. We fix a closed embedding of $\B{G}$ in $\GL_N$ over $\Q$. We let $\Fr{h}$ and $\Fr{g}$ be the Lie algebras of $\B{H}$ and $\B{G}$, which are Lie algebras over $K$ and $\Q$, respectively. The Lie algebra $\Fr{g}$ is absolutely simple and so Lemma \ref{L:ZDOpen} applies to $\B{G}$. Let $S$ be a finite set of places of $K$ which contains $V_K^\infty$ and let $U$ be a compact open subgroup of $\B{H}(\A_{K,S})$. For $v \in V_{K,S}$, we let
\[ \pr_v\colon U \longrightarrow \B{H}(K_v), \quad \overline{\pr}_v\colon U \longrightarrow \overline{\B{H}}(K_v) \]
be the projection and its composition with the quotient map. If $p$ is a prime and $\tau\colon K \to \overline{\Q_p}$ is an embedding of fields, we let $v_\tau$ be the place of $K$ over $p$ determined by $\tau$, as in \S \ref{SS:BddPlaces}. If $v_\tau \notin S$, then $\tau$ extends to a continuous embedding of $K_{v_\tau}$ in $\overline{\Q_p}$ and we let
\[ \overline{\pr}_\tau\colon U \longrightarrow \overline{\B{H}}(K_{v_\tau}) \longrightarrow {^\tau\overline{\B{H}}}(\overline{\Q_p}) \]
be the composition of $\overline{\pr}_{v_\tau}$ with the homomorphism induced by $\tau$.

The group $U$ has an open normal subgroup of the form $W = \prod_{v \in V_{K,S}} W_v$ where $W_v$ is an open subgroup of $\B{H}(K_v)$ and $W_v = \B{H}(\mathcal{O}_v)$ for all but finitely many $v$. For a prime $p$, we write $W = W_p \times W^p$ where $W_p$ is the product of the $W_v$ with $v \mid p$ and $W^p$ is the product of the $W_v$ with $v \nmid p$. The group $W_p$ is an open subgroup of $\prod_{v \mid p,~v \notin S} \B{H}(K_v)$, which is a Lie group over $\Q_p$ with Lie algebra
\[ \Fr{l} = \bigoplus_{v \mid p,~v \notin S} \Fr{h} \otimes_K K_v, \quad \Fr{l} \otimes_{\Q_p} \overline{\Q_p} = \bigoplus_{\tau} \Fr{h}^\tau, \quad \Fr{h}^\tau = \Fr{h} \otimes_{K,\tau} \overline{\Q_p}, \]
where $\tau$ ranges over the embeddings $K \to \overline{\Q_p}$ with $v_\tau \notin S$, and each $\Fr{h}^\tau$ is a simple Lie algebra as $\B{H}$ is absolutely almost simple. We will use that continuous homomorphisms between Lie groups over $\Q_p$ are analytic (see \cite[Theorem 9.4]{DDMS} or \cite[Part II, Ch.~V, \S 9]{Ser-LALG}), and that two such homomorphisms with the same differential agree on an open subgroup (see \cite[Part II, Ch.~V, \S 7]{Ser-LALG}). The first step is to show that a continuous representation of $U$ with Zariski dense image only sees the places over a single prime.

\begin{lemma}\label{L:AdelicPrimeToP}
Let $p$ be a prime and let $\psi\colon U \to \B{G}(\overline{\Q_p})$ be a continuous homomorphism with Zariski dense image. Then $\psi(U) \leq \B{G}(L)$ for some finite extension $L$ of $\Q_p$, the homomorphism $\psi$ is trivial on $W^p$, and $\psi(W_p)$ is Zariski dense in $\B{G}$.
\end{lemma}

\begin{proof}
By Lemma \ref{L:Compact}, we have $\psi(U) \leq \B{G}(L)$ for some finite extension $L$ of $\Q_p$. The group $\GL(N,L)$ has an open subgroup $P$ which is a torsion-free pro--$p$ group, and $\psi^{-1}(P)$ is an open subgroup of $U$. Hence there is a finite subset $F$ of $V_{L,S}$ such that $\psi(W_v) \leq P$ for all $v \notin F$. Let $v \in V_{L,S}$ with $v \nmid p$ and let $\ell \ne p$ be the residue characteristic of $v$. The group $W_v$ has an open subgroup $Q_v$ which is a pro--$\ell$ group. As a continuous homomorphism from a pro--$\ell$ group to a pro--$p$ group is trivial, the homomorphism $\psi$ is trivial on the open subgroup $Q_v \cap \psi^{-1}(P)$ of $W_v$ and so $\psi(W_v)$ is finite. If also $v \notin F$, then $\psi(W_v)$ is a finite subgroup of the torsion-free group $P$ and so is trivial. By continuity, $\psi(W^p)$ is the subgroup generated by the finite, pairwise commuting subgroups $\psi(W_v)$ for $v \in F$ with $v \nmid p$, and so is finite. As $\psi(W)$ has finite index in $\psi(U)$ and $\B{G}$ is connected, $\psi(W) = \psi(W_p)\psi(W^p)$ is Zariski dense in $\B{G}$. Since $\psi(W^p)$ is finite, the Zariski closure of $\psi(W_p)$ has finite index in $\B{G}$ and so $\psi(W_p)$ is Zariski dense in $\B{G}$. As $\psi(W^p)$ centralizes $\psi(W_p)$ and $\B{G}$ has trivial center, $\psi(W^p)$ is trivial.
\end{proof}

The second step uses the Lie algebra to identify the representation on an open subgroup.

\begin{lemma}\label{L:AdelicLie}
Let $p$ be a prime and let $\psi\colon U \to \B{G}(\overline{\Q_p})$ be a continuous homomorphism with Zariski dense image. Then there exist an embedding $\tau\colon K \to \overline{\Q_p}$ with $v_\tau \notin S$ and an isomorphism $\beta\colon {^\tau\overline{\B{H}}} \to \B{G}_{\overline{\Q_p}}$ of algebraic groups over $\overline{\Q_p}$ such that $\psi$ and $\beta \circ \overline{\pr}_\tau$ agree on an open normal subgroup of $U$. The embedding $\tau$ is uniquely determined by $\psi$.
\end{lemma}

\begin{proof}
Let $L$ be as in Lemma \ref{L:AdelicPrimeToP}. The group $\B{G}(L)$ is a Lie group over $\Q_p$ with Lie algebra $\Fr{g} \otimes_\Q L$. As the restriction of $\psi$ to $W_p$ is analytic, it has a differential $d\psi\colon \Fr{l} \to \Fr{g} \otimes_\Q L$, which is a homomorphism of Lie algebras over $\Q_p$ such that $d\psi \circ \Ad(w) = \Ad(\psi(w)) \circ d\psi$ for all $w \in W_p$. Let $D$ be the $\overline{\Q_p}$--linear extension of $d\psi$ to $\Fr{l} \otimes_{\Q_p} \overline{\Q_p}$. The image of $D$ is a subspace of $\Fr{g} \otimes_\Q \overline{\Q_p}$ which is stable under $\Ad(\psi(W_p))$, hence under $\Ad(\B{G}(\overline{\Q_p}))$ by Lemma \ref{L:AdelicPrimeToP}, and so it is an ideal of the simple Lie algebra $\Fr{g} \otimes_\Q \overline{\Q_p}$. If $D$ were zero, then $\psi$ would be trivial on an open subgroup of $W_p$ and $\psi(W_p)$ would be finite, which is impossible. Hence $D$ is surjective. The kernel of $D$ is an ideal of $\bigoplus_\tau \Fr{h}^\tau$ with simple quotient and so there is a unique $\tau$ such that $D$ is zero on $\Fr{h}^{\tau'}$ for all $\tau' \ne \tau$ and restricts to an isomorphism from $\Fr{h}^\tau$ to $\Fr{g} \otimes_\Q \overline{\Q_p}$. The groups ${^\tau\overline{\B{H}}}$ and $\B{G}_{\overline{\Q_p}}$ are adjoint groups with Lie algebras $\Fr{h}^\tau$ and $\Fr{g} \otimes_\Q \overline{\Q_p}$. As an adjoint semisimple group is the identity component of the automorphism group of its Lie algebra, this isomorphism of Lie algebras is the differential of a unique isomorphism of algebraic groups $\beta\colon {^\tau\overline{\B{H}}} \to \B{G}_{\overline{\Q_p}}$.

Enlarging $L$, we can assume that $L$ contains $\tau(K)$ and that $\beta$ is defined over $L$, so that $\beta \circ \overline{\pr}_\tau$ maps $U$ into $\B{G}(L)$. By construction, the continuous homomorphisms $\psi$ and $\beta \circ \overline{\pr}_\tau$ from $W_p$ to $\B{G}(L)$ have the same differential and so they agree on an open subgroup of $W_p$. As both are trivial on $W^p$, they agree on an open subgroup of $W$, which we can shrink to an open normal subgroup of $U$. Finally, the embedding $\tau$ is determined by the kernel of $D$, which is determined by $\psi$.
\end{proof}

\begin{prop}\label{P:AdelicReps}
Let $p$ be a prime. If $\psi\colon U \to \B{G}(\overline{\Q_p})$ is a continuous homomorphism with Zariski dense image, then there is a unique embedding $\tau\colon K \to \overline{\Q_p}$ with $v_\tau \notin S$ and a unique isomorphism $\beta\colon {^\tau\overline{\B{H}}} \to \B{G}_{\overline{\Q_p}}$ of algebraic groups over $\overline{\Q_p}$ such that $\psi = \beta \circ \overline{\pr}_\tau$.
\end{prop}

\begin{proof}
Let $\tau$, $\beta$, and the open normal subgroup $U_1$ of $U$ be as in Lemma \ref{L:AdelicLie}. For $u \in U$ and $u_1 \in U_1$, we have
\[ \psi(u)\psi(u_1)\psi(u)^{-1} = \psi(uu_1u^{-1}) = \beta(\overline{\pr}_\tau(uu_1u^{-1})) = \beta(\overline{\pr}_\tau(u))\psi(u_1)\beta(\overline{\pr}_\tau(u))^{-1}. \]
As $\psi(U_1)$ has finite index in $\psi(U)$ and $\B{G}$ is connected, $\psi(U_1)$ is Zariski dense in $\B{G}$. As $\B{G}$ has trivial center, we conclude that $\psi = \beta \circ \overline{\pr}_\tau$ on $U$. For the uniqueness, $\tau$ is unique by Lemma \ref{L:AdelicLie} and $\beta$ is then determined since the image of $\overline{\pr}_\tau$ is Zariski dense in ${^\tau\overline{\B{H}}}$, as open subgroups of $\B{H}(K_v)$ are Zariski dense in $\B{H}$ (see \cite[Lemma 3.2]{PR}).
\end{proof}

We now identify the universal rigid representation of a profinite completion which is isomorphic to $U$. The point is that Proposition \ref{P:AdelicReps} leaves only finitely many possibilities for a Zariski dense representation, which forces rigidity.

\begin{lemma}\label{L:AdelicRigid}
Let $p$ be a prime and let $\Delta$ be a finitely generated group with an isomorphism of topological groups $\Phi\colon \widehat{\Delta} \to U$. Then every Zariski dense element of $\Hom_{\mathrm{cont}}(\widehat{\Delta},\B{G}(\overline{\Q_p}))$ is rigid.
\end{lemma}

\begin{proof}
Let $\psi \in \Hom_{\mathrm{cont}}(\widehat{\Delta},\B{G}(\overline{\Q_p}))$ be Zariski dense and let $\phi$ be the composition of $\psi$ with the canonical homomorphism $\Delta \to \widehat{\Delta}$, which is a bounded, Zariski dense representation with $\widehat{\phi} = \psi$ by Theorem \ref{T:BddCont} and Theorem \ref{T:RigidCorr}. Suppose that $\phi$ is not rigid. By Theorem \ref{T:LocalRigid} applied to $\Delta$, there is a sequence $\phi_j$ in $\Hom(\Delta,\B{G}(\overline{\Q_p}))$ which converges to $\phi$ in the classical topology such that no $\phi_j$ is conjugate to $\phi$. By Theorem \ref{T:BddOpen} and Lemma \ref{L:ZDOpen} (1), we can assume that every $\phi_j$ is bounded and Zariski dense. By Proposition \ref{P:AdelicReps} applied to $\widehat{\phi_j} \circ \Phi^{-1}$, each $\widehat{\phi_j}$ is of the form $\beta_j \circ \overline{\pr}_{\tau_j} \circ \Phi$. There are only finitely many embeddings of $K$ in $\overline{\Q_p}$, and any two isomorphisms from ${^\tau\overline{\B{H}}}$ to $\B{G}_{\overline{\Q_p}}$ differ by an element of $\Aut(\B{G}_{\overline{\Q_p}})$, which contains the group of inner automorphisms as a subgroup of finite index. Hence the $\phi_j$ lie in finitely many conjugacy classes and, after passing to a subsequence, we can assume that all of the $\phi_j$ lie in a single orbit $Y'$ of $\B{G}(\overline{\Q_p})$, which is different from the orbit $Y$ of $\phi$. Then $\phi$ is in the Zariski closure of $Y'$ but not in $Y'$. As the complement of an orbit in its Zariski closure is a union of orbits of strictly smaller dimension (see \cite[Proposition 1.8]{Bor}), we have $\dim Y < \dim Y'$, which contradicts Lemma \ref{L:ZDOpen} (2). Hence $\phi$ is rigid and so $\psi = \widehat{\phi}$ is rigid by Theorem \ref{T:RigidCorr}.
\end{proof}

\begin{prop}\label{P:AdelicUniv}
Let $p$ be a prime and let $\Delta$ be a finitely generated group with an isomorphism of topological groups $\Phi\colon \widehat{\Delta} \to U$. Then the universal rigid representation of $\widehat{\Delta}$ in $\B{G}$ at $p$ is given by the $\Q_p$--algebra $\prod_{v \mid p,~v \notin S} K_v$, the base changes of $\overline{\B{H}}$ to the fields $K_v$, and the homomorphism $(\overline{\pr}_v \circ \Phi)_{v \mid p,~v \notin S}$.
\end{prop}

\begin{proof}
By Proposition \ref{P:AdelicReps} and Lemma \ref{L:AdelicRigid}, the map $\tau \mapsto [\beta \circ \overline{\pr}_\tau \circ \Phi]$, where $\beta$ is any isomorphism from ${^\tau\overline{\B{H}}}$ to $\B{G}_{\overline{\Q_p}}$, is a bijection from the set of embeddings $\tau\colon K \to \overline{\Q_p}$ with $v_\tau \notin S$ to $\mathcal{R}_p(\widehat{\Delta},\B{G})$. This set of embeddings is $\Hom_{\Q_p}(\prod_{v \mid p,~v \notin S} K_v,\overline{\Q_p})$ and the map is $\tau \mapsto \tau_\ast (\overline{\pr}_v \circ \Phi)_v$. The image of $\overline{\pr}_v$ is Zariski dense in $\overline{\B{H}}$ for each $v$ since open subgroups of $\B{H}(K_v)$ are Zariski dense in $\B{H}$ (see \cite[Lemma 3.2]{PR}).
\end{proof}

\subsection{Subgroups of arithmetic groups}

We keep the notation of \S \ref{SS:AdelicReps}. For a number field $L$, a finite set $T$ of places of $L$ containing $V_L^\infty$, and an algebraic group $\B{H}'$ over $L$ with a fixed closed embedding in $\GL_N$ over $L$, we recall that a subgroup of $\B{H}'(L)$ is \textbf{$T$--arithmetic} if it is commensurable with $\B{H}'(\mathcal{O}_{L,T}) = \B{H}'(L) \cap \GL(N,\mathcal{O}_{L,T})$. We view $\B{H}'(L)$ as a subgroup of $\B{H}'(\A_{L,T})$ via the diagonal embedding. If $U'$ is a compact open subgroup of $\B{H}'(\A_{L,T})$, then $\B{H}'(L) \cap U'$ is a $T$--arithmetic subgroup. The following is the main result of this section.

\begin{thm}\label{T:Adelic}
Let $K$ be a number field, $\B{H}$ be a connected, simply connected, absolutely almost simple algebraic group over $K$, $S$ be a finite set of places of $K$ containing $V_K^\infty$, and $U$ be a compact open subgroup of $\B{H}(\A_{K,S})$. 

If $\Delta$ is a finitely generated group with profinite completion $\iota\colon \Delta \to \widehat{\Delta}$ and $\Phi\colon \widehat{\Delta} \to U$ is an isomorphism of profinite groups, then there exist
\begin{itemize}
\item[(a)]
a number field $L$, a finite set $T$ of places of $L$ containing $V_L^\infty$, a bijection $b\colon V_{K,S} \to V_{L,T}$, and isomorphisms of topological fields $\lambda_v\colon K_v \to L_{b(v)}$ for $v \in V_{K,S}$,
\item[(b)]
a connected, simply connected, absolutely almost simple algebraic group $\B{H}'$ over $L$ and, for each $v \in V_{K,S}$, an isomorphism $\Lambda_v$ of algebraic groups over $L_{b(v)}$ from the base change of $\B{H}$ along $\lambda_v \circ v\colon K \to L_{b(v)}$ to the base change of $\B{H}'$ to $L_{b(v)}$, and
\item[(c)]
a finite index subgroup $\Delta'$ of $\Delta$
\end{itemize}
with the following properties.
\begin{itemize}
\item[(1)]
The product $\Lambda_{\A}$ of the isomorphisms $\Lambda_v \circ \lambda_v\colon \B{H}(K_v) \to \B{H}'(L_{b(v)})$ is an isomorphism of topological groups from $\B{H}(\A_{K,S})$ to $\B{H}'(\A_{L,T})$.
\item[(2)]
We have $\Lambda_{\A}(\Phi(\iota(\delta))) \in \B{H}'(L)$ for all $\delta \in \Delta'$. Consequently, $\Lambda' = \B{H}'(L) \cap \Lambda_{\A}(U)$ is a $T$--arithmetic subgroup of $\B{H}'(L)$ and $g = \Lambda_{\A} \circ \Phi \circ \iota$ is a homomorphism from $\Delta'$ to $\Lambda'$ with kernel $\Delta' \cap \ker \iota$ such that the closure of $g(\Delta')$ in $\B{H}'(\A_{L,T})$ is an open subgroup of $\Lambda_{\A}(U)$.
\item[(3)]
If $S = V_K^\infty$, then $T = V_L^\infty$.
\item[(4)]
If $U$ has no non-trivial continuous homomorphisms to $\Z/e\Z$, where $e$ is the exponent of the center of $\B{H}(\overline{K})$, then $\Delta' = \Delta$.
\item[(5)]
If $\pi'\colon \B{H}' \to \overline{\B{H}}'$ is the quotient of $\B{H}'$ by its center, then there is a homomorphism $f\colon \Delta \to \overline{\B{H}}'(L)$ such that $(L,T,\overline{\B{H}}',f)$ is the universal bounded rigid representation of $\Delta$ in $\B{G}$ and $\pi' \circ g = f$ on $\Delta'$, where $\B{G}$ is the split, adjoint algebraic group over $\Q$ of the same type as $\B{H}$. In particular, $\Delta$ is $\B{G}$--Galois rigid.
\end{itemize}
\end{thm}

In particular, if $\Delta$ is residually finite, then $\Delta'$ is isomorphic to a subgroup of a $T$--arithmetic subgroup of $\B{H}'(L)$. We stress that $L$ need not be isomorphic to $K$ and that, even when it is, the group $\B{H}'$ need not be isomorphic to $\B{H}$. The pairs $(K,S)$ and $(L,T)$ are locally equivalent and the groups $\B{H}$ and $\B{H}'$ are isomorphic over the completions at corresponding places, but they can differ at the places in $S$ and $T$.

We break the proof of Theorem \ref{T:Adelic} into three lemmas. Throughout, $K$, $\B{H}$, $S$, $U$, $\Delta$, $\iota$, and $\Phi$ are as in Theorem \ref{T:Adelic}, and $(E,T,\B{G}_E,f)$ is the universal bounded rigid representation of $\Delta$ in $\B{G}$. For each prime $p$, Theorem \ref{T:UnivProf} (1) and Proposition \ref{P:AdelicUniv} give two descriptions of the universal rigid representation of $\widehat{\Delta}$ in $\B{G}$ at $p$. By Theorem \ref{T:UnivProf} (2), exactly as in the proof of Theorem \ref{main-thm-aut}, we obtain a bijection $b\colon V_{K,S} \to V_{E,T}$, isomorphisms of topological fields $\lambda_v\colon K_v \to E_{b(v)}$, and isomorphisms $\overline{\Lambda}_v$ of algebraic groups over $E_{b(v)}$ from the base change of $\overline{\B{H}}$ along $\lambda_v \circ v$ to the base change of $\B{G}_E$ to $E_{b(v)}$ such that
\begin{equation}\label{Eq:AdelicIntertwine}
\overline{\Lambda}_v \circ \lambda_v \circ \overline{\pr}_v \circ \Phi = \widehat{f}_{b(v)}
\end{equation}
for all $v \in V_{K,S}$.

\begin{lemma}\label{L:AdelicField}
The algebra $E$ is a field $L$ with $[L:\Q] = [K:\Q]$. If $S = V_K^\infty$, then $T = V_L^\infty$.
\end{lemma}

\begin{proof}
If $p$ is a prime such that no place of $K$ over $p$ is in $S$ and no place of $E$ over $p$ is in $T$, then the isomorphisms $\lambda_v$ for $v \mid p$ and the decomposition \eqref{Eq:LocalDecomp} give $K \otimes_\Q \Q_p \cong E \otimes_\Q \Q_p$. By Lemma \ref{L:EtaleField}, $E$ is a field $L$ and $[L:\Q] = [K:\Q]$. If $S = V_K^\infty$, then for every prime $p$ the algebra $K \otimes_\Q \Q_p$ is isomorphic to the product of the fields $L_w$ over the places $w$ of $L$ over $p$ which are not in $T$. Comparing dimensions over $\Q_p$ with the decomposition \eqref{Eq:LocalDecomp} for $L$, we see that no place of $L$ over $p$ is in $T$.
\end{proof}

From now on, we write $L$ for $E$. The group $\overline{\B{H}}' = \B{G}_E$ is a connected, adjoint, absolutely simple algebraic group over $L$. Let $\pi'\colon \B{H}' \to \overline{\B{H}}'$ be its simply connected cover, which is defined over $L$, let $\mathrm{Z}'$ be the kernel of $\pi'$, and let $\pi\colon \B{H} \to \overline{\B{H}}$ be the quotient map. As simply connected covers are unique, each $\overline{\Lambda}_v$ lifts uniquely to an isomorphism $\Lambda_v$ from the base change of $\B{H}$ along $\lambda_v \circ v$ to the base change of $\B{H}'$ to $L_{b(v)}$ with $\pi' \circ \Lambda_v = \overline{\Lambda}_v \circ \pi$. We define an injective homomorphism
\[ u\colon \widehat{\Delta} \longrightarrow \prod_{v \in V_{K,S}} \B{H}'(L_{b(v)}), \quad u(x)_{b(v)} = \Lambda_v(\lambda_v(\pr_v(\Phi(x)))). \]
By equation \eqref{Eq:AdelicIntertwine}, we have $\pi'(u(x)_w) = \widehat{f}_w(x)$ for all $x \in \widehat{\Delta}$ and $w \in V_{L,T}$. In particular, for $\delta \in \Delta$ and all $w \in V_{L,T}$,
\begin{equation}\label{Eq:Lift}
\pi'(u(\iota(\delta))_w) = f(\delta) \in \overline{\B{H}}'(L).
\end{equation}
Finally, let $e$ be the exponent of the center of $\B{H}(\overline{K})$. As $\B{H}$ and $\B{H}'$ become isomorphic over an algebraically closed field, $e$ is also the exponent of the finite abelian group $\mathrm{Z}'(\overline{L})$.

\begin{lemma}\label{L:CentralLift}
There is a finite index subgroup $\Delta'$ of $\Delta$ such that $u(\iota(\delta)) \in \B{H}'(L)$ for all $\delta \in \Delta'$, where $\B{H}'(L)$ is embedded diagonally in $\prod_{w \in V_{L,T}} \B{H}'(L_w)$. If $U$ has no non-trivial continuous homomorphisms to $\Z/e\Z$, then we can take $\Delta' = \Delta$.
\end{lemma}

\begin{proof}
Let $\mathcal{Z}$ be the product of the groups $\mathrm{Z}'(L_w)$ over $w \in V_{L,T}$ and view $\mathrm{Z}'(L)$ as a subgroup of $\mathcal{Z}$ via the diagonal embedding. The groups $H^1(L,\mathrm{Z}')$ and $\mathcal{Z}/\mathrm{Z}'(L)$ are abelian groups whose exponents divide $e$. As $\mathrm{Z}'$ is central in $\B{H}'$, the connecting map $\partial\colon \overline{\B{H}}'(L) \to H^1(L,\mathrm{Z}')$ in Galois cohomology is a homomorphism whose kernel is $\pi'(\B{H}'(L))$ (see \cite[Ch.~I, \S\S 5.5--5.7]{Ser-GC}). As $\Delta$ is finitely generated, the homomorphism $\partial \circ f$ has finite image and so its kernel $\Delta_1$ has finite index in $\Delta$. For each $\delta \in \Delta_1$, we choose $h(\delta) \in \B{H}'(L)$ with $\pi'(h(\delta)) = f(\delta)$. By equation \eqref{Eq:Lift}, the element $z(\delta) = h(\delta)^{-1}u(\iota(\delta))$ is in $\mathcal{Z}$, and the class of $z(\delta)$ in $\mathcal{Z}/\mathrm{Z}'(L)$ does not depend on the choice of $h(\delta)$. For $\delta,\delta' \in \Delta_1$, we can take $h(\delta\delta') = h(\delta)h(\delta')$ and, as $z(\delta)$ is central,
\[ z(\delta\delta') = h(\delta')^{-1}h(\delta)^{-1}u(\iota(\delta))u(\iota(\delta')) = h(\delta')^{-1}z(\delta)u(\iota(\delta')) = z(\delta)z(\delta'). \]
Hence $\delta \mapsto z(\delta)\mathrm{Z}'(L)$ is a homomorphism from $\Delta_1$ to $\mathcal{Z}/\mathrm{Z}'(L)$. It has finite image and we let $\Delta'$ be its kernel, which has finite index in $\Delta$. For $\delta \in \Delta'$, we have $u(\iota(\delta)) = h(\delta)z(\delta) \in \B{H}'(L)$. If $U$ has no non-trivial continuous homomorphisms to $\Z/e\Z$, then $\Delta$ has no non-trivial homomorphisms to a finite abelian group whose exponent divides $e$ by (P1) of \S \ref{SS:Profinite}, as such a group embeds in a product of copies of $\Z/e\Z$. In this case, both of the above homomorphisms are trivial and $\Delta' = \Delta$.
\end{proof}

\begin{lemma}\label{L:AdelicIso}
The product $\Lambda_{\A}$ of the isomorphisms $\Lambda_v \circ \lambda_v\colon \B{H}(K_v) \to \B{H}'(L_{b(v)})$ is an isomorphism of topological groups from $\B{H}(\A_{K,S})$ to $\B{H}'(\A_{L,T})$.
\end{lemma}

\begin{proof}
We fix closed embeddings of $\B{H}$ and $\B{H}'$ in $\GL_N$ over $K$ and $L$, and we let $\Delta'$ be as in Lemma \ref{L:CentralLift}. By (P3) of \S \ref{SS:Profinite}, the closure $U_1$ of $\Phi(\iota(\Delta'))$ in $U$ is an open subgroup of $U$. As $U_1$ is open and $U$ is compact, there is a finite subset $F$ of $V_{K,S}$ such that $\pr_v(U_1) = \pr_v(U) = \B{H}(\mathcal{O}_v)$ for all $v \notin F$. As $u(\iota(\Delta'))$ is a finitely generated subgroup of $\B{H}'(L)$, we can enlarge $F$ so that $u(\iota(\Delta')) \leq \B{H}'(\mathcal{O}_{b(v)})$ for all $v \notin F$. By continuity, we then have
\[ \Lambda_v(\lambda_v(\B{H}(\mathcal{O}_v))) = \Lambda_v(\lambda_v(\pr_v(U_1))) \leq \B{H}'(\mathcal{O}_{b(v)}) \]
for all $v \notin F$. For all but finitely many $v$, the groups $\B{H}(\mathcal{O}_v)$ and $\B{H}'(\mathcal{O}_{b(v)})$ are maximal compact subgroups of $\B{H}(K_v)$ and $\B{H}'(L_{b(v)})$ (see \cite[3.8.1 and 3.9.1]{Tits}). As $\Lambda_v \circ \lambda_v$ is an isomorphism of topological groups from $\B{H}(K_v)$ to $\B{H}'(L_{b(v)})$, it maps maximal compact subgroups to maximal compact subgroups and so $\Lambda_v(\lambda_v(\B{H}(\mathcal{O}_v))) = \B{H}'(\mathcal{O}_{b(v)})$ for all but finitely many $v$. Therefore, $\Lambda_{\A}$ maps the restricted product $\B{H}(\A_{K,S})$ isomorphically onto the restricted product $\B{H}'(\A_{L,T})$.
\end{proof}

\begin{proof}[Proof of Theorem \ref{T:Adelic}]
Lemma \ref{L:AdelicField} gives (a) and (3), the construction above gives (b), Lemma \ref{L:CentralLift} gives (c) and (4), and Lemma \ref{L:AdelicIso} gives (1). By construction, $u = \Lambda_{\A} \circ \Phi$, and $u(\iota(\delta)) \in \B{H}'(L)$ for all $\delta \in \Delta'$ by Lemma \ref{L:CentralLift}. By (1), $\Lambda_{\A}(U)$ is a compact open subgroup of $\B{H}'(\A_{L,T})$ and so the group $\Lambda'$ is $T$--arithmetic. The kernel of $g$ is $\Delta' \cap \ker \iota$ since $\Lambda_{\A} \circ \Phi$ is injective, and the closure of $g(\Delta')$ is the open subgroup $\Lambda_{\A}(U_1)$ of $\Lambda_{\A}(U)$, where $U_1$ is the closure of $\Phi(\iota(\Delta'))$. This proves (2). Finally, $\overline{\B{H}}' = \B{G}_E$ and $E = L$ by construction, and $\pi' \circ g = f$ on $\Delta'$ by equation \eqref{Eq:Lift}, which gives (5).
\end{proof}


\section{Profinite groups that are not profinite completions}\label{S:NonRealizable}

In this section we use Theorem \ref{T:Adelic} to show that certain compact open subgroups of adelic groups are not realizable. The mechanism is the following. If $\Gamma$ is a finitely generated group whose profinite completion is a compact open subgroup of $\B{H}(\A_{K,S})$, then Theorem \ref{T:Adelic} embeds a finite index subgroup of the image of $\Gamma$ in $\widehat{\Gamma}$ in a $T$--arithmetic group. On the other hand, the profinite completion of $\Gamma$ inherits strong restrictions from the $p$--adic analytic structure of $\B{H}(\A_{K,S})$, which the subgroups of certain arithmetic groups cannot satisfy.

\begin{lemma}\label{L:NoZp}
If $K$, $\B{H}$, $S$, and $U$ are as in Theorem \ref{T:Adelic} and $p$ is a prime, then every continuous homomorphism from $U$ to $\Z_p$ is trivial. Consequently, if $\Gamma$ is a finitely generated group with $\widehat{\Gamma} \cong U$, then no finite index subgroup of $\Gamma$ surjects $\Z$.
\end{lemma}

\begin{proof}
Let $\psi\colon U \to \Z_p$ be a continuous homomorphism and let $W = W_p \times W^p$ be the open normal subgroup of $U$ of \S \ref{SS:AdelicReps}. If $v \in V_{K,S}$ does not divide $p$, then $W_v$ has an open subgroup which is a pro--$\ell$ group for a prime $\ell \ne p$, on which $\psi$ is trivial. Hence $\psi(W_v)$ is a finite subgroup of $\Z_p$ and so is trivial. By continuity, $\psi$ is trivial on $W^p$. The restriction of $\psi$ to $W_p$ is a continuous homomorphism of Lie groups over $\Q_p$, hence is analytic, and its differential is a homomorphism of Lie algebras from $\Fr{l}$ to the abelian Lie algebra $\Q_p$. As $\Fr{l}$ is a semisimple Lie algebra over $\Q_p$, it is perfect and so the differential of $\psi$ is zero. Thus $\psi$ is trivial on an open subgroup of $W_p$ and $\psi(W_p)$ is a finite subgroup of $\Z_p$, hence trivial. Therefore $\psi(U)$ is a finite subgroup of $\Z_p$ and $\psi$ is trivial.

For the last assertion, every open subgroup of $U$ is a compact open subgroup of $\B{H}(\A_{K,S})$. If a finite index subgroup of $\Gamma$ surjected $\Z$, then by (P5) of \S \ref{SS:Profinite} an open subgroup of $U$ would admit a continuous surjection onto $\Z_p$, contradicting what we have just proven.
\end{proof}

We now turn to the forms of $\SL_2$. Let $K$ be a number field and let $B$ be a quaternion algebra over $K$. We let $\SL_1(B)$ denote the algebraic group over $K$ of elements of reduced norm one in $B$, which is a connected, simply connected, absolutely almost simple algebraic group over $K$. Every $K$--form of $\SL_2$ is of this type and $\SL_1(B) \cong \SL_2$ when $B$ is the algebra of $2 \times 2$ matrices over $K$. For a place $v$ of $K$, the group $\SL_1(B)(K_v)$ is compact if and only if $B$ is ramified at $v$. We refer the reader to \cite{MR} for the basic theory of quaternion algebras over number fields.

The proof of Theorem \ref{T:SL2} has two ingredients. The first is a parity argument which shows that the group $\B{H}'$ produced by Theorem \ref{T:Adelic} has at most one non-compact archimedean factor. The second is the fact that discrete subgroups of $\SL(2,\C)$ have finite index subgroups which surject $\Z$.

\begin{lemma}\label{L:Parity}
Let $K$ and $B$ be as in Theorem \ref{T:SL2}, let $L$ be a number field such that $(K,V_K^\infty)$ and $(L,V_L^\infty)$ are locally equivalent via a bijection $b$, and let $B'$ be a quaternion algebra over $L$ such that $B$ is ramified at $v$ if and only if $B'$ is ramified at $b(v)$ for every finite place $v$ of $K$. Then $\SL_1(B')(L \otimes_\Q \R)$ is the product of a compact group with at most one factor $G_\infty$ which is $\SL(2,\R)$ or $\SL(2,\C)$. It is compact only in case (a).
\end{lemma}

\begin{proof}
Let $r_1$ and $r_2$ be the numbers of real and complex places of $K$. As $(K,V_K^\infty)$ and $(L,V_L^\infty)$ are locally equivalent, the fields $K$ and $L$ are arithmetically equivalent and so $L$ also has $r_1$ real places and $r_2$ complex places (see \cite{Per}). As $b$ is a bijection from the finite places of $K$ to the finite places of $L$, the algebras $B$ and $B'$ are ramified at the same number of finite places. The number of places at which a quaternion algebra over a number field is ramified is even (see \cite[Theorem 7.3.6]{MR}) and quaternion algebras are not ramified at complex places. Hence the number $\nu'$ of real places of $L$ at which $B'$ is ramified has the same parity as the number $\nu$ of real places of $K$ at which $B$ is ramified. In case (a), we have $r_1 = 1$ and $r_2 = 0$. In case (b), we have $r_1 = 0$ and $r_2 = 1$. In case (c), we have $r_1 = 2$, $r_2 = 0$, and $\nu = 1$, and so $\nu' = 1$. In case (d), we have $r_1 = r_2 = 1$ and $\nu = 1$, and so $\nu' = 1$. In all cases, the group
\[ \SL_1(B')(L \otimes_\Q \R) \cong \SL(2,\R)^{r_1 - \nu'} \times \SU(2)^{\nu'} \times \SL(2,\C)^{r_2} \]
has at most one factor which is not compact, and it has none only when $r_1 = \nu' = 1$ and $r_2 = 0$, which can only happen in case (a).
\end{proof}

\begin{lemma}\label{L:VirtualB1}
If $\Gamma_\infty$ is a finitely generated, discrete subgroup of $\SL(2,\C)$ which is Zariski dense in $\SL_2$, then $\Gamma_\infty$ has a finite index subgroup which surjects $\Z$.
\end{lemma}

\begin{proof}
By Selberg's lemma, the image of $\Gamma_\infty$ in $\PSL(2,\C)$ has a torsion-free subgroup of finite index, and we let $M$ be the quotient of hyperbolic $3$--space by this subgroup. Then $M$ is an orientable hyperbolic $3$--manifold whose fundamental group is finitely generated, is not virtually solvable, and is the quotient of a finite index subgroup $\Gamma''$ of $\Gamma_\infty$ by a finite central subgroup. If $M$ is closed, then $M$ has a finite cover which fibers over the circle by work of Agol \cite{Ag}, and so $M$ has a finite cover with positive first Betti number. If $M$ is not closed, then by \cite{Scott} there is a compact submanifold $C$ of $M$ such that the inclusion of $C$ in $M$ induces an isomorphism of fundamental groups. As $M$ is not compact, the boundary $\partial C$ is not empty and, as $M$ is irreducible, we can assume that no component of $\partial C$ is a sphere. By the ``half lives, half dies'' principle, the image of $H_1(\partial C,\Q)$ in $H_1(C,\Q)$ has half the dimension of $H_1(\partial C,\Q)$ and so is non-zero (see \cite[Lemma 6.6]{McSpit1} for this argument, and \cite[Proposition 7.6]{BMRS1}). In all cases, a finite index subgroup of $\pi_1(M)$, and hence of $\Gamma''$, surjects $\Z$.
\end{proof}

\begin{proof}[Proof of Theorem \ref{T:SL2}]
Let $\B{H} = \SL_1(B)$ and let $U$ be a compact open subgroup of $\B{H}(\A_K^f)$. Proceeding by contradiction, we assume that there is a finitely generated group $\Gamma$ with $\widehat{\Gamma} \cong U$. By (P4) of \S \ref{SS:Profinite}, we can assume that $\Gamma$ is residually finite. We apply Theorem \ref{T:Adelic} with $S = V_K^\infty$ and obtain a number field $L$, a bijection $b$ from the finite places of $K$ to the finite places of $L$, an algebraic group $\B{H}'$ over $L$, a finite index subgroup $\Gamma'$ of $\Gamma$, and an injective homomorphism $g$ from $\Gamma'$ to an arithmetic subgroup $\Lambda'$ of $\B{H}'(L)$. Here $T = V_L^\infty$ by Theorem \ref{T:Adelic} (3). The group $\B{H}'$ is a simply connected form of $\SL_2$ over $L$ and so $\B{H}' = \SL_1(B')$ for a quaternion algebra $B'$ over $L$. For each finite place $v$ of $K$, the groups $\B{H}(K_v)$ and $\B{H}'(L_{b(v)})$ are isomorphic as topological groups and so $B$ is ramified at $v$ if and only if $B'$ is ramified at $b(v)$. Hence Lemma \ref{L:Parity} applies to $L$ and $B'$. If $\B{H}'(L \otimes_\Q \R)$ is compact, then the arithmetic subgroup $\Lambda'$, being discrete in this group, is finite. Hence $\Gamma'$ and $\Gamma$ are finite, which is impossible since $U$ is infinite. Otherwise, $\B{H}'(L \otimes_\Q \R)$ is the product of a compact group with a group $G_\infty$ which is $\SL(2,\R)$ or $\SL(2,\C)$. As $\Lambda'$ is discrete in $\B{H}'(L \otimes_\Q \R)$, the projection of $\Lambda'$ to $G_\infty$ has finite kernel and discrete image. Let $\Gamma_\infty$ be the image of $g(\Gamma')$ under this projection, which is a finitely generated, discrete subgroup of $\SL(2,\C)$. By Theorem \ref{T:Adelic} (2), the closure of $g(\Gamma')$ in $\B{H}'(\A_L^f)$ is open and so $g(\Gamma')$ is Zariski dense in $\B{H}'$. Hence $\Gamma_\infty$ is Zariski dense in $\SL_2$. By Lemma \ref{L:VirtualB1}, a finite index subgroup of $\Gamma_\infty$ surjects $\Z$. As $\Gamma_\infty$ is the quotient of $g(\Gamma') \cong \Gamma'$ by a finite normal subgroup, a finite index subgroup of $\Gamma$ surjects $\Z$. This contradicts Lemma \ref{L:NoZp}.
\end{proof}

We note that the manifold $M$ in the proof of Lemma \ref{L:VirtualB1} can be closed, when the lemma is applied in the proof of Theorem \ref{T:SL2}, only in cases (b) and (d), and only when $B'$ is a division algebra and $g(\Gamma')$ has finite index in $\Lambda'$. In these two cases, $B'$ is a division algebra if and only if $B$ is. This is the only situation in which \cite{Ag} is needed. For $B$ the algebra of $2 \times 2$ matrices over $K$, Theorem \ref{T:SL2} shows that $\SL(2,\widehat{\Z})$ and $\SL(2,\widehat{\mathcal{O}_K})$, for $K$ imaginary quadratic, are not realizable. When $\B{H}(K \otimes_\Q \R)$ is not compact, the strong approximation theorem shows that the compact open subgroups of $\B{H}(\A_K^f)$ are precisely the closures of the arithmetic subgroups of $\B{H}(K)$ that are congruence subgroups, and that the closure of every arithmetic subgroup of $\B{H}(K)$ is a compact open subgroup. This gives the last assertion of Theorem \ref{T:SL2}. Finally, the hypotheses (a)--(d) are precisely the conditions on the numbers of real and complex places of $K$ and on the parity of $\nu$ under which the argument of Lemma \ref{L:Parity} shows that $\B{H}'(L \otimes_\Q \R)$ has at most one factor which is not compact.

\section{Profinite completions of higher rank arithmetic groups} \label{high-rank-sect}

Let $K$ be a number field, let $\B{H}$ be a connected, simply connected, absolutely almost simple algebraic group over $K$, and let $S$ be a finite set of places of $K$, containing all the archimedean places, but containing no finite places $v$ where $\B{H}(K_v)$ is compact. We assume that $\prod_{v \in S} \B{H}(K_v)$ is not compact. As in \S \ref{S:Adelic}, we let $\overline{\B{H}}$ be the adjoint group of $\B{H}$, we let $\B{G}$ be the split, adjoint algebraic group over $\Q$ of the same type as $\B{H}$, and we let $e$ be the exponent of the center of $\B{H}(\overline{K})$. Let $\Gamma$ be a subgroup of $\B{H}(K)$ which is commensurable with $\B{H}(\mathcal{O}_{K,S})$. Such a group $\Gamma$ is called an \textbf{$S$--arithmetic group}. We recall that $S$--arithmetic groups are finitely generated (see \cite[Theorem 5.11]{PR}). The closure $\overline{\Gamma}$ of $\Gamma$ in $\B{H}(\A_{K,S})$ is compact, so it is profinite, and it is called the \textbf{congruence completion} of $\Gamma$. By the strong approximation theorem (see \cite[Theorem 7.12]{PR}), the group $\B{H}(K)$ is dense in $\B{H}(\A_{K,S})$ and so $\overline{\Gamma}$ is a compact open subgroup of $\B{H}(\A_{K,S})$. In particular, $\Gamma$ is Zariski dense in $\B{H}$, since open subgroups of $\B{H}(K_v)$ are Zariski dense in $\B{H}$ (see \cite[Lemma 3.2]{PR}). The kernel of the induced map $\widehat{\Gamma} \to \overline{\Gamma}$ is called the \textbf{congruence kernel}. When the congruence kernel is trivial, we will say that $\Gamma$ has the \textbf{congruence subgroup property}, which we abbreviate as CSP. We refer the reader to \cite{PR2,Rag2} for a discussion of when CSP is known to hold. We use the same terminology for the $T$--arithmetic subgroups of the groups $\B{H}'(L)$ produced by Theorem \ref{T:Adelic}, with $L$, $\B{H}'$, and $T$ in place of $K$, $\B{H}$, and $S$. The \textbf{$S$--rank} of $\B{H}$ is the sum of the $K_v$--ranks of $\B{H}$ over $v \in S$.

\subsection{The universal rigid representation of a higher rank arithmetic group}

When the $S$--rank of $\B{H}$ is at least $2$, the Margulis superrigidity theorem determines the universal rigid representation of $\Gamma$ in $\B{G}$. We let $\overline{i}\colon \Gamma \to \overline{\B{H}}(K)$ denote the composition of the inclusion of $\Gamma$ in $\B{H}(K)$ with the quotient map.

\begin{prop} \label{high-rank-aut}
If the $S$--rank of $\B{H}$ is at least $2$, then the universal bounded rigid representation of $\Gamma$ in $\B{G}$ is $(K,S,\overline{\B{H}},\overline{i})$. In particular, $\Gamma$ is $\B{G}$--Galois rigid.
\end{prop}

\begin{proof}
Let $\phi\colon \Gamma \to \B{G}(\overline{\Q})$ be a homomorphism with Zariski dense image. By superrigidity \cite[p.~259,~Theorem~(C)]{Mar}, there is a unique embedding $\sigma\colon K \to \overline{\Q}$ and a unique epimorphism $\eta\colon {^\sigma\B{H}} \to \B{G}_{\overline{\Q}}$ of algebraic groups over $\overline{\Q}$ such that $\phi(\gamma) = \eta(\sigma(\gamma))$ for all $\gamma \in \Gamma$. Here we have used that the center of $\B{G}$ is trivial. As ${^\sigma\B{H}}$ and $\B{G}_{\overline{\Q}}$ are connected groups of the same dimension and $\B{G}$ is adjoint, the kernel of $\eta$ is the center of ${^\sigma\B{H}}$ and so $\eta$ is the composition of the quotient map with an isomorphism from ${^\sigma\overline{\B{H}}}$ to $\B{G}_{\overline{\Q}}$. Hence the equivalence class of $\phi$ is $\sigma_\ast\overline{i}$ and $\sigma$ is uniquely determined by this class. In particular, there are only finitely many equivalence classes of Zariski dense representations in $X_\B{G}(\overline{\Q})$. As the Lie algebra of $\B{G}$ is absolutely simple, every Zariski dense representation in $X_\B{G}(\overline{\Q})$ is rigid by Lemma \ref{L:ZDOpen} (3). As $\Gamma$ is Zariski dense in $\B{H}$, we have shown that $\sigma \mapsto \sigma_\ast\overline{i}$ is a bijection from $\Hom_\Q(K,\overline{\Q})$ to $\mathcal{R}_{\overline{\Q}}(\Gamma,\B{G})$ and so $(K,\overline{\B{H}},\overline{i})$ is the universal rigid representation of $\Gamma$ in $\B{G}$.

The only thing more we must show is that the image of $\Gamma$ in $\overline{\B{H}}(K_v)$ for a finite place $v$ is bounded exactly when $v$ is not in $S$. When $v \notin S$, the group $\B{H}(\mathcal{O}_{K,S})$ has compact closure in $\B{H}(K_v)$. Conversely, let $v \in S$ be a finite place. The group $\B{H}(\mathcal{O}_{K,S})$ is a lattice in $\prod_{w \in S} \B{H}(K_w)$ (see \cite[Theorem 5.7]{PR}). If its projection to $\B{H}(K_v)$ were bounded, then $\B{H}(K_v)$, which we have assumed is not compact, would admit a finite invariant measure on a quotient by a compact subgroup, which is impossible. Since $\Gamma$ is commensurable with $\B{H}(\mathcal{O}_{K,S})$ and the quotient map $\B{H}(K_v) \to \overline{\B{H}}(K_v)$ is proper, the same conclusions hold for $\overline{i}(\Gamma)$.
\end{proof}

Combining Proposition \ref{high-rank-aut} with Theorem \ref{main-thm-aut}, we obtain the following result, which does not require CSP.

\begin{thm}\label{T:HighRankZD}
If the $S$--rank of $\B{H}$ is at least $2$ and $\Delta$ is a finitely generated group with $\widehat{\Delta} \cong \widehat{\Gamma}$, then $\Delta$ is $\B{G}$--Galois rigid. Moreover, if $(L,T,\overline{\B{H}}',f')$ is the universal bounded rigid representation of $\Delta$ in $\B{G}$, then $(K,S)$ and $(L,T)$ are locally equivalent, the groups $\overline{\B{H}}$ and $\overline{\B{H}}'$ are isomorphic over the completions at corresponding places, and $f'(\Delta)$ is a Zariski dense subgroup of a $T$--arithmetic subgroup of $\overline{\B{H}}'(L)$.
\end{thm}

\begin{proof}
By Proposition \ref{high-rank-aut} and Corollary \ref{C:Invariants} (2), the group $\Delta$ is $\B{G}$--Galois rigid. The assertions on local equivalence are Theorem \ref{main-thm-aut}. As $f'(\Delta)$ is a finitely generated subgroup of $\overline{\B{H}}'(L)$ which is bounded in $\overline{\B{H}}'(L_w)$ for all $w \in V_{L,T}$, the argument in the proof of Corollary \ref{C:Invariants} (3) shows that $f'(\Delta)$ stabilizes an $\mathcal{O}_{L,T}$--lattice. Hence $f'(\Delta)$ is contained in a $T$--arithmetic subgroup of $\overline{\B{H}}'(L)$.
\end{proof}

The lattices in the rank one groups $\Sp(n,1)$ for $n \geq 2$ and $\mathrm{F}_{4(-20)}$ are arithmetic and superrigid by the work of Corlette \cite{Cor} and Gromov--Schoen \cite{GS}. Via the arguments of \cite[Ch.~VIII]{Mar}, these results imply that the conclusion of the superrigidity theorem used in the proof of Proposition \ref{high-rank-aut} also holds when $S = V_K^\infty$ and $\prod_{v \in S} \B{H}(K_v)$ is the product of a compact group with a group which is locally isomorphic to one of these rank one groups. Consequently, Proposition \ref{high-rank-aut} and Theorem \ref{T:HighRankZD} hold in this case as well.

\subsection{Arithmetic groups with the congruence subgroup property}

When $\Gamma$ has CSP, its profinite completion is a compact open subgroup of $\B{H}(\A_{K,S})$ and Theorem \ref{T:Adelic} applies. This gives a sharper result than Theorem \ref{T:HighRankZD} and does not use superrigidity. Let $\Delta$ be a finitely generated, residually finite group with a fixed isomorphism $\widehat{\Delta} \cong \widehat{\Gamma}$.

\begin{thm} \label{high-rank-thm}
Suppose that $\Gamma$ has CSP, so that the fixed isomorphism is an isomorphism $\Phi\colon \widehat{\Delta} \to \overline{\Gamma}$ and $U = \overline{\Gamma}$ is a compact open subgroup of $\B{H}(\A_{K,S})$. Let the number field $L$, the set $T$ of places of $L$, the algebraic group $\B{H}'$ over $L$, the isomorphism $\Lambda_{\A}\colon \B{H}(\A_{K,S}) \to \B{H}'(\A_{L,T})$, the $T$--arithmetic subgroup $\Lambda' = \B{H}'(L) \cap \Lambda_{\A}(U)$ of $\B{H}'(L)$, the finite index subgroup $\Delta'$ of $\Delta$, and the homomorphism $g\colon \Delta' \to \Lambda'$ be as in Theorem \ref{T:Adelic} for $U$ and $\Phi$. Then the following hold.
\begin{itemize}
\item[(1)]
The homomorphism $g$ is injective, the pairs $(K,S)$ and $(L,T)$ are locally equivalent, the groups $\B{H}$ and $\B{H}'$ are isomorphic over the completions at corresponding places, and the group $\prod_{w \in T} \B{H}'(L_w)$ is not compact.
\item[(2)]
If $\Gamma$ has no non-trivial homomorphisms to $\Z/e\Z$, then $\Delta' = \Delta$.
\item[(3)]
If $\Delta' = \Delta$ and $\Lambda'$ has CSP, then $g$ induces an isomorphism $\widehat{\Delta} \to \widehat{\Lambda'}$. In particular, $\widehat{\Gamma} \cong \widehat{\Lambda'}$ and $(\Lambda',g(\Delta))$ is a Grothendieck pair, which is proper unless $g(\Delta) = \Lambda'$.
\end{itemize}
\end{thm}

\begin{proof}
The homomorphism $g$ is injective since $\Delta$ is residually finite, and the assertions on $(K,S)$, $(L,T)$, $\B{H}$, and $\B{H}'$ are part of Theorem \ref{T:Adelic}. The group $\Gamma$ is infinite, since it is a lattice in the non-compact group $\prod_{v \in S} \B{H}(K_v)$ (see \cite[Theorem 5.7]{PR}), and so $\Delta$ and $\Delta'$ are infinite. As $\Lambda'$ is a discrete subgroup of $\prod_{w \in T} \B{H}'(L_w)$ which contains the infinite group $g(\Delta')$, the group $\prod_{w \in T} \B{H}'(L_w)$ is not compact. This gives (1). For (2), the continuous homomorphisms from $U \cong \widehat{\Gamma}$ to $\Z/e\Z$ correspond to the homomorphisms from $\Gamma$ to $\Z/e\Z$ and so (2) follows from Theorem \ref{T:Adelic} (4).

For (3), as $\prod_{w \in T} \B{H}'(L_w)$ is not compact, the group $\B{H}'(L)$ is dense in $\B{H}'(\A_{L,T})$ by the strong approximation theorem. Hence $\Lambda'$ is dense in the open subgroup $\Lambda_{\A}(U)$, which is to say that the congruence completion of $\Lambda'$ is $\Lambda_{\A}(U)$. As $\Lambda'$ has CSP, the natural map $\widehat{\Lambda'} \to \Lambda_{\A}(U)$ is an isomorphism. Under this identification, the map $\widehat{g}\colon \widehat{\Delta} \to \widehat{\Lambda'}$ induced by $g$ and the isomorphism $\Lambda_{\A} \circ \Phi$ are continuous and agree on the image of $\Delta$ in $\widehat{\Delta}$, so they are equal. Thus $\widehat{g}$ is an isomorphism and $\widehat{\Lambda'} \cong \widehat{\Delta} \cong \widehat{\Gamma}$. As $g$ is injective, this says that $(\Lambda',g(\Delta))$ is a Grothendieck pair.
\end{proof}

We now specialize to $\B{H} = \SL_n$ and $S = V_K^\infty$. Let $n \geq 2$. The group
\[ \SL(n,\widehat{\mathcal{O}_K}) = \prod_{v \in V_K^f} \SL(n,\mathcal{O}_v) \]
is a compact open subgroup of $\SL(n,\A_K^f)$ and, by the strong approximation theorem, it is the congruence completion of $\SL(n,\mathcal{O}_K)$. We recall the solution of the congruence subgroup problem for $\SL(n,\mathcal{O}_K)$ by Bass--Milnor--Serre \cite{BMS} for $n \geq 3$ and by Serre \cite{Ser-SL2} for $n = 2$. Suppose that $n \geq 3$, or that $n = 2$ and $K$ has at least two infinite places. If $K$ has a real place, then $\SL(n,\mathcal{O}_K)$ has CSP. If $K$ is totally imaginary, then the congruence kernel of $\SL(n,\mathcal{O}_K)$ is a central subgroup of $\widehat{\SL(n,\mathcal{O}_K)}$ which is isomorphic to the group $\mu(K)$ of roots of unity in $K$.

For an $\mathcal{O}_K$--lattice $M$ in $K^n$, we let $\SL(M)$ denote the subgroup of $\SL(n,K)$ of elements $\gamma$ with $\gamma M = M$. We have $\SL(\mathcal{O}_K^n) = \SL(n,\mathcal{O}_K)$ and $\SL(hM) = h\SL(M)h^{-1}$ for $h \in \GL(n,K)$. The group $\SL(M)$ is commensurable with $\SL(n,\mathcal{O}_K)$. If $\SL(n,\mathcal{O}_K)$ has CSP, then every finite index subgroup of $\SL(n,\mathcal{O}_K)$ contains a principal congruence subgroup, by which we mean the kernel of the reduction homomorphism $\SL(n,\mathcal{O}_K) \to \SL(n,\mathcal{O}_K/\Fr{a})$ for a non-zero ideal $\Fr{a}$ of $\mathcal{O}_K$. Hence every finite index subgroup of $\SL(M)$ contains a principal congruence subgroup of $\SL(n,\mathcal{O}_K)$, which is open in the topology on $\SL(M)$ induced by $\SL(n,\A_K^f)$, and so $\SL(M)$ has CSP as well.

\begin{lemma}\label{L:SLnAbelian}
Let $K$ be a number field and let $n \geq 2$. If $n \geq 3$, or if $n = 2$ and no prime ideal of $\mathcal{O}_K$ has norm $2$, then every continuous homomorphism from $\SL(n,\widehat{\mathcal{O}_K})$ to $\Z/n\Z$ is trivial.
\end{lemma}

\begin{proof}
For every finite place $v$ of $K$, the group $\SL(n,\mathcal{O}_v)$ is generated by elementary matrices since $\mathcal{O}_v$ is a local ring. If $n \geq 3$, then each elementary matrix is a commutator of elementary matrices and so $\SL(n,\mathcal{O}_v)$ is perfect. If $n = 2$, then $\SL(2,\mathcal{O}_v)$ is perfect when the residue field of $v$ has more than $3$ elements, since then there is a unit $a \in \mathcal{O}_v$ such that $a^2 - 1$ is a unit and every elementary matrix is the commutator of an elementary matrix with the diagonal matrix with entries $a,a^{-1}$. When the residue field of $v$ has $3$ elements, the kernel of the reduction map $\SL(2,\mathcal{O}_v) \to \SL(2,\F_3)$ is a pro--$3$ group and the abelianization of $\SL(2,\F_3)$ has order $3$, and so $\SL(2,\mathcal{O}_v)$ has no non-trivial continuous homomorphisms to $\Z/2\Z$. Hence, under either hypothesis, a continuous homomorphism from $\SL(n,\widehat{\mathcal{O}_K}) = \prod_v \SL(n,\mathcal{O}_v)$ to $\Z/n\Z$ is trivial on each factor. As the subgroup generated by the factors is dense, the homomorphism is trivial.
\end{proof}

\begin{lemma}\label{L:FormsSLn}
Let $K$ be a number field, let $n \geq 2$, and let $\Delta$ be a finitely generated, residually finite group with an isomorphism $\Phi\colon \widehat{\Delta} \to \SL(n,\widehat{\mathcal{O}_K})$. Let $L$, $T$, $b$, $\B{H}'$, $\Lambda_{\A}$, $\Lambda'$, $\Delta'$, and $g$ be as in Theorem \ref{T:Adelic} for $K = K$, $\B{H} = \SL_n$, $S = V_K^\infty$, $U = \SL(n,\widehat{\mathcal{O}_K})$, and $\Phi$.
\begin{itemize}
\item[(1)]
The set $T$ is $V_L^\infty$, the group $\B{H}'$ is split over $L_w$ for every finite place $w$ of $L$, and the group $\B{H}'(L \otimes_\Q \R)$ is not compact. If $n \geq 3$, or if $n = 2$ and no prime ideal of $\mathcal{O}_K$ has norm $2$, then $\Delta' = \Delta$.
\item[(2)]
Suppose that $L \cong K$ and that either $n$ is odd, or $K$ has at most one real place, or $n = 2$ and $K$ is a real quadratic field. Then $\B{H}' \cong \SL_n$ over $L$ and, after identifying $L$ with $K$ and $\B{H}'$ with $\SL_n$, we have $\Lambda' = \SL(M)$ for an $\mathcal{O}_K$--lattice $M$ in $K^n$.
\item[(3)]
If, in addition to the hypotheses of (2), the class number of $K$ is relatively prime to $n$, then $\Lambda'$ is conjugate to $\SL(n,\mathcal{O}_K)$ by an element of $\GL(n,K)$.
\end{itemize}
\end{lemma}

\begin{proof}
For (1), we have $T = V_L^\infty$ by Theorem \ref{T:Adelic} (3). As $b$ is a bijection from the finite places of $K$ to the finite places of $L$ and $\B{H}'$ is isomorphic to $\SL_n$ over $L_{b(v)}$ for every finite place $v$ of $K$, the group $\B{H}'$ is split over $L_w$ for every finite place $w$ of $L$. The arithmetic subgroup $\Lambda'$ of $\B{H}'(L)$ is a discrete subgroup of $\B{H}'(L \otimes_\Q \R)$. As $\Delta$ is infinite and $g$ is injective, $\Lambda'$ contains the infinite group $g(\Delta')$ and so $\B{H}'(L \otimes_\Q \R)$ is not compact. The center of $\SL_n$ has exponent $n$ and so the last assertion follows from Lemma \ref{L:SLnAbelian} and Theorem \ref{T:Adelic} (4).

For (2), we identify $L$ with $K$. The $K$--forms of $\SL_n$ are the groups $\SL(m,D)$, where $D$ is a central division algebra over $K$ of degree $d$ with $n = md$, and, when $n \geq 3$, the special unitary groups of Hermitian forms over division algebras with an involution of the second kind whose center is a quadratic extension $F$ of $K$ (see \cite[pp.~87--88]{PR}). In the second case, the group is not an inner form of $\SL_n$ over $K_w$, and so is not split over $K_w$, for each of the infinitely many finite places $w$ of $K$ that do not split in $F$. Hence $\B{H}' = \SL(m,D)$, and $D$ splits over $K_w$ for all finite places $w$ since $\B{H}'$ does. The local invariants of $D$ at the real places are in $\set{0,1/2}$, they vanish at the complex places, and the sum of all of the local invariants is zero (see \cite[\S 1.5]{PR}). Hence $d \leq 2$ and $D$ is ramified at an even number of real places. If $n$ is odd or if $K$ has at most one real place, we conclude that $D = K$ and $\B{H}' \cong \SL_n$. Suppose finally that $n = 2$, that $K$ is a real quadratic field, and that $D \ne K$. Then $D$ is a quaternion algebra over $K$ which is ramified at both of the real places of $K$ and so $\B{H}'(K \otimes_\Q \R) \cong \SU(2) \times \SU(2)$ is compact, which contradicts (1). Hence $D = K$ and $\B{H}' \cong \SL_n$ in this case as well.

Under these identifications, the isomorphism $\Lambda_{\A}$ of Theorem \ref{T:Adelic} (1) is the product of isomorphisms from $\SL(n,K_v)$ to $\SL(n,K_{b(v)})$ for $v \in V_K^f$, each of which is the composition of the map induced by the isomorphism of fields $\lambda_v\colon K_v \to K_{b(v)}$ with an automorphism of the algebraic group $\SL_n$ over $K_{b(v)}$. The former maps $\SL(n,\mathcal{O}_v)$ onto $\SL(n,\mathcal{O}_{b(v)})$. The latter is the composition of conjugation by an element $h_{b(v)} \in \GL(n,K_{b(v)})$ with either the identity or the inverse transpose, which preserves $\SL(n,\mathcal{O}_{b(v)})$. As $U = \prod_v \SL(n,\mathcal{O}_v)$, we see that
\[ \Lambda_{\A}(U) = \prod_{w \in V_K^f} h_w\SL(n,\mathcal{O}_w)h_w^{-1}, \]
which is the stabilizer in $\SL(n,\A_K^f)$ of the family of lattices $M_w = h_w\mathcal{O}_w^n$. As $\Lambda_{\A}(U)$ is a compact open subgroup of $\SL(n,\A_K^f)$, we have $h_w\SL(n,\mathcal{O}_w)h_w^{-1} = \SL(n,\mathcal{O}_w)$ for all but finitely many $w$, and for these $w$ we can take $h_w$ to be the identity. Hence there is an $\mathcal{O}_K$--lattice $M$ in $K^n$ whose closure in $K_w^n$ is $M_w$ for all $w$, and $\Lambda' = \SL(n,K) \cap \Lambda_{\A}(U) = \SL(M)$.

For (3), by Steinitz's theorem (see \cite[\S 1]{Mil}), $M$ is isomorphic to $\mathcal{O}_K^{n-1} \oplus \Fr{a}$ for an ideal $\Fr{a}$ of $\mathcal{O}_K$ and, for any ideal $\Fr{b}$, the direct sum $\Fr{b}^{\oplus n}$ of $n$ copies of $\Fr{b}$ is isomorphic to $\mathcal{O}_K^{n-1} \oplus \Fr{b}^n$. As the class number of $K$ is relatively prime to $n$, there is an ideal $\Fr{b}$ such that $\Fr{b}^n$ is in the ideal class of $\Fr{a}$. Hence there exists $h \in \GL(n,K)$ with $M = h(\Fr{b}^{\oplus n})$, where we view $\Fr{b}^{\oplus n}$ as a lattice in $K^n$. A matrix in $\GL(n,K)$ preserves $\Fr{b}^{\oplus n}$ if and only if it and its inverse have entries in $\mathcal{O}_K$, and so $\SL(\Fr{b}^{\oplus n}) = \SL(n,\mathcal{O}_K)$. Therefore, $\Lambda' = h\SL(n,\mathcal{O}_K)h^{-1}$.
\end{proof}

\begin{proof}[Proof of Theorem \ref{T:HighRankIntro}]
Part (1) is Theorem \ref{T:HighRankZD}. Part (2) is Theorem \ref{high-rank-thm}, with $\Lambda = \Lambda'$, where we note two things. First, by Theorem \ref{T:Adelic} (5), the number field $L$, the set of places $T$, and the adjoint group $\overline{\B{H}}'$ of $\B{H}'$ are those of the universal bounded rigid representation $(L,T,\overline{\B{H}}',f)$ of $\Delta$ in $\B{G}$, and the argument in the proof of Theorem \ref{T:HighRankZD} shows that $f$ maps $\Delta$ into a $T$--arithmetic subgroup of $\overline{\B{H}}'(L)$. Second, as the center of $\B{H}(\overline{K})$ is a finite abelian group of exponent $e$, the group $\Gamma$ has no non-trivial homomorphisms to the center of $\B{H}(\overline{K})$ if and only if it has no non-trivial homomorphisms to $\Z/e\Z$.
\end{proof}

\begin{proof}[Proof of Theorem \ref{T:Groth}]
Let $\Gamma = \SL(n,\mathcal{O}_K)$ where $n$ and $K$ are as in (a), (b), or (c), with $K = \Q$ in case (a). In all three cases, $K$ is an arithmetically rigid number field with a real place, $K$ has at least two infinite places if $n = 2$, the class number of $K$ is relatively prime to $n$, and either $n$ is odd, or $K$ has exactly one real place, or $n = 2$ and $K$ is a real quadratic field. Moreover, no prime ideal of $\mathcal{O}_K$ has norm $2$ if $n = 2$. As $K$ has a real place, the group $\Gamma$ has CSP and so $\widehat{\Gamma}$ is the congruence completion $\overline{\Gamma} = \SL(n,\widehat{\mathcal{O}_K})$. Let $\Delta$ be a finitely generated, residually finite group with an isomorphism $\Phi\colon \widehat{\Delta} \to \SL(n,\widehat{\mathcal{O}_K})$ and let $L$, $T$, $\B{H}'$, $\Lambda_{\A}$, $\Lambda'$, $\Delta'$, and $g$ be as in Lemma \ref{L:FormsSLn}. These are also the objects of Theorem \ref{high-rank-thm}. By Lemma \ref{L:FormsSLn} (1), we have $T = V_L^\infty$ and $\Delta' = \Delta$. As $(K,V_K^\infty)$ and $(L,V_L^\infty)$ are locally equivalent and $K$ is arithmetically rigid, we have $L \cong K$. By Lemma \ref{L:FormsSLn} (2) and (3), we have $\B{H}' \cong \SL_n$ and there exists $h \in \GL(n,K)$ such that $\Lambda' = h\SL(n,\mathcal{O}_K)h^{-1}$. In particular, $\Lambda'$ has CSP. By Theorem \ref{high-rank-thm} (3), the injective homomorphism $g\colon \Delta \to \Lambda'$ induces an isomorphism of profinite completions. Hence $\delta \mapsto h^{-1}g(\delta)h$ is an injective homomorphism from $\Delta$ to $\SL(n,\mathcal{O}_K)$ which induces an isomorphism of profinite completions, as required.
\end{proof}

\begin{cor} \label{SLnZ}
For $n \geq 3$, either $\SL(n,\Z)$ is profinitely rigid among finitely generated, residually finite groups, or it contains a finitely generated subgroup $\Delta$ such that $(\SL(n,\Z),\Delta)$ is a proper Grothendieck pair.
\end{cor}

\begin{proof}
If $\Delta$ is a finitely generated, residually finite group which is not isomorphic to $\SL(n,\Z)$ and satisfies $\widehat{\Delta} \cong \widehat{\SL(n,\Z)}$, then the image of the injective homomorphism $\Delta \to \SL(n,\Z)$ provided by Theorem \ref{T:Groth} (a) is a proper subgroup of $\SL(n,\Z)$.
\end{proof}

For an explicit example to which Theorem \ref{T:Groth} (c) applies, let $K = \Q(\theta)$ where $\theta^3 = \theta + 1$. The field $K$ has discriminant $-23$, one real place, one complex place, and class number one. It is arithmetically rigid since it has degree $3$, and the prime $2$ is inert in $K$ since $x^3 + x + 1$ is irreducible modulo $2$. Hence $\SL(2,\Z[\theta])$ has the Grothendieck property. For a second example, let $K = \Q(\sqrt{5})$, which is a real quadratic field with ring of integers $\Z[(1+\sqrt{5})/2]$ and class number one. It is arithmetically rigid since it is Galois over $\Q$, and the prime $2$ is inert in $K$ since $x^2 + x + 1$ is irreducible modulo $2$. Hence the Hilbert modular group $\SL(2,\Z[(1+\sqrt{5})/2])$ has the Grothendieck property. More generally, by genus theory, the class number of $\Q(\sqrt{p})$ is odd for every prime $p \equiv 1 \pmod{4}$, and the prime $2$ is inert in $\Q(\sqrt{p})$ when $p \equiv 5 \pmod{8}$. Hence Theorem \ref{T:Groth} (c) applies to $\Q(\sqrt{p})$ for every prime $p \equiv 5 \pmod{8}$.

\begin{rem}
\quad
\begin{itemize}
\item[(1)]
An interesting example which demonstrates the difficulty in determining a lattice from just its local information is given by $\Gamma = \SL(4,\mathcal{O}_K)$ where $K$ is any totally real cubic number field. These groups are higher rank and also have CSP by \cite{BMS}. If $\Delta$ is a finitely generated, residually finite group with $\widehat{\Delta} \cong \widehat{\Gamma}$, we obtain an injection of $\Delta$ into an arithmetic group $\Lambda'$, but now $\Lambda'$ may be distinct from $\Gamma$. There are $K$--forms of $\SL_4$ whose local information is the same as that of $\SL_4$ at all finite places, and which only differ at the archimedean places, namely the groups $\SL(2,D)$ where $D$ is a quaternion algebra over $K$ which is ramified at precisely two of the real places of $K$ and at no finite place. In this case we cannot rule out the possibility of $\Lambda'$ being an arithmetic subgroup of one of these groups instead.
\item[(2)]
When the class number of $K$ is not relatively prime to $n$, the groups $\SL(M)$ of Lemma \ref{L:FormsSLn} need not be isomorphic to $\SL(n,\mathcal{O}_K)$. However, the closure of $\SL(M)$ in $\SL(n,\A_K^f)$ is conjugate to $\SL(n,\widehat{\mathcal{O}_K})$ by an element of $\GL(n,\A_K^f)$ and so, when $\SL(n,\mathcal{O}_K)$ has CSP, the groups $\SL(M)$ and $\SL(n,\mathcal{O}_K)$ have isomorphic profinite completions. If the hypotheses of Theorem \ref{T:Groth} hold except for the one on the class number, then the proof of Theorem \ref{T:Groth} shows that every finitely generated, residually finite group $\Delta$ with $\widehat{\Delta} \cong \widehat{\SL(n,\mathcal{O}_K)}$ is isomorphic to a subgroup of some $\SL(M)$ and that the inclusion induces an isomorphism of profinite completions.
\item[(3)]
When $K$ is totally imaginary, and $K$ is not imaginary quadratic if $n = 2$, the congruence kernel of $\SL(n,\mathcal{O}_K)$ is the finite cyclic group of roots of unity in $K$ (see \cite{BMS,Ser-SL2}), which is not trivial. In this case, the profinite completion of $\SL(n,\mathcal{O}_K)$ is a central extension of $\SL(n,\widehat{\mathcal{O}_K})$ and Theorem \ref{T:Adelic} does not apply to it directly. Theorem \ref{T:Adelic} does apply to the congruence completion $\SL(n,\widehat{\mathcal{O}_K})$, and we use this in the proof of Proposition \ref{P:HighRankNonReal} below.
\end{itemize}
\end{rem}

\subsection{Congruence completions which are not profinite completions}

When the congruence kernel of a higher rank arithmetic group is finite but not trivial, its congruence completion can fail to be realizable. In contrast with the groups of Theorem \ref{T:SL2}, the congruence kernel is finite here, and the mechanism is different.

\begin{lemma}\label{L:NoSplitting}
If $\Lambda$ is a finitely generated, perfect group, $\pi\colon \widehat{\Lambda} \to Q$ is a continuous surjection of profinite groups whose kernel $C$ is finite, central, and non-trivial, then no closed subgroup $P$ of $\widehat{\Lambda}$ is mapped isomorphically onto $Q$ by $\pi$.
\end{lemma}

\begin{proof}
Suppose that $P$ is such a subgroup. Then $P \cap C$ is trivial and $PC = \widehat{\Lambda}$. As $C$ is central, $\widehat{\Lambda}$ is the direct product of $C$ and $P$. The subgroup $P$ is closed and of finite index, hence open, and so the projection to $C$ is a continuous, surjective homomorphism from $\widehat{\Lambda}$ to the non-trivial finite abelian group $C$. Its composition with the canonical homomorphism $\Lambda \to \widehat{\Lambda}$, which has dense image, is a non-trivial homomorphism from $\Lambda$ to an abelian group. This is impossible as $\Lambda$ is perfect.
\end{proof}

\begin{prop}\label{P:HighRankNonReal}
If $K$ is a totally imaginary number field which is arithmetically rigid and $n \geq 3$ is an integer which is relatively prime to the class number of $K$, then $\SL(n,\widehat{\mathcal{O}_K})$ is not the profinite completion of a finitely generated group.
\end{prop}

\begin{proof}
Proceeding by contradiction, we assume that there is a finitely generated group $\Delta$ with an isomorphism $\Phi\colon \widehat{\Delta} \to \SL(n,\widehat{\mathcal{O}_K})$. By (P4) of \S \ref{SS:Profinite}, we can assume that $\Delta$ is residually finite. Let $L$, $T$, $\B{H}'$, $\Lambda_{\A}$, $\Lambda'$, $\Delta'$, and $g$ be as in Lemma \ref{L:FormsSLn}, and let $U = \SL(n,\widehat{\mathcal{O}_K})$. By Lemma \ref{L:FormsSLn} (1), we have $T = V_L^\infty$ and $\Delta' = \Delta$. As $(K,V_K^\infty)$ and $(L,V_L^\infty)$ are locally equivalent and $K$ is arithmetically rigid, we have $L \cong K$. As $K$ has no real places, Lemma \ref{L:FormsSLn} (2) and (3) show that, after identifying $L$ with $K$ and $\B{H}'$ with $\SL_n$, there exists $h \in \GL(n,K)$ such that $\Lambda' = h\SL(n,\mathcal{O}_K)h^{-1}$.

By the strong approximation theorem, $\SL(n,K)$ is dense in $\SL(n,\A_K^f)$ and so $\Lambda' = \SL(n,K) \cap \Lambda_{\A}(U)$ is dense in the open subgroup $\Lambda_{\A}(U)$. Hence the congruence completion of $\Lambda'$ is $\Lambda_{\A}(U)$, and we let $\pi\colon \widehat{\Lambda'} \to \Lambda_{\A}(U)$ be the continuous extension of the inclusion of $\Lambda'$ in $\Lambda_{\A}(U)$, which is surjective. Conjugation by $h$ is an isomorphism from $\SL(n,\mathcal{O}_K)$ to $\Lambda'$ which extends to a homeomorphism of $\SL(n,\A_K^f)$, and so it identifies the congruence kernel of $\SL(n,\mathcal{O}_K)$ with the kernel $C$ of $\pi$. Hence $C$ is a central subgroup of $\widehat{\Lambda'}$ which is isomorphic to $\mu(K)$ by \cite{BMS}. In particular, $C$ is a finite group which is not trivial. Moreover, $\Lambda' \cong \SL(n,\mathcal{O}_K)$ is generated by elementary matrices \cite{BMS}, each of which is a commutator of elementary matrices since $n \geq 3$, and so $\Lambda'$ is perfect. As $\Delta' = \Delta$, Theorem \ref{T:Adelic} (2) shows that $g(\delta) = \Lambda_{\A}(\Phi(\iota(\delta)))$ for all $\delta \in \Delta$, where $\iota\colon \Delta \to \widehat{\Delta}$ is the canonical homomorphism. Let $\widehat{g}\colon \widehat{\Delta} \to \widehat{\Lambda'}$ be the continuous homomorphism induced by $g\colon \Delta \to \Lambda'$. The continuous homomorphisms $\pi \circ \widehat{g}$ and $\Lambda_{\A} \circ \Phi$ from $\widehat{\Delta}$ to $\Lambda_{\A}(U)$ agree on $\iota(\Delta)$ and so they are equal. As $\Lambda_{\A} \circ \Phi$ is an isomorphism from $\widehat{\Delta}$ to $\Lambda_{\A}(U)$, the restriction of $\pi$ to the closed subgroup $P = \widehat{g}(\widehat{\Delta})$ of $\widehat{\Lambda'}$ is an isomorphism from $P$ to $\Lambda_{\A}(U)$. This contradicts Lemma \ref{L:NoSplitting}.
\end{proof}

For example, Proposition \ref{P:HighRankNonReal} applies to every imaginary quadratic field $K$ whose class number is relatively prime to $n$. In particular, $\SL(n,\widehat{\Z[i]})$ is not realizable for any $n \geq 2$, by Proposition \ref{P:HighRankNonReal} when $n \geq 3$ and by Theorem \ref{T:SL2} when $n = 2$. On the other hand, $\SL(n,\widehat{\Z})$ is the profinite completion of $\SL(n,\Z)$ for $n \geq 3$. We also note that, in the setting of Proposition \ref{P:HighRankNonReal}, every sufficiently small open subgroup of $\SL(n,\widehat{\mathcal{O}_K})$ is realizable, in contrast with Theorem \ref{T:SL2}. Indeed, let $\Gamma = \SL(n,\mathcal{O}_K)$ and let $\pi\colon \widehat{\Gamma} \to \SL(n,\widehat{\mathcal{O}_K})$ be the natural map, whose kernel $C$ is finite. Then there is an open subgroup $V$ of $\widehat{\Gamma}$ with $V \cap C$ trivial, and $\pi$ maps $V$ isomorphically onto an open subgroup of $\SL(n,\widehat{\mathcal{O}_K})$. By (P3) of \S \ref{SS:Profinite}, every open subgroup of $V$ is the profinite completion of a finite index subgroup of $\Gamma$, and so every open subgroup of $\pi(V)$ is realizable.



DBM: Purdue University, West Lafayette, IN, USA. E-mail: \verb|dmcreyno@purdue.edu, dmcreyn@gmail.com|

RS: Houston, TX USA. E-mail: \verb|rfspitler@gmail.com|



\begin{thebibliography}{9999}

\bibitem{Ag}
I.~Agol, \emph{The virtual Haken conjecture}, with an appendix by I.~Agol, D.~Groves, J.~Manning, Doc. Math. \textbf{18} (2013), 1045--1087.

\bibitem{Aka}
M.~Aka, \emph{Arithmetic groups with isomorphic finite quotients}, J. Algebra \textbf{352} (2012), 322--340.

\bibitem{BMS}
H.~Bass, J.~Milnor, J.-P.~Serre, \emph{Solution of the congruence subgroup problem for $\SL_n$ $(n \geq 3)$ and $\Sp_{2n}$ $(n \geq 2)$}, Publ. Math. Inst. Hautes \'Etudes Sci. \textbf{33} (1967), 59--137.

\bibitem{Bor}
A.~Borel, \emph{Linear Algebraic Groups, Second Edition}, Graduate Texts in Math. \textbf{126}, Springer--Verlag (1991).

\bibitem{BT}
A.~Borel, J.~Tits, \emph{Homomorphismes ``abstraits'' de groupes alg\'ebriques simples}, Ann. of Math. \textbf{97} (1973), 499--571.

\bibitem{Bri}
M.~R.~Bridson, \emph{Chasing finite shadows of infinite groups through geometry}, to appear in the Proceedings of the 9th European Congress of Mathematics (Sevilla, 2024), {\tt{arXiv:2504.11684}}.

\bibitem{BG}
M.~R.~Bridson, F.~J.~Grunewald, \emph{Grothendieck's problems concerning profinite completions and representations of groups}, Ann. of Math. \textbf{160} (2004), 359--373.

\bibitem{BMRS1}
M.~R.~Bridson, D.~B.~McReynolds, A.~W.~Reid, R.~Spitler, \emph{Absolute profinite rigidity and hyperbolic geometry}, Ann. of Math. \textbf{192} (2020), 679--719.

\bibitem{BMRS2}
M.~R.~Bridson, D.~B.~McReynolds, A.~W.~Reid, R.~Spitler, \emph{On the profinite rigidity of triangle groups}, Bull. London Math. Soc. \textbf{53} (2021), 1849--1862.

\bibitem{BRS}
M.~R.~Bridson, A.~W.~Reid, R.~Spitler, \emph{Absolute profinite rigidity, direct products, and finite presentability}, Duke Math. J. \textbf{175} (2026), 511--554.

\bibitem{Cas}
J.~W.~S.~Cassels, \emph{An embedding theorem for fields}, Bull. Austral. Math. Soc. \textbf{14} (1976), 193--198.

\bibitem{Cor}
K.~Corlette, \emph{Archimedean superrigidity and hyperbolic geometry}, Ann. of Math. \textbf{135} (1992), 165--182.

\bibitem{DDMS}
J.~D.~Dixon, M.~P.~F.~du Sautoy, A.~Mann, D.~Segal, \emph{Analytic Pro--$p$ Groups, Second Edition}, Cambridge Studies in Advanced Math. \textbf{61}, Cambridge University Press (1999).

\bibitem{GR}
H.~Garland, M.~S.~Raghunathan, \emph{Fundamental domains for lattices in ($\R$--)rank $1$ semisimple Lie groups}, Ann. of Math. \textbf{92} (1970), 279--326.

\bibitem{GS}
M.~Gromov, R.~Schoen, \emph{Harmonic maps into singular spaces and $p$--adic superrigidity for lattices in groups of rank one}, Publ. Math. Inst. Hautes \'Etudes Sci. \textbf{76} (1992), 165--246.

\bibitem{Gro}
A.~Grothendieck, \emph{Repr\'esentations lin\'eaires et compactification profinie des groupes discrets}, Manuscripta Math. \textbf{2} (1970), 375--396.

\bibitem{Iwa}
K.~Iwasawa, \emph{On the rings of valuation vectors}, Ann. of Math. \textbf{57} (1953), 331--356.

\bibitem{Jan}
G.~J.~Janusz, \emph{Algebraic Number Fields, Second Edition}, Graduate Studies in Math. \textbf{7}, Amer. Math. Soc. (1996).

\bibitem{Kam}
H.~Kammeyer, \emph{On absolutely profinitely solitary lattices in higher rank Lie groups}, Proc. Amer. Math. Soc. \textbf{151} (2023), 1801--1809.

\bibitem{KK}
H.~Kammeyer, S.~Kionke, \emph{Adelic superrigidity and profinitely solitary lattices}, Pacific J. Math. \textbf{313} (2021), 137--158.

\bibitem{KK2}
H.~Kammeyer, S.~Kionke, \emph{On the profinite rigidity of lattices in higher rank Lie groups}, Math. Proc. Cambridge Philos. Soc. \textbf{174} (2023), 369--384.

\bibitem{KKsurvey}
H.~Kammeyer, S.~Kionke, \emph{Infinite groups from the profinite point of view}, preprint, {\tt{arXiv:2506.08755}}.

\bibitem{KKK}
H.~Kammeyer, S.~Kionke, R.~K\"ohl, \emph{Profiniteness of higher rank volume}, preprint, {\tt{arXiv:2412.13056}}.

\bibitem{KS}
H.~Kammeyer, R.~Spitler, \emph{Galois cohomology and profinitely solitary Chevalley groups}, Math. Ann. \textbf{390} (2024), 2497--2511.

\bibitem{KN}
M.~Kassabov, N.~Nikolov, \emph{Cartesian products as profinite completions}, Int. Math. Res. Not. (2006), Art. ID 72947.

\bibitem{Kaz}
D.~Kazhdan, \emph{Some applications of the Weil representation}, J. Analyse Math. \textbf{32} (1977), 235--248.

\bibitem{Lub}
A.~Lubotzky, \emph{A group theoretic characterization of linear groups}, J. Algebra \textbf{113} (1988), 207--214.

\bibitem{MR}
C.~Maclachlan, A.~W.~Reid, \emph{The Arithmetic of Hyperbolic $3$--Manifolds}, Graduate Texts in Math. \textbf{219}, Springer--Verlag (2003).

\bibitem{Mar}
G.~A.~Margulis, \emph{Discrete Subgroups of Semisimple Lie Groups}, Ergeb.~der Math.~\textbf{17}, Springer--Verlag (1991).

\bibitem{McSpit1}
D.~B.~McReynolds, R.~Spitler, \emph{Linear representations and profinite completions, I}, preprint.

\bibitem{Mil}
J.~Milnor, \emph{Introduction to Algebraic $K$--Theory}, Annals of Math. Studies \textbf{72}, Princeton University Press (1971).

\bibitem{Mum}
D.~Mumford, \emph{The Red Book of Varieties and Schemes, Second Expanded Edition}, Lecture Notes in Math. \textbf{1358}, Springer--Verlag (1999).

\bibitem{Nik}
N.~Nikolov, \emph{Algebraic properties of profinite groups}, preprint, {\tt{arXiv:1108.5130}}.

\bibitem{NS}
N.~Nikolov, D.~Segal, \emph{On finitely generated profinite groups.~I. Strong completeness and uniform bounds}, Ann. of Math.~\textbf{165} (2007), 171--238.

\bibitem{Per}
R.~Perlis, \emph{On the equation $\zeta_K(s) = \zeta_{K'}(s)$}, J. Number Theory \textbf{9} (1977), 342--360.

\bibitem{PR}
V.~Platonov, A.~Rapinchuk, \emph{Algebraic Groups and Number Theory}, Pure and Applied Math. \textbf{139}, Academic Press (1994).

\bibitem{PT}
V.~P.~Platonov, O.~I.~Tavgen', \emph{On the Grothendieck problem of profinite completions of groups}, Dokl. Akad. Nauk SSSR \textbf{288} (1986), 1054--1058.

\bibitem{PR2}
G.~Prasad, A.~S.~Rapinchuk, \emph{Developments on the congruence subgroup problem after the work of Bass, Milnor and Serre}, in Collected Papers of John Milnor.~V. Algebra, Amer. Math. Soc. (2010), 307--325.

\bibitem{Rag}
M.~S.~Raghunathan, \emph{Discrete Subgroups of Lie Groups}, Ergeb.~der Math.~\textbf{68}, Springer--Verlag (1972).

\bibitem{Rag2}
M.~S.~Raghunathan, \emph{On the congruence subgroup problem}, Publ. Math. Inst. Hautes \'Etudes Sci. \textbf{46} (1976), 107--161.

\bibitem{RZ}
L.~Ribes, P.~A.~Zalesskii, \emph{Profinite Groups}, Ergeb.~der Math.~\textbf{40}, Springer--Verlag (2000).

\bibitem{Rog}
J.~D.~Rogawski, \emph{Automorphic Representations of Unitary Groups in Three Variables}, Annals of Math. Studies \textbf{123}, Princeton University Press (1990).

\bibitem{Scott}
G.~P.~Scott, \emph{Compact submanifolds of $3$--manifolds}, J. London Math. Soc. \textbf{7} (1973), 246--250.

\bibitem{Seg}
D.~Segal, \emph{The finite images of finitely generated groups}, Proc. London Math. Soc. \textbf{82} (2001), 597--613.

\bibitem{Ser-SL2}
J.-P.~Serre, \emph{Le probl\`eme des groupes de congruence pour $\SL_2$}, Ann. of Math. \textbf{92} (1970), 489--527.

\bibitem{Ser-LALG}
J.-P.~Serre, \emph{Lie Algebras and Lie Groups, Second Edition}, Lecture Notes in Math. \textbf{1500}, Springer--Verlag (1992).

\bibitem{Ser-GC}
J.-P.~Serre, \emph{Galois Cohomology}, Springer Monographs in Math., Springer--Verlag (2002).

\bibitem{Shi}
G.~Shimura, \emph{Automorphic forms and the periods of abelian varieties}, J. Math. Soc. Japan \textbf{31} (1979), 561--592.

\bibitem{Spit}
R.~Spitler, \emph{Profinite completions and representations of finitely generated groups}, Ph.D. thesis, Purdue University, 2019.

\bibitem{Sto}
M.~Stover, \emph{Lattices in $\PU(n,1)$ that are not profinitely rigid}, Proc. Amer. Math. Soc. \textbf{147} (2019), 5055--5062.

\bibitem{Tits}
J.~Tits, \emph{Reductive groups over local fields}, in Automorphic Forms, Representations and $L$--Functions, Proc. Sympos. Pure Math. \textbf{33}, Part 1, Amer. Math. Soc. (1979), 29--69.

\bibitem{Vin71}
E.~B.~Vinberg, \emph{Rings of definition of dense subgroups of semisimple linear groups}, Izv. Akad. Nauk SSSR Ser. Mat. \textbf{35} (1971), 45--55; English translation in Math. USSR--Izv. \textbf{5} (1971), 45--55.

\bibitem{Vin}
E.~B.~Vinberg, \emph{The smallest field of definition of a subgroup of the group $\PSL_2$}, Russian Acad. Sci. Sb. Math. \textbf{80} (1995), 179--190.

\bibitem{Weil1}
A.~Weil, \emph{On discrete subgroups of Lie groups.~II}, Ann. of Math. \textbf{75} (1962), 578--602.

\bibitem{Weil2}
A.~Weil, \emph{Remarks on the cohomology of groups}, Ann. of Math. \textbf{80} (1964), 149--157.

\bibitem{Wil}
J.~S.~Wilson, \emph{Two-generator conditions for residually finite groups}, Bull. London Math. Soc. \textbf{23} (1991), 239--248.

\end{thebibliography}
\end{document}